\documentclass[12pt,a4paper]{amsart}
\usepackage[T1]{fontenc}
\usepackage[utf8]{inputenc}
\usepackage[a4paper,margin=22mm]{geometry}
\usepackage{amsmath,amssymb,mathtools,mathrsfs}
\usepackage{microtype}
\usepackage{enumitem}
\usepackage{graphicx}
\usepackage{tikz}
\usepackage[hidelinks]{hyperref}
\usepackage{bookmark}
\usepackage{comment}

\usepackage{xcolor}

\numberwithin{equation}{section}
\newtheorem{theorem}{Theorem}[section]
\newtheorem{lemma}[theorem]{Lemma}
\newtheorem{proposition}[theorem]{Proposition}
\newtheorem{corollary}[theorem]{Corollary}

\theoremstyle{definition}
\newtheorem{definition}[theorem]{Definition}
\newtheorem{problem}[theorem]{Problem}
\theoremstyle{remark}
\newtheorem{remark}[theorem]{Remark}
\newcommand{\E}{\mathbb E}
\newcommand{\Pp}{\mathbb P}

\newcommand{\C}{\mathbb C}
\newcommand{\cF}{\mathcal F}
\newcommand{\cM}{\mathcal M}
\newcommand{\comp}{\operatorname{comp}}

\newcommand{\diag}{\operatorname{diag}}
\newcommand{\dist}{\operatorname{dist}}
\newcommand{\dd}{\,\mathrm d}
\newcommand{\BS}{Benjamini--Schramm}
\newcommand{\Td}{T_d}
\newcommand{\PF}{\operatorname{PF}}

\newcommand{\Ztwo}{Z^{(2)}}
\newcommand{\Zthree}{Z^{(3)}}
\newcommand{\Zapp}{\widetilde Z}
\newcommand{\Pc}{\Pi_{\mathrm c}}
\newcommand{\ind}{\mathbf 1}
\newcommand{\wired}{\mathrm{wired}}
\newcommand{\fin}{\mathrm{fin}}
\newcommand{\cB}{\mathcal B}

\newcommand{\lP}{\lambda_{\mathrm{P}}}
\newcommand{\lC}{\lambda_{\mathrm{C}}}

\newcommand{\Cov}{\mathrm{Cov}}

\allowdisplaybreaks[2]
\setlist[enumerate]{label=\textup{(\roman*)},leftmargin=*,itemsep=3pt}
\hypersetup{pdftitle={Random cluster model on locally convergent graphs: combinatorial approximation and sibling method},pdfauthor={Ferenc Bencs, Marton Borbenyi, Peter Csikvari}}

\makeatletter
\let\manuscriptTableOfContents\tableofcontents
\renewcommand{\tableofcontents}{\begingroup
  \setcounter{tocdepth}{2}\hypersetup{linkcolor=blue,linktoc=all}\def\Hy@colorlink##1{\begingroup\color{blue}}\def\Hy@endcolorlink{\endgroup}\renewcommand{\contentsnamefont}{\normalfont\Large\bfseries\raggedright}\def\@pnumwidth{1.55em}\def\@tocrmarg{2.55em}\def\@dotsep{4.5}\renewcommand{\tocsection}[3]{\@ifnotempty{##2}{\numberline{##2}}##3}\let\tocsubsection\tocsection
  \renewcommand{\l@section}[2]{\ifnum\c@tocdepth>\z@
      \addpenalty\@secpenalty
      \addvspace{1.0em\@plus\p@}\setlength\@tempdima{1.5em}\begingroup
        \parindent\z@ \rightskip\@pnumwidth
        \parfillskip-\@pnumwidth
        \leavevmode\bfseries
        \advance\leftskip\@tempdima
        \hskip-\leftskip
        ##1\nobreak\hfil
        \nobreak\hb@xt@\@pnumwidth{\hss##2\kern-\p@\kern\p@}\par
      \endgroup
    \fi}\renewcommand{\l@subsection}{\@dottedtocline{2}{1.5em}{2.3em}}\manuscriptTableOfContents
  \endgroup
}
\makeatother

\title[Random cluster model on locally tree-like graphs]{Random cluster model on locally tree-like graphs for all non-negative $q,w$}
\author[F. Bencs]{Ferenc Bencs}
\address{Centrum Wiskunde \& Informatica,  P.O. Box 94079 1090 GB Amsterdam, The Netherlands}
\email{ferenc.bencs@gmail.com}
\author[M. Borb\'enyi]{M\'arton Borb\'enyi}
\address{E\"otv\"os Lor\'and University, H-1117 Budapest, P\'azm\'any P\'eter s\'et\'any 1/C, and Alfr\'ed R\'enyi Institute of Mathematics, H-1053 Budapest, Re\'altanoda utca 13--15}
\email{borbenyi.marton@renyi.hu}
\author[P. Csikv\'ari]{P\'eter Csikv\'ari}
\address{Alfr\'ed R\'enyi Institute of Mathematics, H-1053 Budapest, Re\'altanoda utca 13--15, and E\"otv\"os Lor\'and University, H-1117 Budapest, P\'azm\'any P\'eter s\'et\'any 1/C}
\email{peter.csikvari@gmail.com}
\thanks{The first author is supported by the Netherlands Organisation of Scientific Research (NWO): VI.Veni.222.303. The second author is supported by Dynasnet European Research Council Synergy project -- grant number ERC-2018-SYG 810115 and the EKÖP-25 University Research Scholarship Program of the Ministry for Culture and Innovation from the Source of the National Research, Development and Innovation Fund. The third author is supported by the Hungarian National Research, Development and Innovation
Office, Advanced grant 153378, and by Dynasnet European Research Council Synergy project -- grant number ERC-2018-SYG 810115.}
\date{}

\begin{document}
\begin{abstract}
For a graph $G=(V,E)$, the partition function of the random cluster model is
$Z_G(q,w)=\sum_{A\subseteq E}q^{k(A)}w^{|A|}$, where $k(A)$ is the number
of connected components of the graph $(V,A)$. We prove the existence of the limit and determine 
$$\ln(\Phi_{d,q,w}):=\lim_{n\to \infty}\frac{1}{v(G_n)}\ln Z_{G_n}(q,w)$$
for any sequence of $d$-regular graphs locally converging to the infinite $d$-regular tree $\Td$ for all $q,w>0$. We also show that the limit exists for any bounded-degree locally convergent graph sequence if $0\leq q\leq 1$, and that the negative correlation holds  for adjacent edges. We advance the method of combinatorial approximation, and introduce a new method called sibling method that establishes connections between different pairs of $(q,w)$.
\end{abstract}
\maketitle

\setcounter{tocdepth}{2}\tableofcontents

\newpage
\section{Introduction}\label{sec:intro}
The goal of this paper is to study the partition function of the random cluster model along locally convergent graph sequences with a particular emphasis on graph sequences locally convergent to the infinite $d$-regular tree $\Td$. Among many other ideas we advance the method of \emph{combinatorial
approximation}, and combine it with a new technique called \emph{sibling method} that relates
different parameter pairs.

Throughout, graphs in graph sequences are finite, undirected and simple,
with at least one vertex. They need not be connected. We use the notation
\[
 N=v(G)=|V(G)|,\qquad m=e(G)=|E(G)|
\]
for the number of vertices and edges, respectively.
For $A\subseteq E(G)$, the isolated vertices are included in the components
of $(V(G),A)$. We write $\mathcal K_G(A)$ for this collection and
$k_G(A)=|\mathcal K_G(A)|$. We use the notation $k(G)$ for the number of connected components of $G$.

Subscripts are omitted when the graph is clear.
All logarithms are natural. Loops and parallel edges will be allowed in
intermediate deletion--contraction calculations, and will not be silently
removed.

The random cluster partition function is
\begin{equation}\label{eq:rc-definition}
 Z_G(q,w)=\sum_{A\subseteq E(G)}q^{k_G(A)}w^{|A|}.
\end{equation}
For $q>0$ and $w\geq0$ it is positive and defines the probability measure
$$\mu_{G,q,w}(A)=\frac{q^{k_G(A)}w^{|A|}}{Z_G(q,w)}.$$
A closely related combinatorial object is the so-called Tutte polynomial that is defined by
\begin{equation}\label{eq:tutte-definition}
 T_G(x,y)=\sum_{A\subseteq E(G)}
 (x-1)^{k_G(A)-k(G)}(y-1)^{|A|-N+k_G(A)}.
\end{equation}
These polynomials satisfy
\begin{equation}\label{eq:rc-tutte}
 Z_G(q,w)=q^{k(G)} w^{N-k(G)}T_G\left(1+\frac{q}{w},1+w\right)\qquad(q,w>0).
\end{equation}
Equivalently, $q=(x-1)(y-1)$ and $w=y-1$. Boundary evaluations, $q$ or $w$ being equal to $0$, must be
handled by limits rather than division by zero in this identity. In fact, this is exactly the reason why it is more convenient to work with the Tutte polynomial for certain parameters than with the partition function of the random cluster model. For a connected graph $G$ the evaluations $T_G(1,1), T_G(2,1)$ and $T_G(1,2)$ (all specializing to $q=0$) are equal to the number of spanning trees, spanning forests and  connected spanning subgraphs, respectively. Furthermore, $T_G(2,0)$ and $T_G(0,2)$ count acyclic orientations and strongly connected orientations. These latter evaluations correspond to the case $q=-1$, so they are not even in the natural regime $q\geqslant 0$.

We denote the two normalized logarithms by
\[
 p_G(q,w)=\frac{1}{N}\ln Z_G(q,w),\qquad
 \tau_G(x,y)=\frac{1}{N}\ln T_G(x,y)
\]
whenever the evaluations are positive. Standard background on these
normalizations is given in~\cite{Sokal}.

\subsection{Local convergence and the main theorems}
A sequence $(G_n)_n$ with $\Delta(G_n)\leq\Delta$ is
\emph{\BS\ convergent}, or \emph{locally convergent}, if, for each radius
$R$, the distribution of the rooted induced ball $B_R(G_n,o_n)$ converges,
where $o_n$ is a uniformly chosen vertex. We write $G_n\to\mu$ for the
limiting distribution of rooted graphs. If the limit is supported on
trees, we call the sequence \emph{locally tree-like}. Particular attention
will be paid to sequences of $d$-regular graphs converging to the infinite
$d$-regular tree $\Td$.

For a bounded-degree sequence, local tree-likeness is equivalent to
\begin{equation}\label{eq:short-cycles}
 \frac{L(G_n,g)}{v(G_n)}\longrightarrow0\quad\text{for every fixed }g,
\end{equation}
where $L(G,g)$ counts the cycles of length less than $g$. In particular, a sequence of $d$-regular graphs $(G_n)$ with diverging girth is locally convergent to $\Td$.
\medskip

For $d\geq2$, $q>0$ and $w\geq0$, define the one-variable Bethe expression
\begin{equation}\label{eq:bethe-one-variable}
 f_{d,q,w}(\rho)=
 \frac{\bigl((\rho^2+q-1)(1+w)+2\rho(q-1)+(q-1)(q-2)\bigr)^{d/2}}
      {(\rho^{d/(d-1)}+q-1)^{d-1}},\qquad\rho\geq1.
\end{equation}
For $q>0,w\geq0$ its numerator and denominator are positive on this
interval. Its value at $\rho=1$ is
\begin{equation}\label{eq:rank-one-value}
 f_{d,q,w}(1)=q\left(1+\frac{w}{q}\right)^{d/2}.
\end{equation}

Our first main theorem identifies the regular-tree limit throughout the
nonnegative edge-activity range.

\begin{theorem}[The regular-tree limit]\label{thm:tree-main}
Let $d\geq2$ and let $(G_n)_n$ be a sequence of simple $d$-regular graphs
such that $G_n\to\Td$. For every $q>0$ and $w\geq0$,
\begin{equation}\label{eq:tree-main-limit}
 \lim_{n\to\infty}Z_{G_n}(q,w)^{1/v(G_n)}=\Phi_{d,q,w},
\end{equation}
where, for $d\geq3$,
\begin{equation}\label{eq:tree-main-variational}
 \Phi_{d,q,w}=\begin{cases}
  \displaystyle\min_{\rho\geq1} f_{d,q,w}(\rho),&0<q<1,\\[1mm]
  \displaystyle\max_{\rho\geq1} f_{d,q,w}(\rho),&q\geq1.
 \end{cases}
\end{equation}
For $d=2$, the value is $\Phi_{2,q,w}=q+w$. At $q=1$ and $w=0$,
respectively, the formulas reduce to
$\Phi_{d,1,w}=(1+w)^{d/2}$ and $\Phi_{d,q,0}=q$.
With the literal polynomial convention,
$Z_{G_n}(0,w)^{1/v(G_n)}=0$ for all $n$, so convergence of normalized
partition functions extends to $q=0$.
\end{theorem}

As we will see, Theorem~\ref{thm:tree-main} is actually the union of three different theorems with regimes (i) $q\geq 2$, (ii) $1<q\leq 2$ and (iii) $0<q<1$, respectively.
For $0<q<1$ we reproduce the statement as Theorem~\ref{prop:small-q-tree}, proved by
specializing the local expansion to $\Td$ in Section~\ref{sec:small-q}.
For $1<q<2$ it is Theorem~\ref{q12:thm:main}, proved in Section~\ref{sec:middle-q}. For $q\geq2$ the statement was previously established in \cite{BBC}, see Theorem~\ref{thm:BBC} below.
The identities at $q=1$ and $w=0$ are immediate. The degree-two cases
are also straightforward.

For $0<q<1$ we can also prove that for any locally convergent graph sequence $(G_n)$ the sequence $p_{G_n}(q,w)$ is convergent.

\begin{theorem}[Local continuity for $0<q<1$]\label{thm:local-small-q}
Let $(G_n)_n$ be a bounded-degree locally convergent sequence of simple
graphs. For every fixed $0<q<1$ and $w>0$, the sequence
\[
 p_{G_n}(q,w)=\frac{1}{v(G_n)}\ln Z_{G_n}(q,w)
\]
converges, and its limit depends only on the local limit. More precisely,
there are nonnegative coefficients $b_j^{(q,w)}(G)$ such that, for every
integer $K\geq0$,
\begin{equation}\label{eq:intro-small-q-bound}
 0\leq
 \frac{m\ln(1+w)-\sum_{j=1}^K b_j^{(q,w)}(G)}{N}-p_G(q,w)
 \leq\frac{1-q}{q(K+1)}.
\end{equation}
For each fixed $j$, $b_j^{(q,w)}(G)/N$ is an average of a bounded function
of bounded-radius rooted neighborhoods.
\end{theorem}

The underlying idea behind Theorem~\ref{thm:local-small-q} is a polymer representation of the partition function of the random cluster model with only negative activities when $0<q<1$. We mention here one significant consequence of this approach, namely the proof of a negative correlation inequality conjectured by Pemantle and Ligett \cite{pemantle2000towards} in the case when the edges are adjacent. 

\begin{theorem} \label{negative-correlation} Let $G$ be a graph, $0<q<1$ and $w\geq 0$. Consider the measure 
$$\mu:=\mu_{G,q,w}(A)=\frac{q^{k(A)}w^{|A|}}{Z_G(q,w)}$$
on the subsets of the edge set of $G$. Suppose that $e$ and $f$ are distinct edges with a common end vertex, and $\textbf{A}$ is a random edge subset with law $\mu$. Then
$$\mathbb{P}_{\mu}(e,f\in \textbf{A})\leq \mathbb{P}_{\mu}(e\in \textbf{A})\mathbb{P}_{\mu}(f\in \textbf{A}).$$
\end{theorem}

In particular, for planar embedded graphs we get the pairwise negative correlation for co-facial edges as well, since $Z_G(q,w)=w^{e(G)}Z_{G^*}(q,w^{-1})$ and co-facial edges of $G$ are incident in $G^*$.
We note that the statement of Theorem~\ref{negative-correlation} extends to $\textbf{A}$ being a uniformly chosen spanning forest or a connected spanning subgraph. 
These cases correspond to the limit $q=0$, where we have to be slightly careful. Indeed, there is a nontrivial $q=0$ boundary statement after the forced factor
$q^{k(G)}$ has been removed. Define, for $w>0$,
\begin{equation}\label{eq:normalized-q-zero}
 \overline Z_G(q,w)=q^{-k(G)}Z_G(q,w),\qquad
 \overline Z_G(0,w)=[q^{k(G)}]Z_G(q,w)=w^{N-k(G)}T_G(1,1+w).
\end{equation}
The definition at zero is coefficientwise for each fixed graph.

\begin{corollary}[The connected-subgraph boundary]\label{thm:connected-boundary}
For a bounded-degree locally convergent sequence $(G_n)_n$,
$\overline Z_{G_n}(q,w)^{1/v(G_n)}$ converges for every $0\leq q<1$ and
$w>0$. Equivalently, at $q=0$, for every fixed $y>1$,
the sequence $T_{G_n}(1,y)^{1/v(G_n)}$ converges.
In particular, this holds for $T_{G_n}(1,2)$, that is, for the number of connected subgraphs in the case of a sequence of connected graphs $G_n$.
\end{corollary}

\begin{corollary}[The regular tree limit for connected subgraphs]\label{cor:regular-tree-connected}
Let $d\ge 3$ and let $(G_n)_n$ be a sequence of simple $d$-regular graphs such that $G_n\to T_d$. Then for any $w>0$,
\[
    \lim_{n\to\infty} \overline Z_{G_n}(0,w)^{1/v(G_n)}=\Phi_{d,w}^{\textrm{con}},
\]
where
\[
    \Phi_{d,w}^{\textrm{con}}= \min_{\rho>1} f_{d,0,w}(\rho).
\]
\end{corollary}

Another boundary case of $0<q<1$ other than the connected subgraphs is related to forests. The limiting free-energy for essentially large girth graphs is given in \cite{BC}. We will investigate them in more detail, and introduce a new invariant to study the number of forests in graphs, which might be independent of interests.

\begin{theorem}[Forest entropy]\label{thm:forests}
Let $F_G(\lambda)=\sum_{A\in\cF(G)}\lambda^{|A|}$, where $\lambda\geq 0$, and $\cF(G)$ denotes
the family of spanning forests. For every bounded-degree locally convergent
sequence $(G_n)_n$, the sequence $F_{G_n}(\lambda)^{1/v(G_n)}$ converges. In
particular, $F(G)=F_G(1)=T_G(2,1)$, the number of spanning forests, has a locally continuous normalized
logarithm. 
\end{theorem}

The key ingredient in the proof of Theorem~\ref{thm:forests} (specialized for $\lambda=1$) is the polynomial 
\[
 P_G(h)=\sum_{A\in\cF(G)}\prod_{C\in\mathcal K_G(A)}(1+h|C|)
\]
This polynomial is a monic, real-rooted polynomial, with all zeros being strictly negative. If
$\Delta(G)\leq\Delta$, it has a factorization
\[
 P_G(h)=\prod_{i=1}^{N}(h+\xi_i),\qquad
 0<\xi_i\leq1+(1+\sqrt2)\Delta.
\]
Its normalized root moments, that is, $\frac{1}{N}\sum_{j=1}^N\xi_j^k$ for a fixed $k$ can be expressed with local statistics,  and
$\frac{1}{N}\sum_i\frac{1}{\xi_i}=1$. The ``forest-spectrum'' $(\xi_1,\dots ,\xi_N)$ is a natural analogue of the Laplacian spectrum with applications to the number of spanning forests instead of the number of spanning trees. 
\medskip

Let us mention that if $0<x<1$ and $y\geq 0$ it is possible to construct a locally convergent graph sequence $(G_n)$ for which $\tau_{G_n}(x,y)$ is not convergent, see the details in Section~\ref{sec:examples} showing that Theorem~\ref{thm:local-small-q} does not extend to all positive $x,y$.

\subsection{Previous regular-tree results}

There has been a significant amount of work on establishing the limiting entropy of the Potts model, that is, when $q$ is an integer. Most importantly, Dembo, Montanari, Sly and Sun proved the existence of the limit in a series of papers \cite{dembo2010ising,dembo2013factor,dembo2014replica} when $d$ is even, or $d$ is odd and $w$ avoids a certain interval $(w_0,w_1)$. Bandyopadhyay and Gamarnik \cite{bandyopadhyay2008counting} handled the case of colorings, that is, $w=-1$ when $q\geq d+1$ is an integer. When $q$ is not an integer Helmuth, Jenssen and Perkins \cite{helmuth2020finite} established the existence of the limiting entropy for large $q$ under some expansion property of the graph sequence. They also had qualitative understanding of the random cluster model in this case. Several ideas of this paper grew out from an earlier paper of the authors, where they established the existence of the limiting entropy for all $q\geq 2$ and $w\geq 0$. With the notation of the current paper they proved the following result.

\begin{theorem}[Bencs, Borb\'enyi and Csikv\'ari~\cite{BBC}]\label{thm:BBC}
If $(G_n)_n$ is a sequence of $d$-regular graphs converging to $\Td$, then,
for $q\geq2,w\geq0$,
\[
 \lim_{n\to\infty} Z_{G_n}(q,w)^{1/v(G_n)}
 =\max_{\rho\geq1} f_{d,q,w}(\rho).
\]
\end{theorem}

This result was also extended to random cluster model with external field by Can and van der Hofstad \cite{can2025random}. 
\medskip

For the Tutte polynomial, the following result includes the forest line
and the acyclic-orientation evaluation.
\begin{theorem}[Bencs and Csikv\'ari~\cite{BC}]\label{thm:BC}
Let $d\geq3$, $x\geq1$ and $0\leq y\leq1$. If $G_n$ are $d$-regular
and $G_n\to\Td$, then
\[
 \lim_{n\to\infty}T_{G_n}(x,y)^{1/v(G_n)}=t_d(x,y),
\]
where
\begin{equation}\label{eq:td-formula}
 t_d(x,y)=\begin{cases}
 (d-1)\left(\dfrac{(d-1)^2}{(d-1)^2-x}\right)^{d/2-1},&1\leq x\leq d-1,\\[2mm]
 x\left(1+\dfrac1{x-1}\right)^{d/2-1},&x>d-1.
 \end{cases}
\end{equation}
For $d=2$, the corresponding value is $t_2(x,y)=x$ for $x\geq1$,
including $t_2(1,y)=1$.
\end{theorem}
For $d\geq3$, the value at $x=2$ gives
\begin{equation}\label{eq:tree-forest-value}
 \lim_{G_n\to\Td}F(G_n)^{1/v(G_n)}
 =\frac{(d-1)^{d-1}}{(d^2-2d-1)^{d/2-1}}.
\end{equation}
The same tree-limit value holds for $T_{G_n}(2,0)$ by
Theorem~\ref{thm:BC}. The forest continuity theorem concerns arbitrary
local limits, not just $\Td$. In fact, for every bounded-degree sequence
whose local limit is supported on trees, the normalized logarithms of
$F(G_n)$ and $T_{G_n}(2,0)$ have the same limit; see
Corollary~\ref{cor:acyclic-tree}.

\subsection{Organization}
Section~\ref{sec:approximations} develops the combinatorial approximations
and their deletion--contraction recursions, including the vertex weights
needed after contraction. Section~\ref{sec:small-q} proves local continuity
for $0<q<1$, the connected-subgraph boundary result, and the explicit
regular-tree minimum. Section~\ref{sec:forests} proves continuity of
forest entropy and develops its real-rooted polynomial.
Section~\ref{sec:middle-q} proves the $1<q<2$ regular-tree formula and
the local-configuration theorem, and and discusses the Ising interpretation and the connection
to the companion paper.
Section~\ref{sec:siblings} gives the sibling method. Section~\ref{sec:sibling-curve} further advances this method.
Section~\ref{sec:examples} gives an example of a  locally convergent graph sequence with nonconverging Tutte entropy in case of $0<x<1$ and $y\geq 0$.
Section~\ref{sec:open} discusses the remaining convergence problems.

\subsection{AI disclosure}
Many of the results in this paper were already announced in 2025 at the Random Structures $\&$ Algorithms conference. Nevertheless, the authors acknowledge the use of AI for new ideas concerning the case $0<q<1$ and extending the idea of sibling method to the idea of sibling curve. It also simplified the proof of Theorem~\ref{q12:thm:local} The authors also used AI to draft a first version of the paper by merging several  
preliminary manuscripts. Nevertheless, this first draft was almost entirely rewritten by the authors to enhance the exposition.

\section{Preliminaries} \label{sec: preliminaries}

In this section, we collect various basic facts about the random cluster model, Potts model, the Tutte polynomial and the Benjamini--Schramm convergence. 

\subsection{Random cluster model and weighted Potts model}

In this paper, we mainly study the partition function of the random cluster model with parametrization
$$Z_G(q,w)=\sum_{A\subseteq E(G)}q^{k(A)}w^{|A|}.$$
In the literature one often uses $w=e^{\beta}-1$.
If $q$ is a positive integer, then $Z_G(q,w)$ coincides with the partition function of the so-called Potts model, and as a notable special case, for $q=2$ it is the partition function of the Ising model.

Recall that if $A\in \mathbb{R}^{k\times k}$ is a symmetric matrix and $\nu\in \mathbb{R}^k$, then
$$Z_G(A,\nu)=\sum_{\varphi: V(G)\to [k]}\prod_{(u,v)\in E(G)}A_{\varphi(u),\varphi(v)} \prod_{u\in V}\nu_{\varphi(u)}.$$

Potts model corresponds to the case when $k=q$ and $A=A_{q,w}$ defined by
$$A_{q,w}:=J+wI=\left(\begin{array}{ccccc} 1+w & 1 & \dots & 1\\
1 & 1+w & \dots & \vdots \\
\vdots & \vdots & \ddots &  1\\ 
1 & \hdots &   1 & 1+w
\end{array}\right)$$
and $\nu=\mathbf1$. Its partition function equals
$Z_G(q,w)$. With a one-color magnetic field $\nu=(e^B,1,\ldots,1)$,
the component form is
\begin{equation}\label{eq:field-rc}
 Z_G(q,w,e^B)=\sum_{A\subseteq E(G)}w^{|A|}
 \prod_{C\in\mathcal K_G(A)}(e^{B|C|}+q-1).
\end{equation}
This extends the magnetic partition function to nonintegral $q$. In the physical parametrization,
$w=e^\beta-1$.

\subsection{Matrix scaling, rank-$1$ estimate and Bethe approximation for regular graphs.}
This section contains an intuitive explanation of certain ideas, in particular, the appearance of the function $f_{d,q,w}$ in Theorem~\ref{thm:tree-main}. Later we will use the very same idea to develop the sibling method. The starting point is the following simple identity that we call matrix scaling. If $A\in \mathbb{R}^{k\times k}$ and $\nu\in \mathbb{R}^k$, then for any $d$-regular graph $G$ we have 
\begin{equation} \label{scaling-identity}
Z_G(A,\nu)=Z_G(A',\nu'),
\end{equation}
where
$$A'=\left(\begin{array}{ccccc} a_{1,1}\eta_1^2 & a_{1,2}\eta_1 & \dots & a_{1,k}\eta_1\\
a_{2,1}\eta_1 & a_{2,2} & \dots & \vdots \\
\vdots & \vdots & \ddots &  a_{k-1,k}\\ 
a_{k,1}\eta_1 & \hdots &   a_{k,k-1} & a_{k,k}
\end{array}\right)
\ \ \text{and}\ \ 
\nu'=\left(\begin{array}{c} \nu_1\eta_1^{-d} \\
\nu_2 \\
\vdots \\
\nu_k
\end{array}\right)
$$
for $\eta_1 \neq 0$. 
We will refer to this identity as scaling identity.

It simply relies on the observation that the contribution of spin $1$ to the edges is canceled at the end vertex by the external field.  Naturally, we can scale all rows and columns at once, thus resulting the matrix $(a_{i,j}\eta_i\eta_j)_{1\leq i,j\leq k}$ and vector $(\nu_i\eta_i^{-d})_{1\leq i\leq k}$.

The next idea is that if we want a crude estimate of $Z_G(A,\underline{\nu})$, then a first attempt might be to use the rank-$1$ matrix $A^{(1)}$ whose all elements are the weighted average
$$\frac{\sum_{1\leq i,j\leq k}a_{i,j}\nu_i\nu_j}{\left( \sum_{1\leq i\leq k}\nu_i\right)^2}.$$
Then
$$Z_G(A^{(1)},\nu)=\left( \sum_{1\leq i\leq k}\nu_i\right)^{v(G)}\left(\frac{\sum_{1\leq i,j\leq k}a_{i,j}\nu_i\nu_j}{\left( \sum_{1\leq i\leq k}\nu_i\right)^2}\right)^{e(G)}.$$
For example, Sidorenko's conjecture \cite{sidorenko1991Inequalities} asserts that for any bipartite graph $G$, non-negative matrix $A$ and non-negative vector $\nu$ we have $Z_G(A,\nu)\geq Z_G(A^{(1)},\nu)$. Another conjecture of Sidorenko \cite{sidorenko2021Inequalities} asserts that this inequality is true for any graph $G$ if $A$ is not only non-negative, but positive semi-definite. In spite of the fact that Sidorenko's conjecture in the bipartite case was recently refuted, the idea behind the conjecture is still a useful guiding principle. Together with the matrix scaling idea we arrive to the idea of comparing $Z_G(A,\underline{\nu})$ with
$$\max_{\eta_1,\dots ,\eta_k}\frac{\left(\sum_{1\leq i,j\leq k}a_{i,j}\eta_i\eta_j\nu_i\eta_i^{-d}\nu_j\eta_j^{-d}\right)^{e(G)}}{\left(\sum_{1\leq i\leq k}\nu_i\eta_i^{-d}\right)^{2e(G)-v(G)}}.$$
Introducing $\rho_i=\eta_i^{-(d-1)}$ and remembering that $2e(G)=dv(G)$ for a $d$-regular graph $G$ we get that we should compare $Z_G(A,\underline{\nu})^{1/v(G)}$ with
$$\Phi_{d,A,\underline{\nu}}:=\sup_{\rho_1,\dots ,\rho_k}\frac{\left(\sum_{1\leq i,j\leq k}a_{i,j}\nu_i\nu_j\rho_i\rho_j\right)^{d/2}}{\left(\sum_{1\leq i\leq k}\nu_i\rho_i^{d/(d-1)}\right)^{d-1}}.$$
Specializing it to the matrix $A_{q,w}$ and $\nu=\mathbf{1}$, and considering only vectors of the form $\mathbf{\rho}=(\rho,\mathbf{1})$ we arrive to the expression
$$f_{d,q,w}(\rho)=\frac{\left((\rho^2+q-1)(1+w)+2\rho(q-1)+(q-1)(q-2)\right)^{d/2}}{\left(\rho^{d/(d-1)}+q-1\right)^{d-1}}.$$
While this heuristic assumed integer $q$, we will use this function even if $q$ is not an integer.

\subsection{Prediction and calculus} \label{ssect: prediction}

In this section, we study the function $f_{d,q,w}(\rho)$ in more depth. As we have seen, this function plays a major role in Theorems~\ref{thm:tree-main}.
Throughout this section we assume $d\geq 3, q,w>0$. To understand the extreme values of $f_{d,q,w}$, we can compute

\begin{align*}
\frac{\partial}{\partial\rho}\ln f_{d,q,w}(\rho)&=d\left(\frac{(1+w)\rho+q-1}{(\rho^2+q-1)(1+w)+2\rho(q-1)+(q-1)(q-2)}-\frac{\rho^{1/(d-1)}}{\rho^{d/(d-1)}+q-1}\right)\\
&=d(q-1)\frac{((1+w)\rho+q-1)-\rho^{1/(d-1)}(\rho+w+q-1)}{(\rho^{d/(d-1)}+q-1)((\rho^2+q-1)(1+w)+2\rho(q-1)+(q-1)(q-2))} 
\end{align*}
which shows that for $q\neq 1$ we have
\begin{equation} \label{fdqwr-derivative}\frac{\partial}{\partial\rho}\ln f_{d,q,w}(\rho)\bigg|_{\rho=R}=0\ \ \text{if and only if}\ \ R=\left(\frac{(1+w)R+q-1}{R+w+q-1}\right)^{d-1}.
\end{equation}
Clearly, $R=1$ is always a solution of this equation. 
First, we show that if $0\leq q\leq 2$ and $w\leq \frac{q}{d-2}$, then there is no other solution $R>1$ of this equation. In fact, we show that for $R>1$ we have
$$R^{1/(d-1)}>\frac{(1+w)R+q-1}{R+w+q-1}.$$
In  other words, the derivative $\frac{\partial}{\partial\rho}\ln f_{d,q,w}(\rho)$ is positive if $0<q<1$ and negative if $q>1$, because of the term $q-1$.

The derivative of a rational function $\frac{ax+b}{cx+d}$ is $\frac{ad-bc}{(cx+d)^2}$. Applying it to $\frac{(1+w)R+q-1}{R+w+q-1}$ with variable $w$ we immediately see that
$$\frac{(1+w)R+q-1}{R+w+q-1}\leq \frac{(1+\frac{q}{d-2})R+q-1}{R+\frac{q}{d-2}+q-1}.$$
Next applying the same observation to the right hand side with variable $q$ we see that 
$$\frac{(1+\frac{q}{d-2})R+q-1}{R+\frac{q}{d-2}+q-1}\leq \frac{(1+\frac{2}{d-2})R+2-1}{R+\frac{2}{d-2}+2-1}=\frac{\frac{d}{d-2}R+1}{R+\frac{d}{d-2}}.$$
So it is enough to show that
$$\frac{\frac{d}{d-2}R+1}{R+\frac{d}{d-2}}<R^{1/(d-1)}.$$
This is equivalent with
$$\frac{d}{d-2}R+1<R^{d/(d-1)}+\frac{d}{d-2}R^{1/(d-1)}.$$
By introducing the variable $y=R^{1/(d-1)}$ we need to show that $\frac{d}{d-2}y^{d-1}+1<y^d+\frac{d}{d-2}y$. The two sides are equal if $y=1$ and their derivatives satisfy the inequality $\frac{d(d-1)}{d-2}y^{d-2}<dy^{d-1}+\frac{d}{d-2}$. Indeed, after multiplying by $\frac{d-2}{d(d-1)}$ we can apply a weighted arithmetic-geometric mean inequality to the numbers $y^{d-1}$ and $1$ with weights $\frac{d-2}{d-1}$ and $\frac{1}{d-1}$. 

Next, we show that if $q>0$ and $w> \frac{q}{d-2}$, then there is precisely one $R>1$ solution of Equation~\eqref{fdqwr-derivative}. (Here we do not assume that $0<q<2$, we can allow $q>2$ too.) First, we show that it has at least one solution. Again using the substitution $y=R^{1/(d-1)}$, Equation~\eqref{fdqwr-derivative} is equivalent with
$$g(y):=y(y^{d-1}+w+q-1)-((1+w)y^{d-1}+q-1)=0.$$
When $y$ is large, the function $g(y)$ is clearly positive. When $y=1+\varepsilon$, then $y^k=1+k\varepsilon +O(\varepsilon^2)$, and so
\begin{align*}
y(y^{d-1}+w+q-1)-((1+w)y^{d-1}+q-1)&=(d+(w+q-1)-(d-1)(1+w))\varepsilon+O(\varepsilon^2)\\
&=(q-(d-2)w)\varepsilon+O(\varepsilon^2)
\end{align*}
is negative for small $\varepsilon>0$. Thus there must be at least one solution $R>1$ of the Equation~\eqref{fdqwr-derivative}. Next we show that $g(y)$ has at most one solution $y>1$. If it has more than one solution, then either it has at least three solution $1<y_1<y_2<y_3$, or it has two solutions $1<y_1<y_2$ and $g'(y_1)$ or $g'(y_2)$ is $0$ (which means that with multiplicity this is at least three solutions again), since $g(y)$ is negative if $y=1+\varepsilon$ for small $\varepsilon$, and positive for large $y$. In both cases, this means that with multiplicity its derivative has at least three zeros on the interval $(1,y_3)$ and its second derivative has at least two zeros with multiplicity on the same interval. But 
$$g''(y)=d(d-1)y^{d-2}-(1+w)(d-1)(d-2)y^{d-3}=(d-1)y^{d-3}(dy-(d-2)(1+w))$$ 
has at most one zero, namely $\frac{d-2}{d}(1+w)$ (which might not even larger than $1$), contradiction.  So $g(y)$ has exactly one zero $y>1$. We also see from the formula for $\frac{\partial}{\partial\rho}\ln f_{d,q,w}(\rho)$  that for $R=1+\varepsilon$ for small $\varepsilon>0$ that the derivative is negative for $0<q<1$ and positive for $q>1$. 

This means that for $0<q<1$ the minimum of $f_{d,q,w}(\rho)$ for $\rho>1$ is attained at this unique solution of Equation~\eqref{fdqwr-derivative} for $R>1$, while for $q>1$  the maximum of $f_{d,q,w}(\rho)$ for $\rho>1$ is attained at this unique solution of Equation~\eqref{fdqwr-derivative} for $R>1$.

\subsection{Local convergence} In this section, we recall a very basic fact about local convergence.

\begin{lemma}[Component density]\label{lem:component-density}
For every bounded-degree locally convergent sequence, both
$e(G_n)/v(G_n)$ and $k(G_n)/v(G_n)$ converge. If the local limit is
supported on infinite graphs, then $k(G_n)/v(G_n)\to0$.
\end{lemma}
\begin{proof}
For the first ratio,
\begin{equation}\label{eq:edge-density}
 \frac{e(G)}{v(G)}=\frac{1}{2v(G)}\sum_{v\in V(G)}d_G(v).
\end{equation}
For the second, if $C_G(v)$
is the component of $v$, then
\[
 \frac{k(G)}{N}=\frac{1}{N}\sum_v\frac{1}{|C_G(v)|}.
\]
The truncated average
\[
 \kappa_L(G)=\frac{1}{N}\sum_v
 \frac{\mathbf{1}_{\{|C_G(v)|\leq L\}}}{|C_G(v)|}
\]
is local, and
\begin{equation}\label{eq:component-error}
 0\leq \frac{k(G)}{N}-\kappa_L(G)\leq \frac{1}{L+1}.
\end{equation}
Take $n\to\infty$, then $L\to\infty$. If every limiting component is
infinite, each fixed-$L$ truncated limit is zero.
\end{proof}

\subsection{Conventions at zero and component densities}
The distinction between $Z_G(0,w)$ and $\overline Z_G(0,w)$ is essential.
For a nonempty graph the former is zero, so $p_G(0,w)=-\infty$ in the
extended-real sense. We do not identify this literal value with a
nonzero one-sided thermodynamic limit as $q\downarrow0$. The second
quantity in~\eqref{eq:normalized-q-zero}, and the joint scaling
$q^{-N}Z_G(q,q\lambda)$ used for forests, are different boundary normalizations.
Unless explicitly stated otherwise, assertions involving a finite
random-cluster entropy use $q>0$. In
Corollary~\ref{thm:connected-boundary}, $w>0$ is retained at $q=0$.

\section{Combinatorial approximation}\label{sec:approximations}

In this section, we revisit an idea called combinatorial approximation that was already developed in the papers \cite{BBC,BC}. The idea is to compare a partition function $Z_G$ with another quantity $\Zapp_G$ that is  itself a partition function, but a partition function of a simpler model. We write
$Z_G\sim\Zapp_G$ on a class of locally tree-like sequences if both
quantities are positive there and
\[
 \frac1{v(G_n)}\bigl(\ln Z_{G_n}-\ln\Zapp_{G_n}\bigr)\longrightarrow0
\]
for every sequence in the class. This notation does not, by itself,
assert existence of either limiting entropy. Its usefulness is that
convergence and the value of a limit can be transferred once one of the
two sides is understood.

\subsection{The class of approximating spin models} In this section, we introduce a class of spin models whose partition functions are natural candidates for the role $\Zapp_G$ approximating the partition function of the random cluster model $Z_G(q,w)$.

Let $\gamma=(\gamma_1,\ldots,\gamma_k)$ with all $\gamma_j\ne0$, and let
$\nu=(\nu_1,\ldots,\nu_k)$. Define
\begin{equation}\label{eq:approx-matrix}
 A_{w,\gamma}=J+\diag(w/\gamma_1,\ldots,w/\gamma_k)=\left(\begin{array}{ccccc} 1+\frac{w}{\gamma_1} & 1 & \dots & 1\\
1 & 1+\frac{w}{\gamma_2} & \dots & \vdots\\
\vdots & \vdots & \ddots &   1 \\ 
1 & \hdots &   1 & 1+\frac{w}{\gamma_k}
\end{array}\right)
\end{equation}
and
\begin{equation} \label{eq:approx-partition2}
\Zapp_G(\gamma,\nu;w)=Z_G(A_{w,\gamma},\nu).
\end{equation}
The entries and weights may be complex; positivity will only be claimed
in explicitly justified parameter regions. When $\gamma=\nu$, we
abbreviate the notation to $\Zapp_G(\gamma;w)$. We shall usually assume
$\sum_j\gamma_j=q$.

\begin{theorem}[Component expansions]\label{thm:component-expansion}
For every graph $G$ we have
\begin{equation}\label{eq:approx-component}
 \Zapp_G(\gamma,\nu;w)
 =\sum_{A\subseteq E(G)}w^{|A|}
  \prod_{C\in\mathcal K_G(A)}
       \left(\sum_{j=1}^k\nu_j^{v(C)}\gamma_j^{-e(C)}\right).
\end{equation}
Let $\Pc(G)$ denote the partitions of $V(G)$ into nonempty sets $S$
for which $G[S]$ is connected. Then also
\begin{equation}\label{eq:approx-partition}
 \Zapp_G(\gamma,\nu;w)
 =\sum_{\pi\in\Pc(G)}\prod_{S\in\pi}
  \left[\sum_{j=1}^k\nu_j
    \left(\frac{\nu_jw}{\gamma_j}\right)^{|S|-1}
    T_{G[S]}\left(1,1+\frac w{\gamma_j}\right)\right].
\end{equation}
\end{theorem}
\begin{proof}
In the following computation, for each edge we expand its interaction as
$1+(w/\gamma_j)\mathbf1_{\{\varphi(u)=\varphi(v)=j\}}$.
The chosen second terms form an edge set $A$. Each component $C$ of $A$
has one spin $j$ and contributes
$\nu_j^{v(C)}\gamma_j^{-e(C)}w^{e(C)}$. Finally, summing its spin proves
\eqref{eq:approx-component}:
\begin{align*}
Z_G(A_{w,\underline{\gamma}},\underline{\nu})&=\sum_{\varphi: V(G)\to [k]}\prod_{(u,v)\in E(G)}(A_{w,\underline{\gamma}})_{\varphi(u),\varphi(v)}\prod_{v\in V(G)}\nu_{\varphi(v)}\\
&=\sum_{\varphi: V(G)\to [k]}\prod_{j=1}^k\left(1+\frac{w}{\gamma_j}\right)^{|E(G[\varphi^{-1}(j)])|}\nu_j^{|\varphi^{-1}(j)|}\\
&=\sum_{\varphi: V(G)\to [k]}\prod_{j=1}^k\left(\sum_{A_j\subseteq E(G[\varphi^{-1}(j)])}\left(\frac{w}{\gamma_j}\right)^{|A_j|}\nu_j^{|\varphi^{-1}(j)|}\right)\\
&=\sum_{A\subseteq E(G)}w^{|A|}\prod_{C\in \mathcal K_G(A)}\left(\sum_{j=1}^k\nu_j^{v(C)}\gamma_j^{-e(C)}\right).
\end{align*}
Since $\bigcup_{C\in K(A)}E(C)=A$ we may write the last line as
$$Z_G(A_{w,\underline{\gamma}},\underline{\nu})=\sum_{A\subseteq E(G)}\prod_{C\in \mathcal K(A)}\left(\sum_{j=1}^k\nu_j^{v(C)}\left(\frac{w}{\gamma_j}\right)^{e(C)}\right).$$

Next let us partition the sets $A\subseteq E(G)$ with respect to vertex sets of their connected components $C\in \mathcal K(A)$. Suppose that the vertex sets of the connected components are $S_1,\dots ,S_r$. Let $\mathcal{C}(S_t)$ be the connected edge sets with vertex set $S_t$. Using that
$$T_H(1,1+t)=t^{1-v(H)}\sum_{B\in \mathcal{C}(H)}t^{|B|}$$
we get that
$$\sum_{B\in \mathcal{C}(S_t)}\nu_j^{v(B)}\left(\frac{w}{\gamma_j}\right)^{e(B)}=\nu_j\left(\frac{\nu_jw}{\gamma_j}\right)^{|S_t|-1}T_{G[S_t]}\left(1,1+\frac{w}{\gamma_j}\right).$$
Hence
$$\Zapp_G(\gamma,\nu;w)
 =\sum_{\pi\in\Pc(G)}\prod_{S\in\pi}
  \left[\sum_{j=1}^k\nu_j
    \left(\frac{\nu_jw}{\gamma_j}\right)^{|S|-1}
    T_{G[S]}\left(1,1+\frac w{\gamma_j}\right)\right].$$
\end{proof}

If $\gamma=\nu$ and $\sum_j\gamma_j=q$, every tree component has weight
$q$. Let $k_F(A)$ count the tree components, and let
$L_1,\ldots,L_{\ell(A)}$ be the other components. Then
\begin{equation}\label{eq:tree-cyclic-expansion}
 \Zapp_G(\gamma;w)=
 \sum_{A\subseteq E(G)}q^{k_F(A)}w^{|A|}
 \prod_{i=1}^{\ell(A)}\left(\sum_j\gamma_j^{v(L_i)-e(L_i)}\right).
\end{equation}
For comparison, the exact random-cluster component-partition identity is
\begin{equation}\label{eq:rc-partition}
 Z_G(q,w)=\sum_{\pi\in\Pc(G)}\prod_{S\in\pi}
 q w^{|S|-1}T_{G[S]}(1,1+w).
\end{equation}
Thus the approximations are exact on all forests. The only discrepancy
comes from components containing cycles.

\subsection{Rank-one, rank-two and rank-three approximations}
The rank-one choice $\gamma=(q)$ gives
\begin{equation}\label{eq:rank-one-graph}
 Z_G^{(1)}(q,w)=q^N\left(1+\frac{w}{q}\right)^m.
\end{equation}
It obeys $Z_G^{(1)}\leq Z_G$ for $q\geq1,w\geq0$, with the inequality
reversed for $0<q\leq1$. Indeed, if
$r(A)=|A|-N+k_G(A)\geq0$ is the cycle rank, then
$q^{k_G(A)}=q^{N-|A|}q^{r(A)}$. The bounds need not be asymptotic
equalities for an arbitrary locally tree-like sequence at arbitrary
parameters.

The rank-two choice is $\gamma=(1,q-1)$, where $q\ne1$:
\begin{align}
 \Ztwo_G(q,w)&=Z_G\left(
 \begin{pmatrix}1+w&1\\1&1+\frac{w}{q-1}\end{pmatrix},\begin{pmatrix} 1 \\ q-1\end{pmatrix}\right),
 \label{eq:rank-two-definition}\\
 \Ztwo_G(q,w,e^B)&=Z_G\left(
 \begin{pmatrix}1+w&1\\1&1+\frac{w}{q-1}\end{pmatrix},\begin{pmatrix} e^B \\ q-1\end{pmatrix}\right).
 \label{eq:rank-two-field}
\end{align}
In zero field,
\begin{equation}\label{eq:rank-two-cyclic}
 \Ztwo_G(q,w)=\sum_{A\subseteq E(G)}q^{k_F(A)}w^{|A|}
 \prod_{i=1}^{\ell(A)}\bigl(1+(q-1)^{v(L_i)-e(L_i)}\bigr),
\end{equation}
and the block weight in~\eqref{eq:approx-partition} is
\begin{equation}\label{eq:rank-two-block}
 w^{|S|-1}\left[T_{G[S]}(1,1+w)
 +(q-1)T_{G[S]}\left(1,1+\frac w{q-1}\right)\right].
\end{equation}
For $q\geq2$, these formulas are the rank-two approximation of~\cite{BBC}.
The field version is studied in~\cite{can2025random}.

The rank-three choice $\gamma=(1,-1,q)$ gives
\begin{equation}\label{eq:rank-three-definition}
 \Zthree_G(q,w)=\Zapp_G((1,-1,q);w).
\end{equation}
Its block weight is
\begin{equation}\label{eq:rank-three-block}
 w^{|S|-1}\left[T_{G[S]}(1,1+w)-T_{G[S]}(1,1-w)
                +qT_{G[S]}\left(1,1+\frac{w}{q}\right)\right].
\end{equation}
The negative spin weight does not, in the parameter range below, prevent
this partition function from being positive.

\begin{lemma}[Counting exceptional components]\label{lem:cyclic-components}
Suppose $G$ is simple and $g\geq3$. The number of cyclic components of
any spanning subgraph is at most
\[
 M_g(G):=N/g+L(G,g).
\]
The same bound holds for the number of blocks $S$ of any vertex partition
for which $G[S]$ is connected and contains a cycle.
\end{lemma}
\begin{proof}
Every such component or block either has at least $g$ vertices, or
contains a cycle of length less than $g$. Large components are disjoint,
so there are at most $N/g$ of them. Each remaining component contains a
distinct short cycle, because the components are vertex-disjoint.
\end{proof}

\begin{theorem}[Rank-two comparison]\label{thm:rank-two-bounds}
Let $G$ be a simple graph and $g\geq3$.
If $q\geq2,w\geq0,B\geq0$, then
\begin{equation}\label{eq:rank-two-large-q}
 \Ztwo_G(q,w,e^B)\leq Z_G(q,w,e^B)
 \leq q^{M_g(G)}\Ztwo_G(q,w,e^B).
\end{equation}
If $0<q<1,w\geq0$ and $q\leq2/(w+2)$, then
\begin{equation}\label{eq:rank-two-small-q}
 Z_G(q,w)\leq\Ztwo_G(q,w)
 \leq\left(\frac{2-q}{q}\right)^{M_g(G)}Z_G(q,w).
\end{equation}
In each stated region, $Z_G\sim\Ztwo_G$ on bounded-degree locally
tree-like sequences.
\end{theorem}
\begin{proof}
Put $s=q-1$. For a tree component $C$, the exact and rank-two field
weights are both $e^{Bv(C)}+s$. For a cyclic component and $q\geq2$,
\[
 e^{Bv(C)}+s^{v(C)-e(C)}
 \leq e^{Bv(C)}+s
 \leq q\bigl(e^{Bv(C)}+s^{v(C)-e(C)}\bigr),
\]
because $s\geq1$, $v(C)-e(C)\leq0$ and $e^{Bv(C)}\geq1$.
Multiply over components and apply Lemma~\ref{lem:cyclic-components}.

For $0<q<1$, set $a=1+w$ and $b=1+\frac{w}{q-1}$. The parameter condition is
equivalent to $|b|\leq a$. Positivity of the coefficients of the Tutte
polynomial gives
\[
 |T_H(1,b)|\leq T_H(1,a).
\]
Consequently, for every connected induced block $H$,
\[
 qT_H(1,a)\leq T_H(1,a)+(q-1)T_H(1,b)
 \leq(2-q)T_H(1,a).
\]
For a tree block both sides coincide with the middle expression $q$.
Apply this comparison to~\eqref{eq:rank-two-block} and
\eqref{eq:rc-partition}, using the same exceptional-block count.
For a locally tree-like sequence, divide logarithms by $N$, let
$n\to\infty$ with $g$ fixed, and then let $g\to\infty$.
\end{proof}

\begin{proposition}[A quantitative rank-three comparison]\label{prop:rank-three}
Let $q\geq1$ and $w>0$. Put
\[
 a_{q,w}=\min\left\{1,\frac{1-|1-w|/(1+w)}q\right\},\qquad
 b_q=\frac{q+2}{q}.
\]
Then $a_{q,w}>0$ and
\begin{equation}\label{eq:rank-three-bounds}
 a_{q,w}^{M_g(G)}Z_G(q,w)\leq\Zthree_G(q,w)
 \leq b_q^{M_g(G)}Z_G(q,w).
\end{equation}
In particular $\Zthree_G(q,w)\sim Z_G(q,w)$ for locally tree-like
bounded-degree sequences. At $w=0$ equality holds.
\end{proposition}
\begin{proof}
Write $T_H(1,y)=\sum_{j\geq0}a_j y^j$, with $a_j\geq0$.
Relative to $T_H(1,1+w)$, the bracket in~\eqref{eq:rank-three-block}
is a weighted average of
\[
 f_j=1-\left(\frac{1-w}{1+w}\right)^j
       +q\left(\frac{1+w/q}{1+w}\right)^j.
\]
Here $f_0=q$, and for $j\geq1$,
\[
 1-\frac{|1-w|}{1+w}\leq f_j\leq q+2.
\]
Thus the ratio to the exact block weight lies in $[a_{q,w},b_q]$.
It is exactly one on tree blocks. The assertion follows by multiplying
these bounds in the connected-partition expansion and applying
Lemma~\ref{lem:cyclic-components}.
\end{proof}
This makes precise the rank-three observation in the combinatorial
approximation framework. Combined with Theorem~\ref{thm:tree-main}, it
also determines the limiting normalized logarithm of this signed
rank-three partition function on regular-tree sequences. The proof in
Section~\ref{sec:middle-q} uses interpolation rather than a direct
analysis of the signed spin model.

\subsection{Recursion for combinatorial approximations}

In this section, we show why our candidates for combinatorial approximations are natural. We show that the approximations $Z_G(A_{w,\gamma},\nu)$ for $\gamma=\nu$ satisfy almost the same recursion as $Z_G(q,w)$.

The following lemma is well-known.

\begin{lemma} \label{lemma:RC-recursion}
Let $G$ be a graph. Let $G-e$ be the graph obtained from $G$ by deleting the edge $e$, and let $G/e$ be the graph obtained from $G$ by contracting the edge $e$. Suppose that $e$ is not a loop. Then
$$Z_G(q,w)=Z_{G-e}(q,w)+wZ_{G/e}(q,w).$$
\end{lemma}

Next, we show that $Z_G(A_{w,\gamma},\nu)$ satisfies almost the same recursion if $\gamma=\nu$.

\begin{lemma} \label{lemma:approximation-recursion}
Let $G$ be a graph. Let $G-e$ be the graph obtained from $G$ by deleting the edge $e$, and let $G/e$ be the graph obtained from $G$ by contracting the edge $e$. Suppose that $\gamma=\nu$. Then for any non-loop $e\in E(G)$ we have
$$Z_G(A_{w,\gamma},\nu)=Z_{G-e}(A_{w,\gamma},\nu)+wZ_{G/e}(A_{w,\gamma},\nu).$$
\end{lemma}

\begin{proof} Let us introduce the notation
$$Z_G(\{A^f\}_{f\in E},\nu)=\sum_{\varphi:V\to [k]}\prod_{f=(u,v)\in E}A^f_{\varphi(u),\varphi(v)}\prod_{v\in V}\nu_{\varphi(v)}.$$
Note that this is multilinear in $A^f$, that is, if $A_e=B_e+C_e$ at some edge $e$, then
$$Z_G(\{A^f\}_{f\neq e}\cup\{A_e\},\nu)=Z_G(\{A^f\}_{f\neq e}\cup\{B_e\},\nu)+Z_G(\{A^f\}_{f\neq e}\cup \{C_e\},\nu).$$
If $A^f=A_{w,\gamma}$ for all $f\in E(G)$ and $B^e=J$ and $C^e=\mathrm{diag}(\{\frac{w}{\gamma_j}\})$, then
$Z_G(\{A^f\}_{f\in E},\nu)=Z_G(A_{w,\gamma},\nu)$ and $Z_G(\{A^f\}_{f\neq e}\cup\{B_e\},\nu)=Z_{G-e}(A_{w,\gamma},\nu)$. Finally, $Z_G(\{A^f\}_{f\neq e}\cup\{C_e\},\nu)=wZ_{G/e}(A_{w,\gamma},\nu)$ since if $e=(v_1,v_2)$, then only those terms have non-zero contributions for which $\varphi(v_1)=\varphi(v_2)$. If  $\varphi(v_1)=\varphi(v_2)=j$, then its contribution is $\gamma_j^2\frac{w}{\gamma_j}$ times the contribution of the remaining edges and vertices. In $G/e$ the contribution is $\gamma_j$ times exactly the same contribution. So independently of $j$, we need an extra multiplicative factor $w$. This completes the proof.
\end{proof}

\subsection{Monotonicity along a fixed Tutte coordinate} The following lemma combined with the sibling method will give a short proof of Theorem~\ref{thm:tree-main} in the regime $q>2$ and $w\leq w_c$. It also points out an important limitation of the rank-$2$ approximation in the regime $1<q<2$, 

\begin{lemma}\label{lem:fixed-x-monotonicity}
Fix $x>1$. The function $w^{-N}Z_G((x-1)w,w)$ is increasing for $w>0$.
The corresponding rank-two expression is decreasing on
$1/(x-1)<w\leq2/(x-1)$ and increasing on $w\geq2/(x-1)$.
Here increasing and decreasing allow equality.
\end{lemma}
\begin{proof}
The exact expression is $(x-1)^{k(G)}T_G(x,1+w)$, so its monotonicity follows
from the nonnegative coefficients of $T_G$.

For rank two, the connected-block factors after division by $w^N$ are
\[
 \frac1w\left[T_H(1,1+w)+((x-1)w-1)
     T_H\left(1,1+\frac{w}{(x-1)w-1}\right)\right].
\]
Since $T_H(1,1+z)$ has nonnegative coefficients, each is a nonnegative
linear combination of
\[
 w^k+\left(\frac{w}{(x-1)w-1}\right)^k,\qquad k\geq-1.
\]
For $k=-1,0$ these expressions are constant. For $k\geq1$ their
derivatives are
\[
 kw^{k-1}\left(1-((x-1)w-1)^{-k-1}\right),
\]
which have the asserted sign. All factors are positive on the stated
intervals, so their products and sums have the same monotonicity.
\end{proof}
This is an obstruction to using the unmodified rank-two approximation
throughout $1<q<2$: along a fixed $x$, the normalized exact and
approximate models move in opposite directions in that interval unless
the limiting value is constant there.

\subsection{The pseudoforest limit and its recursion}
Let $\PF(G)$ be the edge sets whose components contain at most one cycle.
For $A\in\PF(G)$, let $c_1(A)$ be the number of unicyclic components and
$k_F(A)$ the number of tree components. Put
\begin{equation}\label{eq:pseudoforest-polynomial}
 \mathscr R_G(x)=\sum_{A\in\PF(G)}(x-1)^{k_F(A)}2^{c_1(A)}
 =\sum_{A\in\PF(G)}(x-1)^{N-|A|}2^{c_1(A)}.
\end{equation}
We use $\mathscr R_G$ rather than $R_G$ to distinguish this polynomial
from the reciprocal magnetic-field polynomial in the next section.
It is the pseudoforest approximation used in~\cite{BC}.

\begin{proposition}\label{prop:pseudoforest-limit}
For every fixed graph $G$,
\begin{equation}\label{eq:pseudoforest-limit}
 \lim_{\varepsilon\to0}\varepsilon^{-N}
 \Ztwo_G((x-1)\varepsilon,\varepsilon)=\mathscr R_G(x).
\end{equation}
\end{proposition}
\begin{proof}
In~\eqref{eq:rank-two-cyclic}, the power of $\varepsilon$ before division
is $|A|+k_F(A)\geq N$. Equality holds precisely for pseudoforests.
A unicyclic component has $v=e$, so its factor tends to $2$. All components
with more cycles leave a positive power of $\varepsilon$, and their
remaining factors are finite because $q-1\to-1$. This proves the limit.
\end{proof}

\section{The random cluster model for \texorpdfstring{$0<q<1$}{0<q<1}}\label{sec:small-q}

In this section, we will investigate the partition function of the random cluster model with external field. 
This section is aimed at proving Theorem~\ref{thm:local-small-q}. The main observation is that the external-field random cluster partition function has a polymer representation with negative activities, thus Scott--Sokal's theorem gives a zero-free polydisc.

Let us define, for a finite graph $G=(V,E)$, the \emph{multivariate} partition function
\[
     \widetilde Z_G(q,w;\mathbf z)=\sum_{A\subseteq E}w^{|A|}
       \prod_{C\in\mathcal K_G(A)}\bigl(1+(q-1)\mathbf z_C\bigr),
     \qquad \mathbf z_C=\prod_{v\in C}z_v,
\]
Here $\mathcal K_G(A)$ includes isolated vertices. In particular,
\[
     \widetilde Z(q,w;e^{-B}\mathbf{1})=e^{-BN}Z_G(q,w,e^B),\quad \widetilde Z_G(q,w;\mathbf1)=Z_G(q,w),\quad
     \widetilde Z_G(q,w;\mathbf0)=(1+w)^{e(G)}.
\]

For a multi-index $\alpha\in\mathbb Z_{\geq0}^{V(G)}$, write
$|\alpha|=\sum_v\alpha_v$,
$\operatorname{supp}\alpha=\{v:\alpha_v>0\}$, and
$\mathbf z^\alpha=\prod_v z_v^{\alpha_v}$.

We will show that

\begin{theorem}\label{thm:D_stable}
 Let $0<q<1$ and $w>0$. For every finite graph $G$ there exists a $\varepsilon_G>0$ such that the multivariate partition function $\widetilde Z_G(q,w;\mathbf z)$ is nonzero whenever $|z_v|\le 1+\varepsilon_G$ for all $v\in V(G)$.

  Moreover, all Taylor coefficients of
 \[
  -\log\frac{\widetilde Z_G(q,w;\mathbf z)}{(1+w)^{e(G)}}
  =\sum_{\alpha\ne0}c_\alpha(G)\mathbf z^\alpha
 \]
 are nonnegative. A coefficient $c_\alpha(G)$ vanishes unless  $G[\operatorname{supp}\alpha]$ is connected; when it does not vanish,  it is determined by that induced subgraph together with the degrees,  in $G$, of its vertices. Consequently, for every fixed $j\geq1$,
 \[
   \frac1{v(G)}[t^j]\left(-\log
          \frac{\widetilde Z_G(q,w;t\mathbf1)}{(1+w)^{e(G)}}\right)
 \]
 is an average of a bounded function of rooted radius-$(j+1)$ neighborhoods on every bounded-degree class.
\end{theorem}

First let us show how Theorem~\ref{thm:D_stable} implies Theorem~\ref{thm:local-small-q}.
\begin{proof}[Proof of Theorem~\ref{thm:local-small-q}]

Let $(G_n)$ be a bounded-degree \BS-convergent graph sequence. Let us write
\[R_G(t)=\frac{\widetilde Z_G(q,w;t\mathbf{1})}{(1+w)^{e(G)}}=\prod_{i=1}^{v(G)}(1-t\xi_i),\]
where $\{\xi_i\}_{i=1}^{v(G)}$ are the roots of $t^{v(G)}R_G(1/t)$. Let $\rho_G$ be the uniform probability distribution on the multiset $\{\xi_i\}_{i=1}^{v(G)}$, i.e. $\rho_{G}=\tfrac{1}{v(G)}\sum_{i}\delta_{\xi_i}$.

    By Theorem~\ref{thm:D_stable}, $\rho_G$ is supported in the unit disk  $B_1(0)\subseteq\mathbb C$. Moreover, for every $j\geq1$,
    \begin{equation}\label{eq:small-q-root-moment}
        M_j(G):=\int x^j\,d\rho_G(x)
            =\frac{j}{v(G)}[t^j]\bigl(-\log R_G(t)\bigr).
    \end{equation}
    The connected-support statement in Theorem~\ref{thm:D_stable} shows that $M_j(G_n)$ converges for each $j$, since it is an average of a bounded rooted-neighborhood statistic (cf.~\cite{CF}).

    For $0\le t<1$ we have
    \begin{equation}
        \phi_G(t):=\frac{1}{v(G)}\log R_G(t)=\int \log(1-tx)~d\rho_{G}(x)=-\sum_{j\ge 1}\frac{t^j}{j}M_j(G).
    \end{equation}
    Fix $0<\varepsilon<1$. Then for any $0\le t\le 1$ we have
    \[
        \phi_G((1-\varepsilon)t)=-\sum_{j\ge 1}\frac{(1-\varepsilon)^jt^j}{j}M_j(G).
    \]
    Since $|M_j(G)|\le 1$, for any $K\ge 1$ the tail satisfies
    \[
        \left|-\sum_{j> K}\frac{(1-\varepsilon)^jt^j}{j}M_j(G)\right|\le \frac{(1-\varepsilon)^{K+1}}{\varepsilon(K+1)}
    \]
    Since $M_j(G_n)$ converges, it follows that $\phi_{G_n}((1-\varepsilon)t)$ converges uniformly on $[0,1]$.

    On the other hand, by Theorem~\ref{thm:D_stable} the Taylor coefficients of $-\log R_G(t)$ are nonnegative, so $-\phi'_G(t)$ is non-decreasing on $[0,1]$. The derivative at $t=1$ is 
    \begin{equation}\label{eq:small-q-endpoint-derivative}
    -\phi'_G(1)=\frac{1-q}{q},
    \end{equation}
    since
    \begin{align}
        -\phi'_G(1)&=\frac{-R_G'(1)}{v(G)R_G(1)}\notag\\
        &=\frac{-1}{v(G)R_G(1)(1+w)^{e(G)}}\sum_{A\subseteq E(G)}w^{|A|}\left(-\frac{1-q}{q}\sum_{C\in\mathcal
        K_G(A)}v(C)\right)q^{|\mathcal{K}_G(A)|}\notag\\
        &=\frac{-1}{v(G)R_G(1)}\cdot\frac{q-1}{q}v(G)R_G(1)\notag\\
        &=\frac{1-q}{q}.
    \end{align}
    This means that for any graph $G$ and for any $0\le t\le 1$ we have
    \[
        0\le -\phi_G'(t)\le \frac{1-q}{q}
    \]
    and hence
    \[
        \sup_{0\le t\le 1}|\phi_G(t)-\phi_G((1-\varepsilon)t)|\le \frac{1-q}{q}\varepsilon.
    \]
    Now we finish the proof by showing $\phi_{G_n}(t)$ converges uniformly on $[0,1]$. Let $n,m\ge 1$, then by the triangle inequality
    \begin{align*}
        \sup_{t\in[0,1]}|\phi_{G_n}(t)-\phi_{G_m}(t)|\le& \frac{2(1-q)}{q}\varepsilon\\
        &+\sup_{t\in[0,1]}|\phi_{G_n}((1-\varepsilon)t)-\phi_{G_m}((1-\varepsilon)t)|.
    \end{align*}
    For any fixed $\varepsilon>0$, the RHS converges to $\frac{2(1-q)}{q}\varepsilon$ as $n,m\to\infty$. Then letting $\varepsilon\to0+$ proves that $\phi_{G_n}(t)$ is uniformly convergent on $[0,1]$. This finishes the proof, as
    \[
        \frac{\log \widetilde Z_{G_n}(q,w;t\mathbf1)}{v(G_n)}=\frac{e(G_n)}{v(G_n)}\log(1+w)+\phi_{G_n}(t),
    \]
    where each term converges along any \BS-convergent graph sequence.

    To obtain the quantitative estimate, let
    $b_j(G)=b_j^{(q,w)}(G)=[t^j](-\log R_G(t))$. Theorem~\ref{thm:D_stable} gives $b_j(G)\geq0$, and \eqref{eq:small-q-endpoint-derivative} gives
    \[
       \sum_{j\geq1}j\,b_j(G)=\frac{1-q}{q}\,v(G).
    \]
    Thus, for every $K\geq0$,
    \[
       0\leq\frac{1}{v(G)}\sum_{j>K}b_j(G)
          \leq\frac{1-q}{q(K+1)}.
    \]
    Since $\log Z_G(q,w)=e(G)\log(1+w)-\sum_{j\geq1}b_j(G)$, this proves \eqref{eq:intro-small-q-bound}, while the locality of $b_j(G)/v(G)$ follows from Theorem~\ref{thm:D_stable}.
\end{proof}

\subsection{A polymer representation of \texorpdfstring{$\widetilde Z_G(q,w;\mathbf z)$}{ZG(q,w;z)}}
The proof relies on the following polymer representation of the random-cluster model. For a graph $G$ let $\Gamma=\Gamma(G)$ be the collection of all nonempty connected subgraphs $\gamma=(S,F)$ of $G$, where $\emptyset\neq S\subseteq V(G)$ and $F\subseteq E(G[S])$; singleton subgraphs are included. We write  $\gamma_1\sim\gamma_2$ if their vertex sets are disjoint, i.e.
\[
     V(\gamma_1)\cap V(\gamma_2)=\emptyset.
\]
A collection $\{\gamma_i\}_{i\in I}$ is \emph{compatible} if its members are pairwise compatible. Notice that vertex-disjoint polymers are allowed to be adjacent in $G$.

\begin{lemma}\label{lem:RC_polymers}
    Let $w\neq -1$ and $q\neq 0$. For any finite graph $G$ we have
    \begin{equation}\label{eq:RC_polymer_partition}
        \widetilde Z_G(q,w;\mathbf z)
        =(1+w)^{e(G)}
        \sum_{\substack{\{\gamma_i\}_{i\in I}\subseteq\Gamma\\\mathrm{compatible}}}
          \prod_{i\in I}\omega_G(\gamma_i)\mathbf z_{V(\gamma_i)},
    \end{equation}
    where the empty collection contributes $1$ and
    \begin{equation}\label{eq:RC_polymer_weight}
        \omega_G(\gamma)
        =\frac{w^{e(\gamma)}Z_\gamma(q-1,1+w)}
              {(1+w)^{\sum_{v\in V(\gamma)}\deg_G(v)}}.
        \end{equation}
    In particular, if $0<q<1$ and $w>0$, then $\omega_G(\gamma)<0$ for every $\gamma\in\Gamma$.
\end{lemma}
\begin{proof}
    Let us use the component expansion
    \begin{equation}\label{eq:RC_select_S}
    \widetilde Z_G(q,w;\mathbf z)
    =\sum_{S\subseteq V(G)}
       Z_{G[S]}(q-1,w)\,\mathbf z_S
       (1+w)^{e(G[S^c])}.
    \end{equation}
    Indeed, $S$ is the union of the components for which we take the $(q-1)\mathbf z_C$ term. After dividing
    \begin{equation}\label{eq:RC_coefficient_aS}
        \frac{\widetilde Z_G(q,w;\mathbf z)}{(1+w)^{e(G)}}
        =\sum_{S\subseteq V(G)}
         \frac{(1+w)^{e(G[S])}Z_{G[S]}(q-1,w)}
              {(1+w)^{\sum_{v\in S}\deg_G(v)}}\,\mathbf z_S.
    \end{equation}

    Now let us further express the numerator of the coefficient. We have
    \begin{align*}
        (1+w)^{e(G[S])}Z_{G[S]}(q-1,w)&=\sum_{A,B\subseteq E(G[S])}
            (q-1)^{k_S(A)}w^{|A|+|B|}\\
        &=\sum_{F\subseteq E(G[S])}
         \sum_{\substack{A,B\subseteq F\\A\cup B=F}}
            (q-1)^{k_S(A)}w^{|A|+|B|}.
    \end{align*}
    For a connected spanning subgraph $H=(V',F)$, the contribution of the pairs $(A,B)$ with $A\cup B=F$ is
    \begin{align*}
        \sum_{\substack{A,B\subseteq F\\A\cup B=F}} (q-1)^{k_{V'}(A)}w^{|A|+|B|}&=w^{|F|}\sum_{A\subseteq F}(q-1)^{k_{V'}(A)}(1+w)^{|A|}\\
        &=w^{e(H)}Z_{H}(q-1,1+w).
    \end{align*}
    The general $(A,B)$ decomposes uniquely over the connected components of $H=(S,A\cup B)$, moreover the corresponding weights $w^{e(H)}, Z_{H}(q-1,1+w)$ and $\prod_{v\in S}\tfrac{z_v}{(1+w)^{\deg_G(v)}}$ are multiplicative over its connected components. Thus \eqref{eq:RC_coefficient_aS} becomes precisely the compatible-polymer sum \eqref{eq:RC_polymer_partition}.

    To prove the sign, for any connected $H$ the standard Tutte identity (Equation~\eqref{eq:rc-tutte}) gives
    \begin{align*}
       Z_H(q-1,1+w)&=(q-1)(1+w)^{v(H)-1}T_H\left(1+\frac{q-1}{1+w},2+w\right)\\
         &=(q-1)(1+w)^{v(H)-1}T_H\left(\frac{q+w}{1+w},2+w\right).
   \end{align*}
   Observe, that $\tfrac{q+w}{1+w}>0$ and $2+w>0$. Since the Tutte polynomial has non-negative coefficients in $x,y$, therefore we obtain that $Z_H(q-1,1+w)<0$, which proves the claim.
\end{proof}

Now we are ready to prove the $\mathbb D$-stability of the external field random cluster model.
\begin{proof}[Proof of Theorem~\ref{thm:D_stable}]
    To prove zero-freeness, choose $a>1$ such that $(1-q)a^{v(G)}<1$. Then for any $0\le t\le a$ we have by definition
    \[
        R_G(t)=\frac{1}{(1+w)^{e(G)}}\sum_{A\subseteq E}w^{|A|}\prod_{C\in\mathcal{K}_G(A)}(1+(q-1)t^{v(C)})>0.
    \]
    This means that along the path $f:t\mapsto \{\omega(\gamma)t^{v(\gamma)}\}_{\gamma\in \Gamma}$ the hard-core polymer model partition function given in Lemma~\ref{lem:RC_polymers} is non-vanishing for $0\le t\le a$. By Scott--Sokal's fundamental theorem~\cite[Theorem~2.10]{ScottSokal}, the polymer partition function is nonzero whenever its complex activities $u_\gamma$ satisfies $|u_\gamma|\le -\omega(\gamma)a^{v(\gamma)}$. Choosing $u_\gamma=\omega_G(\gamma)\mathbf{z}_{V(\gamma)}$ proves that $R_G(\mathbf{z})\neq 0$ for $|z_v|\le a$.

    To prove the second part let us apply the Mayer expansion \cite[Section~2.2]{ScottSokal}. Let us define for an ordered tuple $(\gamma_1,\dots,\gamma_\ell)\in\Gamma^\ell$ its intersection graph $I(\gamma_1,\dots,\gamma_\ell)$ where the vertices are $\{1,\dots,\ell\}$ and $i\neq j$ is connected if $\gamma_i,\gamma_j$ are not compatible. Then we can write
    \begin{equation}\label{eq:RC_mayer}
        -\log \frac{\widetilde Z_G(q,w;\mathbf{z})}{(1+w)^{e(G)}}=\sum_{\ell\ge 1}\frac{1}{\ell!}\sum_{\substack{\gamma_1,\dots,\gamma_\ell\in\Gamma\\ I(\gamma_1,\dots,\gamma_\ell) \textrm{connected}}} T_{I(\gamma_1,\dots,\gamma_\ell)}(1,0)\prod_{i=1}^{\ell}(-\omega_G(\gamma_i)\mathbf{z}_{V(\gamma_i)}).
    \end{equation}

    Since $-\omega_G(\gamma)>0$ and $T_H(1,0)\ge 0$, this immediately implies that all the coefficients above, and hence all $c_\alpha(G)$, are nonnegative.

    Now consider a monomial $\mathbf{z}^\alpha$ occurring in the expansion and let $S=\operatorname{supp}\alpha$. The intersection graph of the contributing polymers is connected and every polymer is connected in $G$. Consequently, their union $S$ is connected in $G$. Furthermore, all such polymers and their weights can be recovered from $G[S]$ and the degrees $\deg_G(v)$, $v\in S$.

    To see why this implies locality, let
    $b_j(G)=[t^j](-\log R_G(t))$ and distribute each coefficient
    according to the multiplicities of its variables. Thus
    \[
        b_j(G)=\sum_{v\in V(G)}F_j(G,v),\qquad
        F_j(G,v)=\sum_{|\alpha|=j}\frac{\alpha_v}{j}c_\alpha(G),
    \]
    Every nonzero summand in $F_j(G,v)$ has connected support of at  most $j$ vertices containing $v$. Both this support and the degrees  needed to determine its coefficient are therefore visible in the  rooted radius-$(j+1)$ neighborhood of $v$. For a fixed degree bound, $F_j(G,v)$ is a bounded function of this neighborhood.

\end{proof}

\subsection{Free-energy and incident edge negative correlation}
In this section, we  discuss some direct consequences of the polymer-gas representation and the proof above.

First, let us note that the proof of the $\mathbb{D}$-stability carries directly to edge-multivariate settings, that is, for every edge $e$ we have $w_e\ge 0$ the multivariate partition function with external field is
\[
    \widetilde Z_G(q,\{w_e\}_{e\in E};\mathbf{z})=\sum_{A \subseteq E(G)}\prod_{e\in A}w_e \prod_{C\in\mathcal{K}(A)}(1+(q-1)\mathbf{z}_C).
\]
\begin{theorem}
    Let $0<q<1$. For any graph $G$ and edge weights $w_e\ge 0$ for any $e\in E(G)$, then $Z_G(q,\{w_e\}_e,\mathbf{z})$ is nonzero whenever $|z_v|\le 1$ for all $v\in V(G)$.
    Moreover, all Taylor coefficients of 
    \[
        -\log \frac{\widetilde Z_G(q,\{w_e\}_e;\mathbf{z})}{\prod_{e\in E(G)}(1+w_e)}
    \]
    are nonnegative.
\end{theorem}
\begin{proof}
    Following the same line of proof as Theorem~\ref{thm:D_stable} it is sufficient to show that $Z_G(q,\{w_e\};\mathbf{z})$ has a polymer representation with polymers with nonpositive weights.
    It is not hard to see that 
    \[
        \widetilde Z_G(q,\{w_e\};\mathbf{z})=\prod_{e}(1+w_e)\sum_{\substack{\{\gamma_i\}_{i\in I}\subseteq \Gamma \\ \textrm{compatible}} }\prod_{i\in I}\omega_G(\gamma_i)\mathbf{z}_{V(\gamma_i)},
    \]
    where
    \[
        \omega_G(\gamma)=\frac{\prod_{e\in E(\gamma)}w_eZ_{\gamma}(q-1,\{1+w_e\}_{e\in E(\gamma)})}{\prod_{v\in V(\gamma)}\prod_{e\ni v}(1+w_e)}.
    \]
    This means that we only have to show that for any connected graph $H$ we have
    $Z_{\gamma}(q-1,\{1+w_e\}_{e\in E(\gamma)})\le 0$.
    Let us write
    \begin{align*}
        Z_{\gamma}(q-1,\{1+w_e\}_{e\in E(\gamma)})&=\sum_{A\subseteq E(\gamma)}(q-1)^{k(A)}\prod_{e\in A}(1+w_e)\\
        &=\sum_{A\subseteq E(\gamma)}(q-1)^{k(A)}\sum_{B\subseteq A}\prod_{e\in B}w_e\prod_{e\in A\setminus B}1\\
        &=\sum_{B\subseteq E(\gamma)}\prod_{e\in B} w_e\sum_{C\subseteq E(\gamma)\setminus B}(q-1)^{k(B\cup C)}\prod_{e\in C} 1\\
        &=\sum_{B\subseteq E(\gamma)}\left(\prod_{e\in B}w_e\right) Z_{\gamma/B}(q-1,1),
    \end{align*}
    where $\gamma/B$ is the graph obtained from $\gamma$ by contracting each edge of $B$. By the relation to Tutte-polynomial we know that
    \[
        Z_{\gamma/B}(q-1,1)=(q-1)^{k(\gamma/B)}T_{\gamma/B}(q,2),
    \]
    that is negative, since $k(\gamma/B)=k(\gamma)=1$ and the Tutte polynomial is a non-zero polynomial with non-negative coefficients.

    This shows that the polymer weights are non-positive, thus using \cite{ScottSokal} we obtain the desired statement.
\end{proof}

Next we determine the limiting free energy of the random cluster model for essentially large girth $d$-regular graphs. First let us remark, that the locality of the Taylor coefficients allows us to determine it in an alternative way.

\begin{remark}[Local approximation]\label{rem:small-q-local-approx}
The coefficient $b_j(G)$ can also be computed from finite radius neighborhoods. For a rooted graph $(H,o)$, let $H_R^{\mathrm f}$ be the induced ball of radius $R$, and let $H_R^{\mathrm w}$ be obtained by identifying its vertices at distance $R$, retaining parallel edges and loops (and making no identification if the sphere is empty). By the connected-support property, for $R\geq j+2$,
\[F_j(H_R^{\mathrm f},o)=F_j(H_R^{\mathrm w},o)=F_j(H,o).
\]
Moreover, writing
\[\widetilde Z_G(q,w;t\mathbf1)
=Z_{G,o}^{\mathrm{in}}(t)+Z_{G,o}^{\mathrm{out}}(t),
\]
where the two terms correspond to whether $o$ belongs to the selected vertex set in \eqref{eq:RC_select_S}, we have
\begin{equation}\label{eq:small-q-root-ratio}
F_j(G,o)=-\frac{1}{j}[t^j]
\frac{Z_{G,o}^{\mathrm{in}}(t)}
{Z_{G,o}^{\mathrm{in}}(t)+Z_{G,o}^{\mathrm{out}}(t)}.
\end{equation}

Consequently, if $(G_n)$ converges in the \BS\ sense to a transitive graph $H$, then

\[\beta_j:=
\lim_{n\to\infty}\frac{b_j(G_n)}{v(G_n)}
=F_j(H_R^{\mathrm f},o)
=F_j(H_R^{\mathrm w},o),
 \qquad R\geq j+2.
\]
For a general \BS\ limit, the corresponding expectation over rooted neighborhoods is taken instead. In the transitive case, the limiting free energy is
\begin{equation}\label{eq:small-q-pressure-limit}
p_H(q,w)=\frac{\deg_H(o)}{2}\log(1+w)-\sum_{j\geq1}\beta_j.
\end{equation}
\end{remark}

\begin{theorem}[The regular-tree limit]
\label{prop:small-q-tree}
Let $d\geq3$, $0<q<1$ and $w>0$, and suppose that a bounded-degree sequence $(G_n)$ converges in the \BS\ sense to the infinite  $d$-regular tree $T_d$. Then
\[\lim_{n\to\infty}Z_{G_n}(q,w)^{1/v(G_n)} = \Phi_{d,q,w},
\]
where $\Phi_{d,q,w}$ is defined in the introduction.
\end{theorem}
\begin{proof}
By Remark~\ref{rem:small-q-local-approx}, it suffices to compute the ratios in \eqref{eq:small-q-root-ratio} on finite free balls of $T_d$. We first consider a rooted $(d-1)$-ary tree and calculate its partition functions $Z_n^{\mathrm{in}}(t)$ and $Z_n^{\mathrm{out}}(t)$.

For any finite tree $H$, the component expansion \eqref{eq:RC_select_S} and
$Z_{H[S]}(q-1,w)=(q-1)^{|S|-e(H[S])}(q+w-1)^{e(H[S])}$ give
\begin{equation}\label{eq:small-q-tree-two-state}
\widetilde Z_H(q,w;t\mathbf1)
=\sum_{S\subseteq V(H)}((q-1)t)^{|S|}
(1+w)^{e(H[S^c])}
\left(\frac{q+w-1}{q-1}\right)^{e(H[S])}.
\end{equation}
Thus, in this vertex-subset expansion, an edge has weight $1+w$ when neither endpoint belongs to $S$, weight $1$ when exactly one endpoint belongs to $S$, and weight $(q+w-1)/(q-1)$ when both belong to $S$.

Let $B_n$ be the rooted $(d-1)$-ary tree of depth $n$, and write $Z_n(t)=\widetilde Z_{B_n}(q,w;t\mathbf1)$. Let $Z_n^{\mathrm{in}}(t)$ and $Z_n^{\mathrm{out}}(t)$ denote the contributions to \eqref{eq:small-q-tree-two-state} for which the root belongs, or does not belong, to $S$.
Then $Z_n=Z_n^{\mathrm{in}}+Z_n^{\mathrm{out}}$, and conditioning on the $d-1$ child branches gives the exact recursions
\begin{align}\label{eq:small-q-tree-in-out-recursion}
Z_{n+1}^{\mathrm{out}}
&=\bigl((1+w)Z_n^{\mathrm{out}}+Z_n^{\mathrm{in}}\bigr)^{d-1},\\
Z_{n+1}^{\mathrm{in}}
&=(q-1)t\left(Z_n^{\mathrm{out}}
+\frac{q+w-1}{q-1}Z_n^{\mathrm{in}}\right)^{d-1},
\end{align}
with $Z_0^{\mathrm{out}}=1$ and $Z_0^{\mathrm{in}}=(q-1)t$.

Let
\begin{equation}\label{eq:small-q-tree-parameters}
\alpha=\frac{1-q}{(1+w)^d},\qquad
         \beta=\frac{w(q+w)}{1-q},
\end{equation}
 and define the formal ratio
 \[
     s_n(t)=-\frac{Z_n^{\mathrm{in}}(t)}{(1+w)Z_n^{\mathrm{out}}(t)+Z_n^{\mathrm{in}}(t)}.
 \]
 Since $\displaystyle (1+w)(q+w-1)/(q-1)=1-\beta$, \eqref{eq:small-q-tree-in-out-recursion} becomes
 \[
     \frac{s_{n+1}(t)}{1+s_{n+1}(t)}
       =\alpha t\bigl(1+\beta s_n(t)\bigr)^{d-1}.
 \]
 The factor $t$ ensures that every coefficient stabilizes as $n\to\infty$. The limiting series $s(t)$ is therefore the unique formal solution of
 \begin{equation}\label{eq:small-q-tree-recursion}
    s(t)=\alpha t(1+s(t))(1+\beta s(t))^{d-1},\qquad s(0)=0.
 \end{equation}
 Iteration of the right-hand side from zero also shows that $s(t)$ has nonnegative coefficients.

 Now let $\widehat B_{n+1}$ be the radius-$(n+1)$ free ball in $T_d$. Its root has $d$ child branches, so the same decomposition gives

 \begin{align*}
     \widehat Z_{n+1}^{\mathrm{out}}
       &=\bigl((1+w)Z_n^{\mathrm{out}}+Z_n^{\mathrm{in}}\bigr)^d,\\
     \widehat Z_{n+1}^{\mathrm{in}}
       &=(q-1)t\left(Z_n^{\mathrm{out}}
          +\frac{q+w-1}{q-1}Z_n^{\mathrm{in}}\right)^d.
 \end{align*}

 Hence, coefficientwise as $n\to\infty$,
 \[
     -\frac{\widehat Z_{n+1}^{\mathrm{in}}}
             {\widehat Z_{n+1}^{\mathrm{out}}}
     \longrightarrow
     Y(t)=\alpha t(1+\beta s(t))^d
         =\frac{s(t)(1+\beta s(t))}{1+s(t)}.
 \]
 By \eqref{eq:small-q-root-ratio}, the limiting rooted coefficients are therefore given by
 \begin{equation}\label{eq:small-q-tree-derivative}
     \sum_{j\geq1}j\beta_jt^j
       =\frac{Y(t)}{1-Y(t)}
       =\frac{s(t)(1+\beta s(t))}{1-\beta s(t)^2}.
 \end{equation}
 Differentiating \eqref{eq:small-q-tree-recursion} gives
 \[
    ts'(t)=\frac{s(1+s)(1+\beta s)}{1-(d-2)\beta s-(d-1)\beta s^2}.
 \]
 Combining this identity with \eqref{eq:small-q-tree-derivative} and comparing constant terms yields
 \begin{equation}\label{eq:small-q-tree-primitive}
    \sum_{j\geq1}\beta_jt^j=\log(1+s(t))+\left(\frac d2-1\right)\log(1-\beta s(t)^2).
 \end{equation}

 To evaluate at $t=1$, let $s_0=(1-q)/(q+w)$. Then $s_0=\alpha(1+s_0)(1+\beta s_0)^{d-1}$ and $\beta s_0^2=w(1-q)/(q+w)<1$.
 Iteration of the right-hand side of \eqref{eq:small-q-tree-recursion} from zero yields nonnegative coefficients and, at $t=1$, an increasing sequence bounded by $s_0$. It follows that $s(t)$ converges at $t=1$ and that $s_*=s(1)$ is the smallest nonnegative solution of
 \begin{equation}\label{eq:small-q-tree-fixed-point}
     s=\alpha(1+s)(1+\beta s)^{d-1},
 \end{equation}
 with $0<s_*\leq s_0$. By \eqref{eq:intro-small-q-bound}, whose tail estimate passes to the coefficientwise limit, the series on the left of \eqref{eq:small-q-tree-primitive} converges uniformly on $[0,1]$. The right-hand side is continuous there, because $\beta s_*^2<1$. Thus we may evaluate \eqref{eq:small-q-tree-primitive} at $t=1$. Together with \eqref{eq:small-q-pressure-limit}, this gives
 \begin{equation}\label{eq:small-q-tree-pressure}
     \lim_{n\to\infty}Z_{G_n}(q,w)^{1/v(G_n)}
       =\frac{(1+w)^{d/2}}
          {(1+s_*)(1-\beta s_*^2)^{d/2-1}}.
 \end{equation}

 It remains to identify the fixed point. Set
 \[
    R_* =\frac{(1-q)(1+s_*)}{(1+w)s_*}\ge\frac{(1-q)(1+s_0)}{(1+w)s_0}=1.
 \]
 Equation~\eqref{eq:small-q-tree-fixed-point} becomes
 \begin{equation}\label{eq:small-q-tree-rho-fixed}
     R_* =\left(\frac{(1+w)R_*+q-1}{R_*+w+q-1}\right)^{d-1}.
 \end{equation}
The solution $R_*=1$ corresponds to $s_*=s_0$.
Since the transformation
\[
    R=\frac{(1-q)(1+s)}{(1+w)s}
\]
is strictly decreasing in $s>0$ and maps $(0,s_0]$ bijectively onto $[1,\infty)$, the smallest nonnegative
solution $s_*$ of \eqref{eq:small-q-tree-fixed-point} corresponds to the largest solution $R_*\geq1$ of \eqref{eq:small-q-tree-rho-fixed}.
By Section~\ref{ssect: prediction}, this largest solution is precisely the unique minimizer of $f_{d,q,w}$ on $[1,\infty)$. Consequently,
\[
    f_{d,q,w}(R_*)=\Phi_{d,q,w}.
\]

Now we have to just identify the right hand side of \eqref{eq:small-q-tree-pressure}.
Observe that
\begin{align*}
   1-\beta s_*^2&=1-\frac{w(q+w)(1-q)}{((1+w)R_*+q-1)^2}\\
   &= \frac{(1+w)\bigl((1+w)R_*^2+2(q-1)R_*+(q-1)(w+q-1)\bigr)}{((1+w)R_*+q-1)^2},
\end{align*}
thus substituting into \eqref{eq:small-q-tree-pressure} yields
\[
    \lim_{n\to\infty}Z_{G_n}(q,w)^{1/v(G_n)}=
    \frac{((1+w)R_*+q-1)^{d-1}}
    {R_*\bigl((1+w)R_*^2+2(q-1)R_*
       +(q-1)(w+q-1)\bigr)^{d/2-1}}.
\] 
By \eqref{eq:small-q-tree-rho-fixed} we can further rewrite the term in denominator as
\begin{align*}
    &(1+w)R_*^2+2(q-1)R_*+(q-1)(w+q-1)\\
    &\quad=R_*\bigl((1+w)R_*+q-1\bigr)+(q-1)(R_*+w+q-1)\\
    &\quad=\bigl(R_*^{d/(d-1)}+q-1\bigr)(R_*+w+q-1).
\end{align*}

Consequently, 
\begin{align*}
    \lim_{n\to\infty}Z_{G_n}(q,w)^{1/v(G_n)}&=
        \frac{(R_*+w+q-1)^{d-1}}
        {\bigl((R_*^{d/(d-1)}+q-1)
            (R_*+w+q-1)\bigr)^{d/2-1}}\\
    &=\frac{(R_*+w+q-1)^{d/2}}
         {(R_*^{d/(d-1)}+q-1)^{d/2-1}}\\
    &=\frac{\bigl((1+w)R_*^2+2(q-1)R_*
                +(q-1)(w+q-1)\bigr)^{d/2}}
        {(R_*^{d/(d-1)}+q-1)^{d-1}}\\
     &=f_{d,q,w}(R_*)=\Phi_{d,q,w}.
\end{align*}

 \end{proof}

\begin{proof}[Proof of Corollary~\ref{thm:connected-boundary}]
    For a finite graph $G$, let $k(G)$ be its number of connected components, write $k_G(A)=|\mathcal K_G(A)|$, and define
    \[
        C_G(w)=\sum_{\substack{A\subseteq E(G)\\k_G(A)=k(G)}}w^{|A|}.
    \]
    If $G$ is connected, this is the generating polynomial of its connected spanning subgraphs. In the notation of the introduction, $C_G(w)=\overline Z_G(0,w)$.

    For $0<q<1$, we have
    \[
       \frac{1}{v(G_n)}\log\overline Z_{G_n}(q,w)
         =p_{G_n}(q,w)-\frac{k(G_n)}{v(G_n)}\log q,
    \]
    so convergence follows from Theorem~\ref{thm:local-small-q} and Lemma~\ref{lem:component-density}.

    The $q\downarrow0$ specialization of the Tutte polynomial gives
    \[
        C_G(w)=\lim_{q\downarrow0}q^{-k(G)}Z_G(q,w)
          =w^{v(G)-k(G)}T_G(1,1+w).
    \]
    Also,
    \[
        q^{-k(G)}Z_G(q,w)=w^{v(G)-k(G)}T_G(1+q/w,1+w).
    \]
    Since $T_G(x,y)$ has nonnegative coefficients and degree at most $v(G)-k(G)$ in $x$, for $q,w>0$ we have
    \[
        0\le \frac{\log(q^{-k(G)}Z_G(q,w))-\log C_G(w)}{v(G)}
            \le \log(1+q/w).
    \]
    For fixed $0<q<1$, the first normalized logarithm converges along $(G_n)$ to $p(q,w)-\kappa\log q$, where $p(q,w)=\lim_n p_{G_n}(q,w)$. Its difference from $v(G_n)^{-1}\log C_{G_n}(w)$ is bounded uniformly in $n$ by $\log(1+q/w)$. Since this bound tends to zero as $q\downarrow0$, the latter sequence converges, and
    \begin{equation}\label{eq:small-q-connected-limit}
        \lim_{n\to\infty}\frac{\log C_{G_n}(w)}{v(G_n)}
        =\lim_{q\downarrow0}\bigl(p(q,w)-\kappa\log q\bigr).
    \end{equation}
    This proves convergence at $q=0$. Finally,
    \[
       \frac{\log T_{G_n}(1,1+w)}{v(G_n)}
       =\frac{\log C_{G_n}(w)}{v(G_n)}
          -\left(1-\frac{k(G_n)}{v(G_n)}\right)\log w,
    \]
    so the assertion for $T_{G_n}(1,y)$ follows upon setting $w=y-1$.
\end{proof}

\begin{theorem}[The regular-tree limit for connected subgraphs]
\label{thm:small-q-connected-tree}
    Let $d\geq3$ and $w>0$, and suppose that a bounded-degree
    sequence $(G_n)$ converges in the \BS\ sense to $T_d$.
    Then
    \[
        \lim_{n\to\infty}C_{G_n}(w)^{1/v(G_n)}
        =\Phi_{d,w}^{\mathrm{con}},
    \]
    where $\Phi_{d,w}^{\mathrm{con}}$ is defined in the introduction.
\end{theorem}

\begin{proof}
    By \eqref{eq:small-q-connected-limit}, since $k(G_n)/v(G_n)\to0$, we have
    \[
        \lim_{n\to\infty}
        \frac{\log C_{G_n}(w)}{v(G_n)}
        =\lim_{q\downarrow0}p_{T_d}(q,w)
        =\lim_{q\downarrow0}\log\Phi_{d,q,w},
    \]
    where the last equality follows from Theorem~\ref{prop:small-q-tree}.

    Thus, it suffices to show that
    \[
        \lim_{q\downarrow0}\Phi_{d,q,w}
        =\Phi_{d,w}^{\mathrm{con}}
        =\min_{\rho>1}f_{d,0,w}(\rho).
    \]

    For sufficiently small $q>0$, we have $w>q/(d-2)$. By Section~\ref{ssect: prediction}, the unique minimizer $R_*(q)>1$ of $f_{d,q,w}$ satisfies
    \[
        R_*(q)=
        \left(
        \frac{(1+w)R_*(q)+q-1}
             {R_*(q)+w+q-1}
        \right)^{d-1}.
    \]
    Equivalently,
    \[
        R_*(q)=
        \left(
        1+\frac{w(R_*(q)-1)}
                 {R_*(q)+w+q-1}
        \right)^{d-1}.
    \]

    We claim that $R_*(q)$ converges to a value $R_*(0)>1$ as $q\downarrow0$.
    Indeed, the right-hand side of the last equation is strictly decreasing in $q$ for every fixed $R>1$. Hence, if $0<q'<q$ are sufficiently small, then
    \[
        \left(
        1+\frac{w(R_*(q)-1)}
                 {R_*(q)+w+q'-1}
        \right)^{d-1}
        >R_*(q).
    \]
    Since this expression, viewed as a function of $R$, is bounded above by $(1+w)^{d-1}$, and its fixed-point equation has a unique solution greater than $1$, we conclude that $R_*(q')>R_*(q)$.
    Moreover, the fixed-point equation gives
    \[
        1<R_*(q)<(1+w)^{d-1}.
    \]
    Thus $R_*(q)$ is increasing as $q\downarrow0$ and uniformly bounded, so
    \[
        R_*(q)\longrightarrow R_*(0)>1.
    \]

    We now show that $R_*(0)$ minimizes $f_{d,0,w}$. Since $R_*(q)$ minimizes $f_{d,q,w}$, for every $\rho>1$ we have
    \[
        f_{d,q,w}(R_*(q))\leq f_{d,q,w}(\rho).
    \]
    By continuity of $f_{d,q,w}(\rho)$ for $\rho>1$, letting $q\downarrow0$ gives
    \[
        f_{d,0,w}(R_*(0))\leq f_{d,0,w}(\rho)
        \qquad (\rho>1).
    \]
    Consequently,
    \[
        f_{d,0,w}(R_*(0))
        =\min_{\rho>1}f_{d,0,w}(\rho)
        =\Phi_{d,w}^{\mathrm{con}}.
    \]

    Finally,
    \[
        \lim_{q\downarrow0}\Phi_{d,q,w}
        =\lim_{q\downarrow0}f_{d,q,w}(R_*(q))
        =f_{d,0,w}(R_*(0))
        =\Phi_{d,w}^{\mathrm{con}}.
    \]
    This completes the proof.

\end{proof}

We repeat Theorem~\ref{negative-correlation} in a slightly different form.

\begin{theorem}
    Let $0<q<1$ and $w>0$. If $e=vu_1$ and $f=vu_2$ are distinct edges of a graph $G$, then
    \[
        \Cov_{G,q,w}(\mathbf{1}_{e\in A},\mathbf{1}_{f\in A})\le 0.
    \]
\end{theorem}
\begin{proof}
    Let us express the random-cluster partition function of $G$ as a random-cluster partition function of $G-v$ with external field. To be precise, let us consider the random-cluster partition function with edge weight $we^{x_u}$ for $u\in N_G(v)$ and $w$ on the rest of the edges. This partition function $\mathcal{Z}_v(\mathbf{x})$ can be expressed as
    \begin{align*}
        \mathcal{Z}_v(\mathbf{x})&=q\sum_{A\subseteq E(G-v)}w^{|A|}\prod_{C\in\mathcal{K}_{G-v}(A)}\left(q-1+\prod_{u\in C\cap N_G(v)}(1+we^{x_u})\right)\\
        &=q\prod_{u\in N_G(v)}(1+we^{x_u}) \widetilde Z_{G-v}(q,w;\mathbf{z}(\mathbf{x})),
    \end{align*}
    where
    \[
        z_u(\mathbf{x})=\left\{\begin{array}{ll}
            (1+we^{x_u})^{-1} & u\in N_G(v) \\
            1 & u\notin N_G(v)
        \end{array}\right.
    \]
    Now let us express the covariance. If $\mathbf{z}_0=\mathbf{z}(\mathbf{0})$, then
    \begin{align}
        \Cov_{G,q,w}(\mathbf{1}_{e\in A},\mathbf{1}_{f\in A}) &=\frac{\partial^2}{\partial x_{u_1}\partial x_{u_2}}\log \mathcal{Z}_v(\mathbf{x})\big|_{\mathbf{x}=\mathbf{0}} \nonumber\\
        &=\left(\frac{w}{(1+w)^2}\right)^2\frac{\partial^2}{\partial z_{u_1}\partial z_{u_2}}\log \widetilde  Z_{G-v}(q,w;\mathbf{z})\big|_{\mathbf{z}=\mathbf{z}_0}\label{eq:second_der_neq}
    \end{align}

    By Theorem~\ref{thm:D_stable}, all nonconstant Taylor coefficients of $-\log \widetilde Z_{G-v}(q,w;\mathbf{z})$ are nonnegative and the series converges in a polydisc of radius larger than $1$. Since $\mathbf{z}_0$ has positive coordinates at most $1$, the mixed derivative in \eqref{eq:second_der_neq} is nonpositive, proving the desired statement.
\end{proof}

\section{Convergence of forest entropy}\label{sec:forests}

The goal of this section is to study the number of spanning forests along converging graph sequences. While the results of this section could be derived from the previous section, the elegant real-rooted graph polynomial introduced in this section is an efficient tool that could be used to reproduce many previous results, and has the potential for future applications.

\subsection{An external field and a uniform approximation}

Let us define the partition function of the forest generating function with external field $h$ as
\begin{equation}\label{eq:forest-field}
 P_G(h)=\sum_{A\in\cF(G)}
          \prod_{C\in\comp(V(G),A)}(1+h|C|).
\end{equation}
This is a monic polynomial of degree $N$, and $P_G(0)=F(G)$.
The degree-$N$ term comes only from the empty edge set.
For $h\geq0$,
\[
 1\leq\prod_C(1+h|C|)
 \leq\exp\!\left(h\sum_C|C|\right)=e^{hN}.
\]
Consequently,
\begin{equation}\label{eq:forest-field-approx}
 0\leq\frac{\log P_G(h)}{N}-\frac{\log F(G)}{N}\leq h.
\end{equation}
The estimate is uniform in $G$. Thus convergence at every fixed $h>0$
will suffice. This interpolation differs from the ordinary rooted-forest
determinant, which weights a forest by the product of its component
sizes.

\subsection{The random-determinant identity}

Let $D_G$ be the degree matrix. Independently for each edge $e$, choose
$\sigma_e\in\{-1,1\}$ with
\[
 \Pp(\sigma_e=1)=\frac12\left(1+\frac1{\sqrt2}\right),
 \qquad \Pp(\sigma_e=-1)=\frac12\left(1-\frac1{\sqrt2}\right).
\]
Then $\E\sigma_e=\frac1{\sqrt2}$. Let $A_\sigma$ be the signed adjacency matrix, and set
\begin{equation}\label{eq:random-matrix}
 M_\sigma=I+D_G-\sqrt2 A_\sigma.
\end{equation}

\begin{proposition}\label{prop:det-identity}
For every $G$,
\begin{equation}\label{eq:det-identity}
 P_G(h)=\E\det(hI+M_\sigma).
\end{equation}
\end{proposition}

\begin{proof}
Put $B_h=(1+h)I+L_G$, where $L_G$ is the ordinary graph Laplacian.
In the permutation expansion of the determinant, 
let $C_k(\pi)$ be the cycles of length $k$ in $\pi$, and let $C_{\geq k}(\pi)$ be the cycles of length at least $k$ in $\pi$. So, $C_1(\pi)$ are simply fixed points, $C_2(\pi)$ are transpositions. Let $\Pi(G)$ be the set of those permutations, where the weight of $\pi$ is non-zero. This means, for instance, that $C_2(\pi)$ corresponds to a matching in $G$. A permutation cycle of length at least three uses distinct edges. Since $\E(\sqrt2\sigma_e)=1$. A transposition corresponding to an edge contributes $-2$ instead of $-1$, since $\E\bigl[(\sqrt2\sigma_e)^2\bigr]=2$. Let $\cM(G)$ be the set of matchings, and $V(M)$ is the set of their
endpoints.
Then
\begin{align*}
\E\det(hI+M_\sigma)
&=\E\Biggl[
    \sum_{\pi\in\Pi(G)}
    \prod_{v\in C_1(\pi)}(h+1+d_v)
    \prod_{(u,v)\in C_2(\pi)}
        \bigl(-(\sqrt{2}\sigma_{u,v})^2\bigr)
\\
&\hspace{25mm}\times
    \prod_{C\in C_{\geq3}(\pi)}
        \left(
            (-1)^{|C|-1}
            \prod_{e\in C}(-\sqrt{2}\sigma_e)
        \right)
  \Biggr]
\\
&=\sum_{\pi\in\Pi(G)}
    \prod_{v\in C_1(\pi)}(h+1+d_v)
    (-2)^{|C_2(\pi)|}
    \prod_{C\in C_{\geq3}(\pi)}
        \left(-\prod_{e\in C}\E(\sqrt{2}\sigma_e)\right)
\\
&=\sum_{\pi\in\Pi(G)}
    \prod_{v\in C_1(\pi)}(h+1+d_v)
    (-2)^{|C_2(\pi)|}
    (-1)^{|C_{\geq3}(\pi)|}
\\
&=\sum_{M\in\cM(G)}(-1)^{|M|}
    \sum_{\substack{\pi\in\Pi(G)\\ M\subseteq C_2(\pi)}}
    (-1)^{|C_2(\pi)|-|M|}
    \prod_{v\in C_1(\pi)}(h+1+d_v)
    (-1)^{|C_{\geq3}(\pi)|}
\\
&=\sum_{M\in\cM(G)}(-1)^{|M|}
    \det\bigl(B_h[V(G)\setminus V(M)]\bigr).
\end{align*}

Hence
\begin{equation}\label{eq:matching-minors}
 \E\det(hI+M_\sigma)
 =\sum_{M\in\cM(G)}(-1)^{|M|}
       \det B_h[V(G)\setminus V(M)].
\end{equation}
Here and below, a determinant of an empty matrix is $1$.
The diagonal entries of the principal minor retain the degrees in the
\emph{original} graph $G$.

Before we proceed, let us understand the determinant of a matrix $D_h+L_H$, where $D_h=\diag(h_1,\dots, h_k)$, for a graph $H$ on $k$ vertices. Let us add one more vertex $u$ to $H$, and connect $u$ to vertex $i$ with an edge of weight $h_i$ for each $i$. According to the matrix-tree theorem, the sum of weighted spanning trees is exactly $\det(D_h+L_H)$. Deleting the edges incident to $u$ we get a forest of $H$, and for each forest of $H$ we can get a spanning tree of $H+u$ by connecting exactly one vertex of each component to $u$. Hence
$$\det(D_h+L(H))=\sum_{A\in \mathcal{F}(H)}\prod_{C\in \comp(V(H),A)}\left(\sum_{i\in C}h_i\right).$$
On the other hand, from the usual expansion we get that
$$\det(D_h+L(H))=\sum_{S\subseteq V(H)}\left(\prod_{i\in S}h_i\right) \det(L(H)_{S}),$$
where $L(H)_{S}$ is the submatrix of $L(H)$, where we delete the rows and columns corresponding to $S$ from the matrix $L(H)$. Comparing the two expressions we see that $\det(L(H)_{S})$ is the number of forests $A$, where each component of $A$ contains exactly one vertex of $S$. 

We have
$$\sum_{M\in\cM(G)}(-1)^{|M|}
       \det B_h[V(G)\setminus V(M)]=\sum_{M\in \cM(G)}(-1)^{|M|}\sum_{S\subseteq V(G)\setminus V(M)}(h+1)^{|S|}\det(L(G)_{S\cup V(M)}).$$
Here, $\det(L(G)_{S\cup V(M)})$ counts the number of forests $A$ with each component containing exactly one element of $S\cup V(M)$. This means that $A'=A\cup M$ is also a forest. So, the above sum can be considered as a weighted sum of $A'$. The exact weight of a forest $A'$ is $\prod_{C\in \comp(V(G),A')}(1+h|C|)$ since once we see such a forest, then either a component $C$ was already a component of $A$ and it had weight $(1+h)|C|$, or it was obtained by merging two components of $A$ by an edge of $M$ in which case we can choose the edge in $|C|-1$ ways with a weight $-1$, so the total weight of a component is $(1+h)|C|-(|C|-1)=1+h|C|$. 
\end{proof}

\subsection{Real-rootedness and a degree-dependent root bound}

We use the following consequence of the mixed-characteristic-polynomial
theorem of Marcus--Spielman--Srivastava~\cite[Theorem 4.1 and
Corollary 4.4]{MSS}: if $u_1,\ldots,u_s$ are independent, finitely
supported random real vectors, then
\begin{equation}\label{eq:mss}
 \E\det\!\left(xI-\sum_{i=1}^s u_i u_i^{\mathsf T}\right)
\end{equation}
is real-rooted. Deterministic vectors are allowed.

\begin{proposition}\label{prop:forest-roots}
If $\Delta(G)\leq\Delta$, then
\begin{equation}\label{eq:forest-factorization}
 P_G(h)=\prod_{i=1}^N(h+\xi_i(G)),
 \qquad 0<\xi_i(G)\leq B_\Delta,
 \qquad B_\Delta=1+(1+\sqrt2)\Delta.
\end{equation}
\end{proposition}

\begin{proof}
For $e=uv$, let
\[
 r_e=2^{1/4}(\mathbf e_u-\sigma_e\mathbf e_v).
\]
Then
\begin{equation}\label{eq:rank-one}
 M_\sigma=C_G+\sum_{e\in E(G)}r_e r_e^{\mathsf T},
 \qquad C_G=I+(1-\sqrt2)D_G.
\end{equation}
Choose a real $c$ such that $C_G+cI$ is positive semidefinite, and
decompose that deterministic matrix into a sum of rank-one positive
semidefinite matrices. Applying \eqref{eq:mss} shows that
\[
 Q_G(x)=\E\det(xI-(M_\sigma+cI))
\]
is real-rooted. Since $P_G(h)=(-1)^NQ_G(c-h)$, the polynomial $P_G$ is
real-rooted as well. Its coefficients are nonnegative, and its constant
term is positive, so all its roots are strictly negative.

Every realization satisfies
\[
 \|M_\sigma\|\leq 1+\Delta+\sqrt2\Delta=B_\Delta.
\]
For $h>B_\Delta$, every determinant in \eqref{eq:det-identity} is
positive; for $h<-B_\Delta$, every determinant has sign $(-1)^N$.
Thus the real-rooted polynomial $P_G$ has no roots outside
$[-B_\Delta,B_\Delta]$, which proves the claim.
\end{proof}

\subsection{Local moments and convergence of the root measures}

Introduce the empirical root measure
\begin{equation}\label{eq:forest-root-measure}
 \nu_G=\frac1N\sum_{i=1}^N\delta_{\xi_i(G)}.
\end{equation}
For a separate variable $z_v$ at each vertex, define
\[
 H_G(\mathbf z)
 =\E\det(I+\diag(\mathbf z)M_\sigma)
 =\sum_{S\subseteq V(G)}a_G(S)\prod_{v\in S}z_v,
 \qquad a_G(S)=\E\det M_\sigma[S].
\]
The coefficient $a_G(S)$ depends only on $G[S]$ and the ambient degrees
of vertices in $S$. If $G[S]$ is disconnected, the matrix is block
diagonal with independent random blocks, so its expected determinant
factors over the components.

On the diagonal,
\[
 H_G(t,\ldots,t)=t^NP_G(1/t)
                =\prod_{i=1}^N(1+t\xi_i(G)).
\]
Hence
\begin{equation}\label{eq:forest-power-sums}
 [t^j]\log H_G(t,\ldots,t)
 =\frac{(-1)^{j-1}}{j}\sum_{i=1}^N\xi_i(G)^j.
\end{equation}

It follows that every moment $\int x^j\dd\nu_{G_n}(x)$ converges.
All the measures are supported on the common compact interval
$[0,B_\Delta]$, so polynomial approximation implies weak convergence:
\begin{equation}\label{eq:forest-weak-limit}
 \nu_{G_n}\Longrightarrow\nu.
\end{equation}
The limit measure is determined by the \BS\ limit.

For every fixed $h>0$, the function $x\mapsto\log(h+x)$ is continuous
on this interval. Therefore
\begin{equation}\label{eq:forest-positive-field-limit}
 \frac{\log P_{G_n}(h)}{v(G_n)}
 =\int\log(h+x)\dd\nu_{G_n}(x)
 \longrightarrow\ell(h):=\int\log(h+x)\dd\nu(x).
\end{equation}

\subsection{Free-energy when the external field vanishes}

Set $f_n=\log F(G_n)/v(G_n)$. These numbers are bounded, since
$1\leq F(G_n)\leq2^{e(G_n)}$. Equations
\eqref{eq:forest-field-approx} and
\eqref{eq:forest-positive-field-limit} give
\[
 \ell(h)-h\leq\liminf_n f_n
 \leq\limsup_n f_n\leq\ell(h).
\]
The difference of the upper and lower limits is at most every $h>0$.
Thus $f_n$ converges, proving Theorem~\ref{thm:forests} for $\lambda=1$.

There is also a direct uniform-integrability explanation. Differentiating
\eqref{eq:forest-field} at $h=0$ yields
\[
 P_G'(0)=NP_G(0),
\]
because $\sum_C|C|=N$ for every spanning forest. Consequently,
\begin{equation}\label{eq:forest-reciprocal-moment}
 \int\frac1x\dd\nu_G(x)
 =\frac1N\sum_{i=1}^N\frac1{\xi_i(G)}=1.
\end{equation}
For $0<\varepsilon<e^{-1}$,
\begin{equation}\label{eq:forest-log-ui}
 \int_{(0,\varepsilon]}|\log x|\dd\nu_G(x)
 \leq\varepsilon\log(1/\varepsilon).
\end{equation}
Indeed, $x\log(1/x)$ is increasing on $(0,e^{-1})$, and one applies
\eqref{eq:forest-reciprocal-moment}. The limiting measure has no atom at
zero and satisfies $\int x^{-1}\dd\nu\leq1$, by truncation and weak
convergence. Thus the same tail bound applies to $\nu$, and
\begin{equation}\label{eq:forest-limit-formula}
 \displaystyle
 \lim_{n\to\infty}F(G_n)^{1/v(G_n)}
 =\exp\!\left(\int\log x\dd\nu(x)\right).
\end{equation}

\subsection{Positive edge weights and regular bipartite graphs}
The real-rootedness construction also extends to nonnegative edge
weights. For weights $\lambda_e\geq0$, put
\[
 P_{G,\mathbf \lambda}(h)=\sum_{A\in\cF(G)}\left(\prod_{e\in A}\lambda_e\right)
                                  \prod_C(1+h|C|).
\]
Here, $\mathbf \lambda$ denotes edge activities. Let $D_{\mathbf \lambda}$ be the weighted degree
matrix. Independently choose $X_e\in\{-\sqrt{\lambda_e^2+\lambda_e},
\sqrt{\lambda_e^2+\lambda_e}\}$ with $\E X_e=\lambda_e$, taking $X_e=0$ if $\lambda_e=0$,
and form the symmetric matrix $A_X$ with off-diagonal entries $X_e$.
Then the same matching-minor argument gives
\begin{equation}\label{eq:weighted-forest-det}
 P_{G,\mathbf \lambda}(h)=\E\det((1+h)I+D_{\mathbf \lambda}-A_X).
\end{equation}
Indeed, the extra transposition contribution is now $-\lambda_e$, since
$\E X_e^2-\lambda_e^2=\lambda_e$. This inserts the weight of the distinguished edge
and leaves the decoration sum $1+h|C|$ unchanged. Write each random edge
matrix as a rank-one positive semidefinite matrix plus a deterministic
diagonal correction, and shift the correction by a scalar multiple of
$I$ as before. The mixed-characteristic-polynomial theorem proves
real-rootedness. Parallel edges can be combined into one edge with the
sum of their weights, because a forest uses at most one edge from each
parallel class. Loops do not occur in a forest.

For a simple $d$-regular bipartite graph, the unweighted construction
has a sharper root bound. Let $c_0=d+1$. Then
\[
 P_G(h)=\E\det((h+c_0)I-\sqrt2 A_\sigma).
\]
Bipartiteness makes the characteristic polynomial of every $A_\sigma$
symmetric under $x\mapsto-x$, with the usual parity factor. Thus the
multiset of $\xi_i$ is invariant under
$\xi\mapsto2c_0-\xi$. Since every $\xi_i$ is positive,
\begin{equation}\label{eq:bipartite-forest-support}
 0<\xi_i<2(d+1).
\end{equation}
Any limiting root measure obtained from such graphs is supported on
$[0,2(d+1)]$ and symmetric about $d+1$.

\subsection{The regular-tree value and a comparison with orientations}
Theorem~\ref{thm:BC} gives the explicit forest limit
\eqref{eq:tree-forest-value}. It is recovered again by the sibling
calculation in Section~\ref{subsec:forest-siblings}. More generally, for
$\lambda>0$,
\[
 \lim_{G_n\to\Td}F_{G_n}(\lambda)^{1/v(G_n)}=\lambda\,t_d\left(1+\frac{1}{\lambda},1\right),
\]
for $d$-regular sequences. The $d=2$ value is $1+\lambda$.
These statements identify a limit; they do not assert an extremal
inequality for all finite regular graphs.

Let $a(G)=T_G(2,0)$ be the number of acyclic orientations. The
broken-circuit comparison in~\cite[Lemma 6.5]{BC}, in a weakened form
sufficient here, gives for $g\geq3$
\begin{equation}\label{eq:acyclic-forest-comparison}
 \left(\frac{2}{3}\right)^{L(G,g)}\left(1-\frac{1}{g}\right)^{e(G)}F(G)\leq a(G)\leq F(G).
\end{equation}
The inequality itself does not require regularity. Thus, for a
bounded-degree sequence whose local limit is supported on trees,
\[
 0\leq\limsup_n\frac{\ln F(G_n)-\ln a(G_n)}{v(G_n)}
 \leq-\frac\Delta2\ln\left(1-\frac{1}{g}\right).
\]
Let $g\to\infty$ and use forest continuity. We obtain
\begin{corollary}\label{cor:acyclic-tree}
For every bounded-degree locally convergent sequence whose limit is
supported on trees, $T_{G_n}(2,0)^{1/v(G_n)}$ converges and has the same
limit as $F(G_n)^{1/v(G_n)}$.
\end{corollary}
This argument does not settle acyclic-orientation entropy for arbitrary
local limits containing a positive density of short cycles.

\subsection{The forest scaling at \texorpdfstring{$q=0$}{q=0}}
In this section, we show how to derive the results for forests from the results on the random cluster model with $0<q<1$.
For $\lambda>0$, the cycle-rank expansion gives
\begin{equation}\label{eq:forest-scaling}
 q^{-N}Z_G(q,q\lambda)
 =\sum_{A\subseteq E(G)}q^{|A|-N+k_G(A)}\lambda^{|A|}
 \longrightarrow F_G(\lambda)\qquad(q\downarrow0).
\end{equation}
The pointwise limit for a fixed graph is not sufficient on its own;
we need a bound uniform in the graph. By the Tutte identity,
\[
 q^{-N}Z_G(q,q\lambda)=\lambda^{N-k(G)}T_G\left(1+\frac{1}{\lambda},1+q\lambda\right),\qquad
 F_G(\lambda)=\lambda^{N-k(G)}T_G(1+1/\lambda,1).
\]
The degree of $T_G$ in its second variable is at most $m-N+k(G)$. Its
coefficients are nonnegative, and hence
\begin{equation}\label{eq:forest-scaling-error}
 0\leq\frac{1}{N}\ln\bigl(q^{-N}Z_G(q,q\lambda)\bigr)
             -\frac1N\ln F_G(\lambda)
 \leq\frac{m-N+k(G)}{N}\ln(1+q\lambda)
 \leq\frac\Delta2\ln(1+q\lambda).
\end{equation}
For fixed $q\in(0,1)$, the first normalized logarithm converges by
Theorem~\ref{thm:local-small-q}. Letting $q\downarrow0$ proves
Theorem~\ref{thm:forests} for every $\lambda>0$. The case $\lambda=0$ is immediate
because $F_G(0)=1$. This also proves continuity of $T_G(x,1)^{1/N}$ for
every fixed $x>1$, after using Lemma~\ref{lem:component-density}.

\section{The range \texorpdfstring{$1\leq q\leq2$}{1<=q<=2} on the regular tree}
\label{sec:middle-q}\label{q12:sec:intro}
The proof uses a
mass-transport comparison for the wired tree measure, calculates its
primitive, and interpolates between the known percolation and Ising
endpoint pressures. It does not assume a rank-two approximation for
$1<q<2$.

For $w>0$, the proof of the regular-tree pressure and local landscape
results proceeds in five steps.
\begin{enumerate}
\item Interpolate along $(q,w)=(at,t)$ with $a$ fixed, joining the known
percolation and Ising pressures. The derivative is the expected number of
open edges plus components per vertex, divided by $t$
(Subsection~\ref{q12:sec:interpolation}).
\item Dominate every marked local limit by the wired law on $\Td$.
A mass-transport identity makes the expected derivative observable monotone
under stochastic domination, giving an asymptotic upper bound on the derivative
(Subsection~\ref{q12:sec:surplus}).
\item Compute the wired probabilities and component density from a
finite-tree recursion, keeping the correspondence with H\"aggstr\"om's
parameters explicit. Construct a primitive of the derivative bound and
identify it with $\log\max_{\rho\geq1}f_{d,q,w}(\rho)$
(Subsections~\ref{q12:sec:wired}--\ref{q12:sec:primitive}).
\item Integrate the derivative bound from both endpoints, whose pressures
are known. The resulting upper and lower bounds coincide, proving the
pressure formula (Subsection~\ref{q12:sec:proof}).
\item Use differentiability of the limiting pressure to obtain exponential
concentration of the edge density at its wired value. Combine this with
wired domination on separated balls to prove exponential concentration of
the empirical local landscape (Subsection~\ref{q12:sec:local}).
\end{enumerate}

The random-cluster law is $\mu_{G,q,w}$ as defined in
Section~\ref{sec:intro}, and $f_{d,q,w}$ is the function in
\eqref{eq:bethe-one-variable}. Graphs in the regular-tree results in this
section are simple and exactly $d$-regular; they need not be connected,
and no expansion hypothesis is imposed.

\begin{theorem}[Partition function and explicit value]\label{q12:thm:main}
Let $d\geq3$ and let $(G_n)_n$ be a sequence of finite simple $d$-regular
graphs with $G_n\to\Td$. For $1<q\leq2$ and $w\geq0$,
\begin{equation}\label{q12:eq:main}
\displaystyle
 \lim_{n\to\infty}Z_{G_n}(q,w)^{1/v(G_n)}
   =\Phi_{d,q,w}:=\max_{\rho\geq1}f_{d,q,w}(\rho).
\end{equation}
Set $w_c=q/(d-2)$. If $0\leq w\leq w_c$, the unique maximizer is $\rho=1$
and
\begin{equation}\label{q12:eq:disordered}
 \Phi_{d,q,w}=q\left(1+\frac wq\right)^{d/2}.
\end{equation}
If $w>w_c$, let $h_*>1$ be the unique solution of
\begin{equation}\label{q12:eq:h-equation}
 h_*^{d-1}+q-1=w\sum_{j=1}^{d-2}h_*^j,
 \qquad R_*=h_*^{d-1}.
\end{equation}
Then $R_*$ is the unique maximizer in \eqref{q12:eq:main}, and
\begin{equation}\label{q12:eq:stationary-value}
\displaystyle
 \Phi_{d,q,w}=
 \frac{(R_*+w+q-1)^{d/2}}
      {(R_*^{d/(d-1)}+q-1)^{d/2-1}}.
\end{equation}
In this case $\Phi_{d,q,w}>q\left(1+\frac{w}{q}\right)^{d/2}$.

\end{theorem}

Let $\nu_{q,w}^{\wired}$ denote the infinite-volume wired random-cluster
measure on $\Td$, constructed in Subsection~\ref{q12:sec:wired}.

For a configuration $A$ on a finite graph $G$ of maximum degree at most
$d$, define its radius-$r$
\emph{local landscape} by
\begin{equation}\label{q12:eq:landscape-definition}
 S_r(G,A)=\frac1{v(G)}\sum_{v\in V(G)}
 \delta_{(B_r(G,v),v,A\cap E(B_r(G,v)))}.
\end{equation}
Here $B_r(G,v)$ is the induced graph ball, and the atoms are rooted
isomorphism classes with open/closed edge marks. For fixed $d,r$ these
classes form a finite set $\Omega_{d,r}$. Write
$\nu_{q,w,r}^{\wired}$ for the law of the corresponding marked ball
under $\nu_{q,w}^{\wired}$, and use
$d_{\mathrm{TV}}(\rho,\eta)=\frac12\sum_{\omega\in\Omega_{d,r}}
|\rho(\omega)-\eta(\omega)|$.

\begin{theorem}[Exponentially typical local configurations]\label{q12:thm:local}
Let $d\geq3$ and let $(G_n)_n$ be finite simple $d$-regular graphs
with $G_n\to\Td$. Fix $1\leq q\leq2$ and $w\geq0$, and sample
$A_n\sim\mu_{G_n,q,w}$. For every integer $r\geq0$ and $\varepsilon>0$
there are $c,C>0$, depending only on $d,q,w,r,\varepsilon$, such that
for all sufficiently large $n$,
\begin{equation}\label{q12:eq:landscape-exponential}
 \Pp\!\left(d_{\mathrm{TV}}\bigl(S_r(G_n,A_n),
             \nu_{q,w,r}^{\wired}\bigr)>\varepsilon\right)
 \leq C e^{-c v(G_n)}.
\end{equation}
In particular,
for every bounded function $H$ of a finite-radius rooted graph with
open/closed edge marks,
\begin{equation}\label{q12:eq:empirical}
 \frac1{v(G_n)}\sum_{v\in V(G_n)} H(G_n,A_n,v)
 \ \xrightarrow{\ \Pp\ }\
 \E_{\nu_{q,w}^{\wired}}H(\Td,A,o),
\end{equation}
and every fixed positive deviation in \eqref{q12:eq:empirical} has
exponentially small probability. Thus a single sample has the wired
frequencies of all marked radius-$r$ neighborhoods with exponentially
high probability.

For $w\leq q/(d-2)$, the wired measure is Bernoulli bond percolation
with parameter $w/(q+w)$. For $w>q/(d-2)$ and $q>1$, it is the
nontrivial wired measure described explicitly in
Subsection~\ref{q12:sec:wired}. 
\end{theorem}

\begin{remark}
      Similar concentration results were shown for the random cluster model in the $q>2$ regime by Borbényi and Bencs, see \cite{BBLocalWeakLimits}.
\end{remark}

The sole previously established pressure input is the $q=2$ endpoint of
Bencs--Borbényi--Csikvári~\cite[Theorem~1.1]{BBC}: for such graph
sequences the Ising pressure is $\log\max_{\rho\geq1}f_{d,2,w}(\rho)$, first shown in \cite{dembo2010ising}.
The endpoint $q=1$ is the exact identity
$Z_G(1,w)=(1+w)^m$. 

\subsection{The fixed-\texorpdfstring{$x$}{x} interpolation}\label{q12:sec:interpolation}

\begin{figure}
    \centering
    \includegraphics[width=0.7\linewidth]{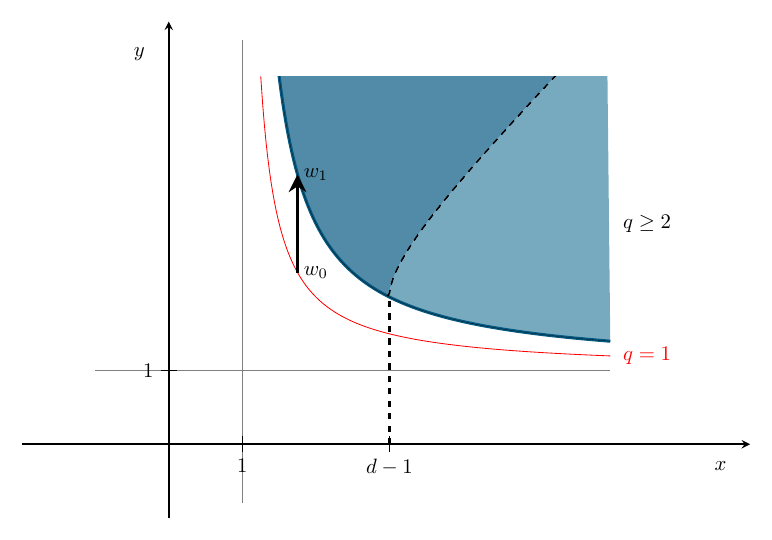}
    \caption{We interpolate between the endpoints of the arrow. At the endpoints, the free energy is known, and growth along the arrow can be bounded using the wired boundary condition Gibbs measure. As it turns out, if we integrate that upper bound, we get the difference between the endpoints. Therefore, the growth has to be that computed upper bound.}
    \label{fig:placeholder1}
\end{figure}

The Tutte coordinate held fixed is $x=1+q/w$. We write
\[
 a=x-1>0,\qquad q=at,
\]
and vary the edge activity $t$ on
\begin{equation}\label{q12:eq:path}
 I_a=[t_0,t_1]=[1/a,2/a].
\end{equation}
For a fixed graph, put
\begin{equation}\label{q12:eq:Fpath}
 F_{G,a}(t)=\frac1N\log Z_G(at,t)
 =\frac1N\log\sum_{A\subseteq E(G)}a^{k_G(A)}t^{|A|+k_G(A)}.
\end{equation}
This is a reparametrization, not a change in the definition of $Z_G$.
Differentiation gives
\begin{equation}\label{q12:eq:path-derivative}
 F_{G,a}'(t)=\frac1t\E_{\mu_{G,at,t}}
                       \frac{|A|+k_G(A)}N.
\end{equation}
If $o$ is a uniformly chosen vertex and $C_o(A)$ is its open component,
then
\begin{equation}\label{q12:eq:s-finite}
 \frac{|A|+k_G(A)}N
 =\frac1N\sum_{v\in V(G)}
      \left(\frac{\deg_A(v)}2+\frac1{|C_v(A)|}\right).
\end{equation}
For a $d$-regular graph,
\begin{equation}\label{q12:eq:derivative-bound}
 0\leq F_{G,a}'(t)\leq\frac{d/2+1}{t}.
\end{equation}
In particular, the derivatives are uniformly bounded on $I_a$.

The component term causes no discontinuity under local convergence.
With $1/\infty=0$, the function
\[
 K_L(A,o)=\frac{\ind_{\{|C_o(A)|\leq L\}}}{|C_o(A)|}
\]
is determined by the marked radius-$L$ ball, and
\begin{equation}\label{q12:eq:component-local}
 0\leq\frac1{|C_o(A)|}-K_L(A,o)\leq\frac1{L+1}.
\end{equation}
Thus $\E[\deg_A(o)/2+1/|C_o(A)|]$ passes to any bounded-degree
marked local limit.

\begin{lemma}[Two-endpoint interpolation]\label{q12:lem:squeeze}
Let $F_n$ be continuously differentiable on a compact interval $[u,v]$,
with uniformly bounded derivatives. Suppose that $P$ is continuously
differentiable there, that
\[
 F_n(u)\longrightarrow P(u),\qquad F_n(v)\longrightarrow P(v),
 \qquad \limsup_n F_n'(t)\leq P'(t)\quad(u<t<v).
\]
Then $F_n(t)\to P(t)$ for every $t\in[u,v]$.
\end{lemma}
\begin{proof}
The uniform derivative bound and the reverse Fatou inequality imply
\[
 \limsup_n\int_\alpha^\beta F_n'(t)\dd t
 \leq\int_\alpha^\beta P'(t)\dd t
 \qquad(u\leq\alpha\leq\beta\leq v).
\]
Integrating from the left endpoint gives
$\limsup_n F_n(t)\leq P(u)+P(t)-P(u)=P(t)$.
Integrating backwards from the right endpoint gives
$\liminf_n F_n(t)\geq P(v)-[P(v)-P(t)]=P(t)$.
No convergence of the derivatives has been assumed.
\end{proof}

\subsection{The wired comparison: a monotone expression for the surplus}
\label{q12:sec:surplus}

The summand in \eqref{q12:eq:s-finite} is pointwise increasing
in the open edges, but this claim is non-trivial: its degree term increases, while its component term
decreases. However the right hand side shows that it is indeed monotone increasing: adding an edge increases $|A|$ by $1$, and may not change, or decrease the number of components by $1$. However, this proof does not work directly in the infinite setting.

The following mass-transport identity supplies the needed
comparison after averaging.

A law of a rooted marked graph is \emph{unimodular} if, for every
nonnegative isomorphism-invariant measurable transport $M(A,u,v)$,
\begin{equation}\label{q12:eq:MTP}
 \E\sum_v M(A,o,v)=\E\sum_v M(A,v,o).
\end{equation}
Uniformly rooted finite marked graphs satisfy this by double counting;
the property is preserved by local weak limits. We use this standard
form of the mass-transport principle~\cite{AldousLyons}. However, in this section we only talk about automorphism invariant measures on the $d$-regular tree: these measures are clearly unimodular, as for all $u,v$, there is an automorphism that swaps $u$ and $v$.

\begin{lemma}[Surplus identity]\label{q12:lem:surplus}

Let $\nu$ be a unimodular law of an open subgraph of $\Td$. Write
\[
 s(\nu)=\E_\nu\left[\frac{\deg_A(o)}2+\frac1{|C_o(A)|}\right].
\]
Then if $\nu$ and $\nu'$ are unimodular and
$\nu\preceq\nu'$ in stochastic order, then $s(\nu)\leq s(\nu')$.

\end{lemma}

\begin{proof}

For an open subgraph $A$ of $\Td$, define $D_\infty(A,o)$ to be the number
of incident open edges $ou$ for which the component of $u$ in
$A\setminus\{o\}$ is infinite. It counts distinct open branches leading
to infinity, not the number of infinite components after any boundary
identification.

We show that 
\begin{equation}\label{q12:eq:surplus}
 \displaystyle
 s(\nu)=1+\frac12\E_\nu\bigl[(D_\infty(A,o)-2)_+\bigr],
\end{equation}
which implies the monotonicity of the functional $s$.

Put $D=\deg_A(o)$, $K=D_\infty(A,o)$, and
$\kappa=\E[1/|C_o(A)|]$. Averaging degrees over finite components by
mass transport gives
\begin{equation}\label{q12:eq:finite-MTP}
 \E[D\ind_{\{|C_o|<\infty\}}]
 =2\Pp(|C_o|<\infty)-2\kappa.
\end{equation}

This equality is the well-known formula for finite forests: $$\#\text{edges}=\#\text{vertices}-\#\text{components}.$$ 

For example, each vertex of a finite component sends its degree divided
by the component size to each vertex in that component. The total degree
of a finite tree of size $j$ is $2(j-1)$, proving this identity.

For the second transport, every vertex with exactly one infinite open
branch sends one unit to its neighbor in that branch; all other vertices
send zero. At a vertex of an infinite component, the received mass is
exactly the number of finite incident open branches, namely $D-K$.
Indeed, a neighbor points towards the vertex precisely when the branch
on the neighbor's side is finite. Local finiteness ensures that a vertex
in an infinite component has at least one infinite branch. Therefore, by MTP,
\begin{equation}\label{q12:eq:infinite-MTP}
 \E[(D-K)\ind_{\{|C_o|=\infty\}}]=\Pp(K=1).
\end{equation}
There is no contribution from finite components. Combining
\eqref{q12:eq:finite-MTP} and \eqref{q12:eq:infinite-MTP},
\begin{align*}
 s(\nu)
 &=\Pp(|C_o|<\infty)+\frac12\E[D\ind_{\{|C_o|=\infty\}}]\\
 &=1+\frac12\E[(D-2)\ind_{\{|C_o|=\infty\}}]\\
 &=1+\frac12\bigl(\E[K-2\ind_{\{K\geq1\}}]+\Pp(K=1)\bigr)\\
 &=1+\frac12\E[(K-2)_+].
\end{align*}
Finally, $D_\infty(A,o)$ is increasing in $A$, which proves the monotonicity.

\end{proof}

\begin{remark}\label{q12:rem:unimodularity}
In the case when $\nu$ and $\nu'$ have a unimodular monotone coupling (which is the case in the application), this lemma also can be found in \cite{lovasz2024matroid,berczi2026cycle}, although the language is different.
There it is formulated for measurable edge subsets of graphings. Under this correspondence, one obtains a
similar proof using the properties of the rank function.
\end{remark}

\subsubsection{Domination of local limits by the wired tree measure}
For $q\geq1$, conditioning a random-cluster edge on all other edges
gives open probability
\begin{equation}\label{q12:eq:conditional}
 \begin{cases}
 w/(1+w),&\text{if its endpoints are already connected},\\
 w/(q+w),&\text{otherwise}.
 \end{cases}
\end{equation}

On a finite ball in $\Td$, \emph{wired} means that all boundary vertices
are identified. The resulting measures, restricted to any fixed smaller
ball, decrease as the outer radius increases. Their limit
$\nu_{q,w}^{\wired}$ is independent of the exhaustion, by cofinality, and
is invariant under all automorphisms of $\Td$. It is consequently
unimodular. We suppress the boundary identification in the limiting
open/closed edge marks: open components below are actual components of
$\Td$.

\begin{lemma}\label{q12:lem:local-domination}
Fix $q\geq1,w>0$, and let $G_n\to\Td$ be $d$-regular. Every
subsequential marked local limit $\nu$ of
$(G_n,A_n,o_n)$, where $A_n\sim\mu_{G_n,q,w}$ and $o_n$ is uniform,
is unimodular and satisfies
\begin{equation}\label{q12:eq:domination}
 \nu\preceq\nu_{q,w}^{\wired}.
\end{equation}
In particular,
\begin{equation}\label{q12:eq:s-limsup}
 \limsup_n\E_{\mu_{G_n,q,w}}\frac{|A_n|+k_{G_n}(A_n)}{v(G_n)}
 \leq s(\nu_{q,w}^{\wired}).
\end{equation}
\end{lemma}
\begin{proof}
Compactness of bounded-degree marked rooted graphs gives subsequential
limits, all supported on open subgraphs of $\Td$. They are unimodular
as noted above. For cylinder functions on a fixed copy of $\Td$, use
compatible uniformly random rooted isomorphisms of the tree balls; the
wired law is invariant under these choices. Fix an increasing cylinder
function supported in radius
$R$, and take $L>R$. Except for $o(v(G_n))$ choices of the root, the
radius-$L$ ball in $G_n$ is a tree. Conditional on the exterior edge
configuration, its interior has a random-cluster law with a boundary
partition induced by exterior connections. The fully wired partition
is the largest boundary condition, so the conditional expectation of
the cylinder function is bounded by its wired radius-$L$ expectation.
The exceptional roots have vanishing contribution. Passing first to the
marked local limit and then letting $L\to\infty$ proves
\eqref{q12:eq:domination}.

For \eqref{q12:eq:s-limsup}, choose a subsequence realizing the upper
limit and then a further marked locally convergent subsequence.
Equation~\eqref{q12:eq:component-local} and locality of the degree give
convergence of its expectation to $s(\nu)$. Apply
Lemma~\ref{q12:lem:surplus} and \eqref{q12:eq:domination}.
\end{proof}

Thus, with
\begin{equation}\label{q12:eq:g-definition}
 g_a(t)=\frac1t s(\nu_{at,t}^{\wired}),
\end{equation}
we have proved the derivative bound:
\begin{equation}\label{q12:eq:derivative-upper}
 \limsup_n F_{G_n,a}'(t)\leq g_a(t)\qquad(t\in I_a).
\end{equation}

\subsection{Explicit computation in the wired tree measure}
\label{q12:sec:wired}
Now the aim is to show
\[
 \int_{I_a}g_a(t)\dd t
 =\log\max_{\rho\geq1}f_{d,2,2/a}(\rho)
   -\frac d2\log(1+1/a),
\]
the difference between the known Ising and percolation endpoint pressures.

\bigskip

Fix $d\geq3$, $1\leq q\leq2$ and $w\geq0$.
We derive the required probabilities by counting configurations on finite
wired trees and then taking the wired limit. This gives a direct derivation
of H\"aggstr\"om's tree calculation \cite{haggstrom1996random}; the correspondence with his parameters
and three-state description is recorded at the end of this subsection.

\subsubsection{Finite branch weights and the wired fixed point}
\begin{definition}[Forward tree]\label{q12:def:forward-tree}
Choose adjacent vertices $x,o$ of $\Td$ and delete the edge $xo$.
The component containing $o$, rooted at $o$, is a \emph{forward tree},
denoted $T_d^{\to}$. With edges oriented away from $o$, every vertex
has $d-1$ children. For an integer $\ell\geq0$, the \emph{forward
tree of depth $\ell$}, denoted $T_{d,\ell}^{\to}$, is its induced
subtree on vertices at distance at most $\ell$ from $o$; every
non-leaf vertex has $d-1$ children, and the leaves are at depth $\ell$.
\end{definition}

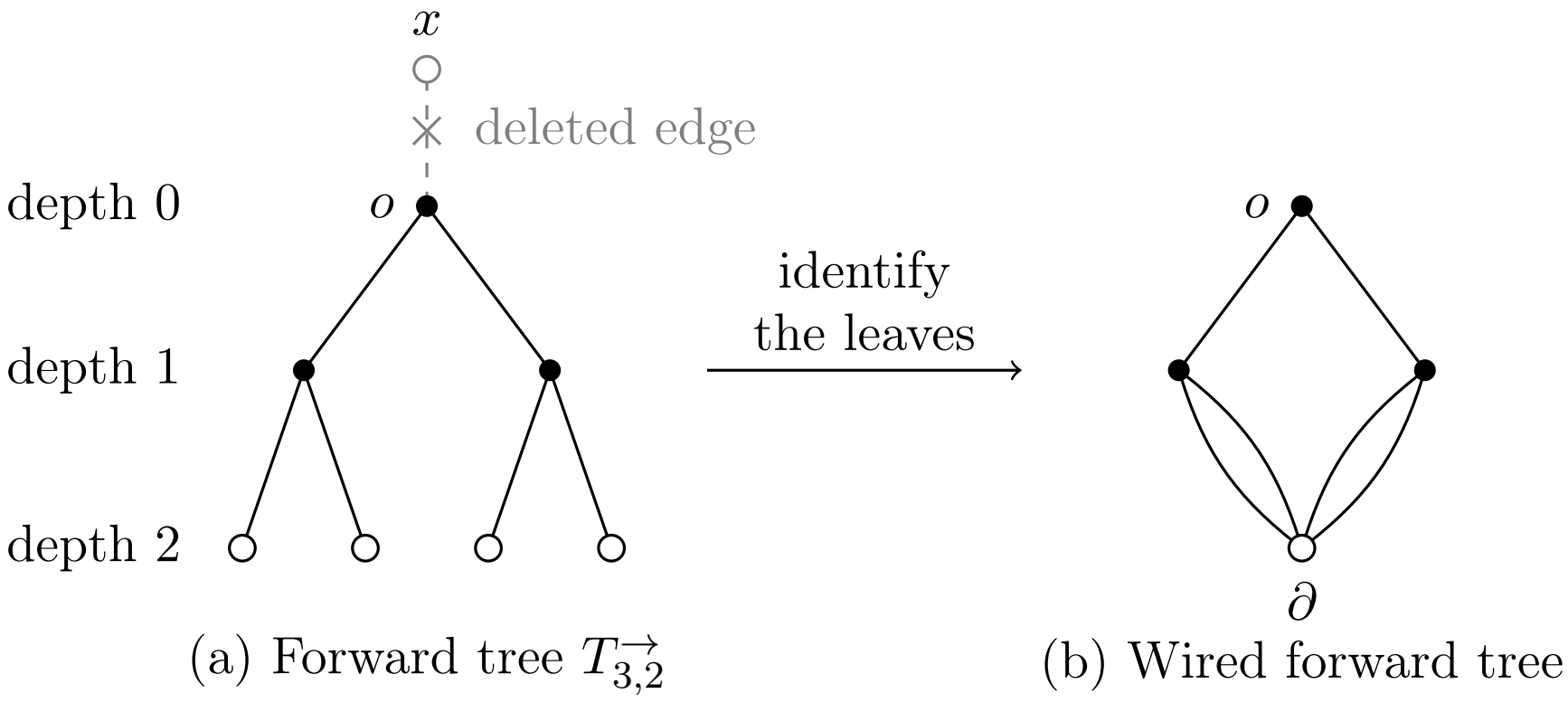
\begin{figure}[htbp]
\centering
\begin{tikzpicture}[
  vertex/.style={circle,fill=black,inner sep=1.6pt},
  boundary/.style={circle,draw=black,fill=white,inner sep=1.9pt},
  every node/.style={font=\small},line width=0.6pt]
  \begin{scope}[xshift=-3.2cm]
    \coordinate (root) at (0,2.5);
    \coordinate (left) at (-0.9,1.3);
    \coordinate (right) at (0.9,1.3);
    \draw (root)--(left) (root)--(right);
    \draw (left)--(-1.35,0) (left)--(-0.45,0);
    \draw (right)--(0.45,0) (right)--(1.35,0);
    \draw[gray,dashed] (root)--(0,3.5);
    \draw[gray] (-0.1,2.95)--(0.1,3.15)
                (-0.1,3.15)--(0.1,2.95);
    \node[boundary,draw=gray,label=above:{$x$}] at (0,3.5) {};
    \node[gray,anchor=west] at (0.2,3.05) {deleted edge};
    \node[vertex,label=left:{$o$}] at (root) {};
    \node[vertex] at (left) {};
    \node[vertex] at (right) {};
    \foreach \x in {-1.35,-0.45,0.45,1.35}
      \node[boundary] at (\x,0) {};
    \node[anchor=east] at (-1.65,2.5) {depth $0$};
    \node[anchor=east] at (-1.65,1.3) {depth $1$};
    \node[anchor=east] at (-1.65,0) {depth $2$};
    \node at (0,-0.85) {(a) Forward tree $T_{3,2}^{\to}$};
  \end{scope}
  \draw[->] (-1.15,1.3)--(1.15,1.3)
    node[midway,above,align=center] {identify\\the leaves};
  \begin{scope}[xshift=3.2cm]
    \coordinate (wiredroot) at (0,2.5);
    \coordinate (wiredleft) at (-0.9,1.3);
    \coordinate (wiredright) at (0.9,1.3);
    \coordinate (wired) at (0,0);
    \draw (wiredroot)--(wiredleft) (wiredroot)--(wiredright);
    \draw (wiredleft) to[bend left=18] (wired);
    \draw (wiredleft) to[bend right=18] (wired);
    \draw (wiredright) to[bend left=18] (wired);
    \draw (wiredright) to[bend right=18] (wired);
    \node[vertex,label=left:{$o$}] at (wiredroot) {};
    \node[vertex] at (wiredleft) {};
    \node[vertex] at (wiredright) {};
    \node[boundary,label=below:{$\partial$}] at (wired) {};
    \node at (0,-0.85) {(b) Wired forward tree};
  \end{scope}
\end{tikzpicture}
\caption{A forward tree of depth $2$ for $d=3$, and its
wired version. The dashed parent edge $xo$ is deleted and is not part
of the forward tree. Identifying the four leaves creates the single
boundary vertex $\partial$, with two parallel edges from each
level-one vertex.}
\label{q12:fig:forward-tree}
\end{figure}

Thus each of the $d$ branches incident to a root of $\Td$ consists of
one edge followed by a forward tree. For the finite branch calculation,
identify all leaves of $T_{d,\ell}^{\to}$ with one boundary vertex
$\partial$, retaining every edge, including any parallel edges created
by this identification; see Figure~\ref{q12:fig:forward-tree}. Give the
component containing $\partial$ weight $1$, and every other component
weight $q$. This removes the same factor $q$ from every configuration,
so it does not change the random-cluster probabilities.

For an open edge set $\omega$, let $k_\partial(\omega)$ count the
components not containing $\partial$, and put
$W_\ell(\omega)=w^{|\omega|}q^{k_\partial(\omega)}$. Define
\begin{equation}\label{q12:eq:branch-weights}
 U_\ell=\sum_{\omega:\,o\leftrightarrow\partial}W_\ell(\omega),
 \qquad
 V_\ell=\frac1q
       \sum_{\omega:\,o\not\leftrightarrow\partial}W_\ell(\omega).
\end{equation}
Thus $U_\ell+qV_\ell$ is the partition function. The factor $1/q$
in $V_\ell$ omits the finite root component's weight, so that this
component can later be joined to a parent without counting its weight
twice. At depth zero the root is the boundary itself, giving
$U_0=1$ and $V_0=0$.

Build the next forward tree by attaching $d-1$ such branches to a new root.
Temporarily give the new root component weight $1$, whether or not it
meets $\partial$. The contribution from one child is determined by four
possibilities:
\[
 \begin{array}{c|c|c}
 \text{child edge}&\text{child's component}&\text{weight}\\ \hline
 \text{closed}&\text{connected to }\partial&U_\ell\\
 \text{closed}&\text{disconnected from }\partial&qV_\ell\\
 \text{open}&\text{disconnected from }\partial&wV_\ell\\
 \text{open}&\text{connected to }\partial&wU_\ell
 \end{array}
\]
In the third case the child's finite root component merges with the new
root component, which explains the absence of a factor $q$. Only the
last case connects the new root to $\partial$ through that child. Set
\[
 C_\ell=U_\ell+(q+w)V_\ell,\qquad
 T_\ell=C_\ell+wU_\ell.
\]
Here $C_\ell$ sums the first three cases, and $T_\ell$ sums all four.
The branch contributions multiply: their only shared component is the
wired component, whose weight is $1$, and the new root component's weight
has been postponed. Consequently
\begin{equation}\label{q12:eq:branch-recursion}
 V_{\ell+1}=C_\ell^{d-1},\qquad
 U_{\ell+1}=T_\ell^{d-1}-C_\ell^{d-1}.
\end{equation}
If the root stays disconnected, its single factor $q$ is restored in
$U_{\ell+1}+qV_{\ell+1}$.

For $\ell\geq1$ we have $V_\ell>0$. Put
$R_\ell=1+U_\ell/V_\ell$, with the convention $R_0=\infty$.
Equation~\eqref{q12:eq:branch-recursion} gives
\begin{equation}\label{q12:eq:recursion}
 R_{\ell+1}=
 \left(\frac{(1+w)R_\ell+q-1}{R_\ell+w+q-1}\right)^{d-1},
 \qquad R_0=\infty.
\end{equation}
The map is increasing on $[1,\infty]$, takes values at least $1$, and
has value $(1+w)^{d-1}$ at infinity. Therefore the iterates decrease to a
fixed point $R_*\geq1$. Every fixed point in $[1,\infty)$ lies below
every iterate, so $R_*$ is the largest fixed point. Set $h_*=R_*^{1/(d-1)}$.

\begin{lemma}[Selection and uniqueness of the wired branch]
\label{q12:lem:branch}
For $1\leq q\leq2$, if $w\leq q/(d-2)$, then $R_*=h_*=1$.
If $w>q/(d-2)$, there is exactly one fixed point $R>1$, and it is
$R_*$; its parameter $h_*>1$ is determined by
\eqref{q12:eq:h-equation}. The selected $h_*(q,w)$ is continuous in
$(q,w)$ on $[1,2]\times[0,\infty)$.
\end{lemma}
\begin{proof}
Writing a fixed point as $R=h^{d-1}$, its equation factors as
\begin{equation}\label{q12:eq:factor}
 h(h^{d-1}+w+q-1)-((1+w)h^{d-1}+q-1)
 =(h-1)\left(h^{d-1}+q-1-w\sum_{j=1}^{d-2}h^j\right)=0.
\end{equation}
For $h\geq1$, write
\[
 S(h)=\sum_{j=1}^{d-2}h^j,\qquad W_q(h)=\frac{h^{d-1}+q-1}{S(h)}.
\]
Then $W_q(1)=q/(d-2)$ and $W_q(h)\to\infty$ as $h\to\infty$.
Moreover,
\begin{equation}\label{q12:eq:W-positive}
 hS(h)^2W_q'(h)
 =\sum_{j=1}^{d-2}j h^j\bigl(h^{2(d-1-j)}-(q-1)\bigr).
\end{equation}
For $1\leq q\leq2$, this is positive for $h>1$; it is also positive
at $h=1$ when $q<2$. Hence $W_q$ is strictly increasing on $[1,\infty)$.
Thus a solution $h>1$ of $W_q(h)=w$ exists exactly when $w>q/(d-2)$,
and it is unique. The iteration selects this solution when it exists,
and otherwise selects $h=1$.

For continuity, note that $W_q(h)\geq h/(d-2)$, so selected solutions
remain bounded when $(q,w)$ ranges over a compact set. Any subsequential
limit of solutions with $h_*>1$ satisfies $W_q(h)=w$. Strict monotonicity
identifies it with the selected solution, including $h=1$ at criticality.
Below criticality, $h_*=1$ in a neighborhood. This proves joint continuity.
\end{proof}

\subsubsection{Root and edge probabilities}
In this subsubsection, we turn the fixed point \(R_*\) into the quantities used by the pressure and local-landscape proofs. However, the full root distribution calculated here is more than those proofs require.

We now join $d$ forward branches at a root, rather than $d-1$ branches.
This is a wired ball in $T_d$. Let $Y_\ell$ count the root edges that
are open and whose child root reaches $\partial$ within its own
forward branch. If $Y_\ell=0$, the root component does not meet $\partial$
and receives weight $q$; otherwise it joins the wired component and
receives weight $1$. The four-case decomposition above gives
\begin{equation}\label{q12:eq:finite-root-weights}
 \begin{aligned}
 \mathcal Z_\ell&=T_\ell^d+(q-1)C_\ell^d,\\
 \text{weight}(Y_\ell=0)&=qC_\ell^d,\\
 \text{weight}(Y_\ell=j)&=\binom dj(wU_\ell)^jC_\ell^{d-j}
                 \qquad(1\leq j\leq d).
 \end{aligned}
\end{equation}
For the last line, choose the $j$ boundary-reaching edges; each has
weight $wU_\ell$, and every other child contributes $C_\ell$.

Put $z_\ell=C_\ell/T_\ell$ and $b_\ell=1-z_\ell=wU_\ell/T_\ell$.
Dividing \eqref{q12:eq:finite-root-weights} by $T_\ell^d$ shows that
$Y_\ell$ has a binomial distribution with parameter $b_\ell$, except
that the weight at zero is multiplied by $q$ and the law is then
renormalized. Also, conditionally on the set of boundary-reaching
edges, the other root edges are independent. Each of them is open
with probability
\[
 \alpha_\ell=\frac{wV_\ell}{C_\ell}
            =\frac{w}{R_\ell+w+q-1},
\]
because the open case among the three cases counted by $C_\ell$ has
weight $wV_\ell$.

We justify the passage to infinite components before using these formulas.
Extend each wired-ball configuration to $T_d$ by opening every exterior
edge, and couple these configurations decreasingly as the balls grow.
For each root edge, its contribution to $Y_\ell$ is then the indicator
of an infinite open path in its outward direction. These indicators
decrease to the corresponding indicators in the limiting wired law:
if an outward infinite path exists at every stage, K\"onig's lemma on
the locally finite forward tree gives a path in the intersection. Hence
$Y_\ell\downarrow Y=D_\infty(o)$, and the indicators of $Y_\ell=0$
increase to the indicator that the root component is finite.
The indicator that a fixed root edge is open and the root component
is finite also converges, as a product of two convergent indicators.
Bounded convergence therefore transfers the finite-tree calculations
to $\nu_{q,w}^{\wired}$.

All quantities below are evaluated at the selected fixed point. Write
\begin{equation}\label{q12:eq:ABHD}
 \begin{aligned}
 A&=(1+w)R_*+q-1,& B&=R_*+w+q-1,\\
 H&=h_*^d+q-1,&
 D&=(1+w)R_*^2+2(q-1)R_*+(q-1)(w+q-1).
 \end{aligned}
\end{equation}
The fixed-point equation gives
\begin{equation}\label{q12:eq:AB-relations}
 A=h_*B,\qquad D=R_*A+(q-1)B=BH,
 \qquad A^d+(q-1)B^d=B^dH.
\end{equation}
Since $C_\ell/V_\ell\to B$ and $T_\ell/V_\ell\to A$, we obtain
\[
 z_*:=\lim_\ell z_\ell=\frac BA=\frac1{h_*},\qquad
 \alpha_\fin:=\lim_\ell\alpha_\ell=\frac wB.
\]
Thus \eqref{q12:eq:finite-root-weights} yields the full root law
\begin{equation}\label{q12:eq:haggstrom-root-law}
 \Pp(Y=j)=
 \begin{cases}
 \displaystyle\frac{qz_*^d}{1+(q-1)z_*^d},&j=0,\\[2mm]
 \displaystyle\frac{\binom dj(1-z_*)^jz_*^{d-j}}{1+(q-1)z_*^d},
       &1\leq j\leq d.
 \end{cases}
\end{equation}
In particular,
\[
 p_\fin:=\Pp(|C_o|<\infty)=\Pp(Y=0)=\frac qH,\qquad
 \frac{\E Y}{d}=\frac{1-z_*}{1+(q-1)z_*^d}
              =\frac{wR_*(R_*-1)}D.
\]
The last equality uses $A-B=w(R_*-1)$ and $D=BH$.

For a fixed edge $e$ incident to the root, let $\pi$ be its open
probability and $\tau$ its probability of being open and belonging to
a finite component. A boundary-reaching edge is open; each remaining
edge opens with probability $\alpha_\fin$. By symmetry and the finite
conditional calculation,
\begin{align*}
 \pi&=\frac{\E Y}{d}
       +\alpha_\fin\left(1-\frac{\E Y}{d}\right)
   =\frac wB+\frac{R_*+q-1}{B}\frac{wR_*(R_*-1)}D
   =\frac{w(R_*^2+q-1)}D,\\
 \tau&=\Pp(Y=0)\alpha_\fin=\frac qH\frac wB=\frac{qw}D.
\end{align*}
We have proved
\begin{equation}\label{q12:eq:probabilities}
 \begin{aligned}
 p_\fin&:=\nu_{q,w}^{\wired}(|C_o|<\infty)=\frac qH,\\
 \pi&:=\nu_{q,w}^{\wired}(e\text{ open})=
                         \frac{w(R_*^2+q-1)}D,\\
 \tau&:=\nu_{q,w}^{\wired}(e\text{ open and in a finite component})
                         =\frac{qw}D.
 \end{aligned}
\end{equation}
These formulas also cover $R_*=1$: then the root is finite almost
surely and $\pi=\tau=w/(q+w)$. In particular, no separate limiting
interpretation is needed at criticality or at $w=0$.

Since $\E[\deg_A(o)\ind_{\{|C_o|<\infty\}}]=d\tau$, the finite-tree
mass-transport identity \eqref{q12:eq:finite-MTP} now gives the
component density
\begin{equation}\label{q12:eq:kappa}
 {\displaystyle
 \kappa_{q,w}:=\E_{\nu_{q,w}^{\wired}}\frac1{|C_o|}
   =p_\fin-\frac d2\tau
   =\frac qH\left(1-\frac{dw}{2B}\right).}
\end{equation}
The observable needed for interpolation is therefore
\begin{equation}\label{q12:eq:s-wired}
 {\displaystyle
 s(\nu_{q,w}^{\wired})
 =\frac d2\pi+\kappa_{q,w}
 =\frac qH+\frac{dw(R_*^2-1)}{2D}.}
\end{equation}
At and below the threshold $R_*=1$, this value is $1$.

\subsubsection{Relation to H\"aggstr\"om's calculation}
H\"aggstr\"om writes $T_n$ for the tree of degree $n+1$ and uses the
edge parameter $p$. Thus
\begin{equation}\label{q12:eq:haggstrom-parameters}
 n=d-1,\qquad p=\frac{w}{1+w},\qquad \frac p{1-p}=w.
\end{equation}
His maximal measure is the decreasing all-open-boundary limit used
above; see \cite[Lemma~3.1]{haggstrom1996random}. His three edge states
$0',1',2'$ mean, respectively, closed, open without an outward infinite
path, and open with such a path. They are exactly the cases counted
above, with the two closed cases grouped together. Our $Y$ counts the
state-$2'$ edges at the root.

For $w>w_c$, the parameters in his construction are
\begin{equation}\label{q12:eq:haggstrom-chain}
 b=1-z_*,\qquad
 c=\frac{R_*-1}{R_*+q-1},\qquad
 a=\alpha_\fin=\frac wB.
\end{equation}
We retain $\alpha_\fin$ for his $a$ in our calculations, leaving $a$
for the fixed-coordinate interpolation. Here
$c=\lim_\ell U_\ell/(U_\ell+qV_\ell)$ is the probability that the
root of a forward branch reaches its wired boundary. The parameter $b$
is the success parameter of the binomial law conditioned on $Y>0$;
the unconditional probability that a fixed root edge has an outward
infinite path is instead $\E Y/d$. Thus
\eqref{q12:eq:haggstrom-root-law} is precisely the modified binomial
root law in \cite[Section~2, p.~238]{haggstrom1996random}, now obtained
by the finite-weight calculation \eqref{q12:eq:finite-root-weights}.

Above threshold, write $z=1-b$, which is the variable denoted by $x$
in that paper. Substituting $h=1/z$ into the fixed-point equation gives
\begin{equation}\label{q12:eq:haggstrom-scalar}
 c=\frac{1-z^{d-1}}{1+(q-1)z^{d-1}},\qquad
 g(z):=1+(q-1)z^{d-1}-w\sum_{j=1}^{d-2}z^j=0,\qquad 0<z<1.
\end{equation}
These are his equations~(18)--(20)
\cite[p.~245]{haggstrom1996random}. They also give
\[
 a=\alpha_\fin=\frac{(1-z_*)z_*^{d-2}}{1-z_*^{d-1}},
\]
as on p.~238 of that paper. This last expression is used only when
$z_*<1$; our formula $\alpha_\fin=w/B$ remains valid when $z_*=1$.
Our largest-$R$ selection is his smallest-$z$ selection
\cite[proof of Theorem~1.6, p.~248]{haggstrom1996random}.
Finally, our threshold and continuity statement become
\begin{equation}\label{q12:eq:haggstrom-critical}
 p_c(q)=\frac{q}{d+q-2},\qquad
 w_c=\frac{p_c(q)}{1-p_c(q)}=\frac q{d-2},
\end{equation}
in agreement with \cite[Theorems~1.5--1.6]{haggstrom1996random}.

\subsection{The primitive and the Bethe maximum}\label{q12:sec:primitive}

We now construct a function whose derivative along $q=at$, $w=t$ is
the observable $s(\nu_{at,t}^{\wired})/t$. The vertex and edge weights
from the finite-tree calculation suggest the following expression.
For a variable $R>0$, set
\begin{equation}\label{q12:eq:Bethe-functional}
 \begin{aligned}
 A(R)&=(1+w)R+q-1, & B(R)&=R+w+q-1,\\
 V(R)&=A(R)^d+(q-1)B(R)^d,
 &D(R)&=(1+w)R^2+2(q-1)R+(q-1)(w+q-1),\\
 \cB(q,w;R)&=\log V(R)-\frac d2\log D(R).
 \end{aligned}
\end{equation}

Define the selected value
\begin{equation}\label{q12:eq:P-definition}
 P_d(q,w)=\cB(q,w;R_*(q,w)).
\end{equation}
This is a candidate pressure at this stage; its identification with the
finite-graph limit is proved in Subsection~\ref{q12:sec:proof}.
By \eqref{q12:eq:AB-relations},
\begin{equation}\label{q12:eq:P-explicit}
 P_d(q,w)=\frac d2\log B-\left(\frac d2-1\right)\log H.
\end{equation}

\subsubsection{Stationarity and the derivative identities}
At a fixed point, $A^{d-1}=R_*B^{d-1}$, and direct differentiation gives
\begin{equation}\label{q12:eq:stationarity}
 \left.\partial_R\cB(q,w;R)\right|_{R=R_*}=0.
\end{equation}
Indeed,
\[
 \frac{V_R}{V}
 =\frac{d((1+w)R_*+q-1)}{BH}
 =\frac d2\frac{D_R}{D}.
\]
For the parameter derivatives, still holding $R$ fixed during
differentiation,
\begin{equation}\label{q12:eq:partial-w}
 \left.\partial_w\cB\right|_{R=R_*}
 =\frac d2\frac{R_*^2+q-1}{D}
 =\frac{d\pi}{2w}.
\end{equation}
The last quotient is used for $w>0$; the preceding rational expression
also gives the derivative at $w=0$.
For the derivative in $q$,
\[
 V_q=dA^{d-1}+B^d+d(q-1)B^{d-1},\qquad D_q=2R+w+2(q-1).
\]
Thus
\begin{equation}\label{q12:eq:partial-q}
 \left.\partial_q\cB\right|_{R=R_*}
 =\frac{d(R_*+q-1)+B-\frac d2(2R_*+w+2(q-1))}{BH}
 =\frac{B-dw/2}{BH}
 =\frac{\kappa_{q,w}}q.
\end{equation}
In particular, the component-density term of the derivative is computed,
not inferred by analogy with integer-spin models.

\begin{proposition}[The primitive along the interpolation path]
\label{q12:prop:primitive}
For every $a>0$, $P_a(t):=P_d(at,t)$ is continuously differentiable on
$I_a$, with one-sided derivatives at its endpoints, and
\begin{equation}\label{q12:eq:primitive}
 {\displaystyle
 P_a'(t)=\frac1t\left(\frac d2\pi_{at,t}+\kappa_{at,t}\right)
       =\frac1t s(\nu_{at,t}^{\wired})=g_a(t).}
\end{equation}
\end{proposition}
\begin{proof}
The condition $t>at/(d-2)$ is equivalent to $a<d-2$.
Consequently the entire fixed-$a$ interval is either supercritical,
critical, or subcritical; it does not cross a transition.
If $a\geq d-2$, then $R_*=1$ throughout, and
\[
 P_a(t)=\log t+\left(1-\frac d2\right)\log a
                  +\frac d2\log(a+1),
\]
whose derivative is $1/t$, as required by \eqref{q12:eq:s-wired}.

If $a<d-2$, the selected $h_*>1$ is a smooth function on the whole
interval, including one-sided at the endpoints. This follows from
\eqref{q12:eq:W-positive} and the implicit function theorem, since
$W_q'(h_*)>0$ even when $q=2$. The chain-rule term involving $R_*'(t)$
vanishes by \eqref{q12:eq:stationarity}. Equations
\eqref{q12:eq:partial-w}--\eqref{q12:eq:partial-q} therefore give
\[
 P_a'(t)=\frac{d\pi_{at,t}}{2t}
             +a\frac{\kappa_{at,t}}{at}.
\]
All its terms are continuous, proving the assertion.
\end{proof}

\subsubsection{Identification as the maximum over \texorpdfstring{$\rho\geq1$}{rho>=1}}
\begin{proposition}\label{q12:prop:maximum}
For $1<q\leq2$ and $w\geq0$,
\begin{equation}\label{q12:eq:P-max}
 e^{P_d(q,w)}=\max_{\rho\geq1}f_{d,q,w}(\rho),
\end{equation}
with the unique maximizer specified in Theorem~\ref{q12:thm:main}.
For $q=1$, $e^{P_d(1,w)}=(1+w)^{d/2}$.
\end{proposition}
\begin{proof}
Let $q>1$ and put $h=\rho^{1/(d-1)}$.
The numerator of \eqref{eq:bethe-one-variable} before raising to $d/2$ is $D(\rho)$.
Differentiating and simplifying gives
\begin{align}
 \frac{\partial}{\partial\rho}\log f_{d,q,w}(\rho)
 &=\frac{d(q-1)\bigl((1+w)\rho+q-1-h(\rho+w+q-1)\bigr)}
          {D(\rho)(h^d+q-1)}\label{q12:eq:f-derivative}\\
 &=-\frac{d(q-1)(h-1)\bigl(h^{d-1}+q-1-wS(h)\bigr)}
          {D(\rho)(h^d+q-1)}.\nonumber
\end{align}
For $h>1$, the sign is therefore the opposite of $W_q(h)-w$.
By Lemma~\ref{q12:lem:branch}, $f$ is strictly decreasing on $(1,\infty)$
when $w\leq q/(d-2)$. Above the threshold it first increases strictly,
up to $\rho=R_*$, and then decreases strictly. This proves global, not
merely stationary, maximality and the strict inequality above threshold.
At the selected fixed point,
\[
 f_{d,q,w}(R_*)=\frac{(BH)^{d/2}}{H^{d-1}}
              =\frac{B^{d/2}}{H^{d/2-1}}
              =e^{P_d(q,w)}.
\]
For $q=1$, \eqref{q12:eq:Bethe-functional} simplifies to
$\cB(1,w;R)=\frac d2\log(1+w)$ independently of $R$.
\end{proof}

\subsection{Completion of the pressure proof}\label{q12:sec:proof}

\begin{proof}[Proof of Theorem~\ref{q12:thm:main}]
The cases $w=0$ and $q=1$ are immediate from
$Z_G(q,0)=q^N$ and $Z_G(1,w)=(1+w)^m$. The case $q=2$ is the known
Ising endpoint~\cite{BBC}, which, by
Proposition~\ref{q12:prop:maximum}, has value $P_d(2,w)$.

Now fix $1<q<2$ and $w>0$, and put $a=q/w$. Consider $F_{G_n,a}(t)$
on $I_a=[1/a,2/a]$. At the left endpoint,
\[
 F_{G_n,a}(1/a)=\frac d2\log(1+1/a)=P_d(1,1/a)
\]
for every $n$. At the right endpoint the Ising theorem gives
\[
 F_{G_n,a}(2/a)\longrightarrow P_d(2,2/a).
\]
The derivatives are uniformly bounded by \eqref{q12:eq:derivative-bound},
and Lemma~\ref{q12:lem:local-domination} together with
Proposition~\ref{q12:prop:primitive} gives
\[
 \limsup_n F_{G_n,a}'(t)\leq g_a(t)=P_a'(t).
\]
Lemma~\ref{q12:lem:squeeze} now proves
$F_{G_n,a}(t)\to P_a(t)$ at every point of $I_a$, in particular at the
original $t=w$. Exponentiating and using
Proposition~\ref{q12:prop:maximum} proves all the assertions.
\end{proof}

The endpoint argument is important: an upper bound on the derivative
alone would only give a one-sided pressure bound. The known value at
\emph{both} $q=1$ and $q=2$, together with the exact primitive, turns
that one-sided derivative information into an equality throughout the
interval. Neither the unrestricted rank-two approximation nor a
uniqueness assertion for all infinite-volume Gibbs states is used.

\subsection{Order of the phase transition}\label{q12:sec:transition-order}
Fix $1<q<2$. We now vary $w$, crossing $w_c=q/(d-2)$; this differs
from the fixed-$x$ interpolation, which stays on one side of the
critical curve. By Subsection~\ref{q12:sec:proof}, $P_d(q,w)$ is the
limiting pressure of the finite graphs. We call its transition
\emph{of order $j$} when the pressure is $C^{j-1}$ across $w_c$ but
its $j$th derivative has different finite one-sided limits. This
convention concerns pressure derivatives; the percolation order
parameter is continuous at the transition.

Write
\[
 P_{\mathrm{dis}}(q,w)=\log q+\frac d2\log\left(1+\frac wq\right),
 \qquad
 \theta_{q,w}:=\nu_{q,w}^{\wired}(|C_o|=\infty)
              =\frac{h_*^d-1}{h_*^d+q-1}.
\]
For $w\leq w_c$, $P_d=P_{\mathrm{dis}}$ and $\theta_{q,w}=0$.
The following expansions describe the ordered side. All error terms
are for fixed $d,q$ as $\varepsilon:=w-w_c\downarrow0$.

\begin{proposition}[Critical asymptotics]\label{q12:prop:transition-order}
Let $d\geq3$ and $1<q<2$. Then
\begin{equation}\label{q12:eq:critical-linear}
 \begin{aligned}
 h_*-1&=\frac{2(d-2)}{(d-1)(2-q)}\,\varepsilon
            +O(\varepsilon^2),\\
 \theta_{q,w}&=\frac{2d(d-2)}{q(d-1)(2-q)}\,\varepsilon
            +O(\varepsilon^2).
 \end{aligned}
\end{equation}
The excess pressure is
\begin{equation}\label{q12:eq:critical-cubic-pressure}
 P_d(q,w)-P_{\mathrm{dis}}(q,w)
 =\frac{2d(q-1)(d-2)^4}{3q^3(d-1)^2(2-q)^2}\,
      \varepsilon^3+O(\varepsilon^4).
\end{equation}
Thus the pressure transition is third order: $P_d(q,\cdot)$ is
$C^2$ but not $C^3$ at $w_c$.

\end{proposition}
\begin{proof}
The main point is that the first derivative of $W_q$ at $1$ is
positive. The pressure singularity then follows by integrating
an exact expression for the excess edge density.

Recall from Lemma~\ref{q12:lem:branch} that the ordered solution
satisfies $w=W_q(h_*)$, where
\[
 W_q(h)=\frac{h^{d-1}+q-1}{\sum_{j=1}^{d-2}h^j}.
\]
Put $u=h_*-1$. Taylor expansion of this rational function gives
\begin{equation}\label{q12:eq:W-critical-linear}
 W_q(1+u)=\frac q{d-2}
       +\frac{(d-1)(2-q)}{2(d-2)}u+O(u^2).
\end{equation}
The linear coefficient follows from
$\sum_{j=1}^{d-2}j=(d-2)(d-1)/2$ and is positive.
Inverting this expansion gives the asserted formula for $h_*-1$.
More precisely, the analytic implicit function theorem makes $u$
analytic in $\varepsilon$ on the ordered side. Finally,
\[
 \theta_{q,w}=\frac dqu+O(u^2),\qquad
 R_*-1=(d-1)u+O(u^2),
\]
which proves the order-parameter expansion.

For the pressure, \eqref{q12:eq:partial-w} and
\eqref{q12:eq:probabilities} yield the exact identity
\begin{equation}\label{q12:eq:excess-pressure-derivative}
 \begin{aligned}
 \partial_w(P_d-P_{\mathrm{dis}})
 &=\frac d{2w}\left(\pi-\frac w{q+w}\right)\\
 &=\frac{d(q-1)(R_*-1)^2}{2(q+w)D}.
 \end{aligned}
\end{equation}
Indeed,
$(q+w)(R_*^2+q-1)-D=(q-1)(R_*-1)^2$.
At criticality $R_*=1$ and $D=q(q+w_c)$, so
\[
 \partial_w(P_d-P_{\mathrm{dis}})
 =\frac{d(q-1)(d-2)^2}{2q^3}u^2+O(u^3).
\]
Substituting the expansion for $u$ gives
\[
 \partial_w(P_d-P_{\mathrm{dis}})
 =\frac{2d(q-1)(d-2)^4}{q^3(d-1)^2(2-q)^2}\,
       \varepsilon^2+O(\varepsilon^3).
\]
The excess pressure vanishes at $w_c$. Integration from $w_c$ to
$w_c+\varepsilon$ proves \eqref{q12:eq:critical-cubic-pressure}.
The analytic expansion in $\varepsilon$ justifies termwise
differentiation on the ordered side. Consequently the third derivative
has the jump
\[
 \partial_w^3P_d(q,w_c+)-\partial_w^3P_d(q,w_c-)
 =\frac{4d(q-1)(d-2)^4}{q^3(d-1)^2(2-q)^2}>0.
\]
All lower derivatives agree across $w_c$, proving that the pressure
transition is third order.
\end{proof}

\subsection{Local configurations and exponential landscape concentration}
\label{q12:sec:local}

Similar arguments and ideas can be found in the companion paper \cite{BBLocalWeakLimits}.
We next prove the local-structure assertion of
Theorem~\ref{q12:thm:local}.

\subsubsection{Differentiability forces the wired edge density}
For fixed $q\in(1,2]$ and $w>0$, the function $P_d(q,w)$ is differentiable
in $w$, with
\begin{equation}\label{q12:eq:P-w}
 \frac{\partial}{\partial w}P_d(q,w)=\frac{d}{2w}\pi_{q,w}.
\end{equation}
Away from $w_c$ this follows from stationarity and
\eqref{q12:eq:partial-w}. At $w_c$, $h_*\to1$ and the right side is
continuous, while the expressions for $P_d$ agree. The one-sided
derivatives consequently coincide there as well.

Put $Q_n(z)=v(G_n)^{-1}\log Z_{G_n}(q,e^z)$. These are convex functions
of $z$, with
\[
 Q_n'(z)=\frac1{v(G_n)}\E|A_n|.
\]
Theorem~\ref{q12:thm:main} gives pointwise convergence to
$Q(z)=P_d(q,e^z)$, which is differentiable. The elementary secant-slope
bounds for convex functions imply $Q_n'(z)\to Q'(z)$. Hence
\begin{equation}\label{q12:eq:edge-density-limit}
 \frac1{v(G_n)}\E|A_n|\longrightarrow\frac d2\pi_{q,w}.
\end{equation}

Differentiability also gives an exponential deviation bound. Set
$N_n=v(G_n)$ and $a=\frac d2\pi_{q,w}=Q'(z)$, where $z=\log w$.
For each real $t$,
\begin{equation}\label{q12:eq:edge-tilt}
 \frac1{N_n}\log\E\exp\bigl(t(|A_n|-aN_n)\bigr)
 =Q_n(z+t)-Q_n(z)-ta
 \longrightarrow Q(z+t)-Q(z)-ta.
\end{equation}
The last expression is $o(|t|)$ as $t\to0$. Given $\delta>0$, choose
one sufficiently small positive $t$ and one sufficiently small negative
$t$. For each of these choices, the left side of
\eqref{q12:eq:edge-tilt} is at most $\delta|t|/2$ for all sufficiently
large $n$. Exponential Markov bounds for the two signs therefore give
\begin{equation}\label{q12:eq:edge-exponential}
 \Pp\!\left(\left|\frac{|A_n|}{N_n}-a\right|>\delta\right)
 \leq 2e^{-c_\delta N_n}
\end{equation}
for some $c_\delta>0$. This includes $w=w_c$: only the first derivative
of $Q$ is needed. 

\begin{lemma}[Equality in stochastic domination]\label{q12:lem:equal-dom}
Let $\nu,\eta$ be unimodular laws of subgraphs of $\Td$, with
$\nu\preceq\eta$. If
$\E_\nu\deg_A(o)=\E_\eta\deg_A(o)$, then $\nu=\eta$.
\end{lemma}
\begin{proof}
Use a monotone coupling $A\subseteq B$ on a fixed copy of $\Td$
(obtained from finite-dimensional stochastic order and compactness).
We do not assume that the chosen coupling is unimodular;
invariant monotone couplings need not exist for general marked
processes~\cite{Mester2013}.

Mass transport gives, under either marginal law,
\[
 \E\left[\frac1{|S_L(o)|}\sum_{v\in S_L(o)}\deg_A(v)\right]
 =\E\deg_A(o).
\]
For $L\geq1$, use the transport
$\ind_{\{\dist(u,v)=L\}}\deg_A(u)/|S_L(u)|$; $L=0$ is immediate.
Thus the nonnegative sum of degree differences over every sphere has
expectation zero in the coupling. All these differences vanish almost
surely. Taking the countable union of the spheres shows $A=B$ almost
surely, proving the lemma.
\end{proof}

Every subsequential marked local limit $\nu$ is dominated by the wired
law, by Lemma~\ref{q12:lem:local-domination}. Equation
\eqref{q12:eq:edge-density-limit} gives equality of their expected root
degrees. Lemma~\ref{q12:lem:equal-dom} therefore shows that
$\nu=\nu_{q,w}^{\wired}$. This proves the annealed marked local limit
for all the parameters of the theorem, including $w_c$; $w=0$ is trivial.

If $w\leq w_c$, then $R_*=1$ and
$\pi_{q,w}=w/(q+w)$. The free random-cluster law on the tree is exactly
Bernoulli percolation with this edge probability: on a finite tree,
$k(A)=N-|A|$, so its edge weights factor. The free law is dominated by
the wired law and their edge densities agree, hence they coincide.
This proves the subcritical and critical identification.

\subsubsection{Exponential upper bounds from wired domination}
We first prove a one-sided bound for increasing local statistics. It
uses only finite-volume comparison, so it is valid for every $q\geq1$.

\begin{lemma}[Increasing local statistics]\label{q12:lem:increasing-exponential}
Fix $d\geq3$, $q\geq1$, $w>0$ and $G_n\to\Td$ as above, and sample
$A_n\sim\mu_{G_n,q,w}$. Let $F$ be a bounded function of a
finite-radius marked rooted ball, increasing
in its open edge set, and write $m=\nu_{q,w}^{\wired}(F)$. For each
$\eta>0$ there are $c,C>0$ such that, for all sufficiently large $n$,
\begin{equation}\label{q12:eq:increasing-exponential}
 \Pp\!\left(\frac1{N_n}\sum_v F(G_n,A_n,v)>m+\eta\right)
 \leq Ce^{-cN_n}.
\end{equation}
The constants depend only on $d,q,w,F,\eta$.
\end{lemma}
\begin{proof}
Suppose that $F$ is determined by radius $s$, and choose $L>s$ so that
its expectation $m_L$ in the wired radius-$L$ tree ball satisfies
$0\leq m_L-m<\eta/4$. Such a choice is possible by the definition of
the wired limit and stochastic domination. Let $U_n$ consist of vertices whose radius-$L$ balls
are trees. Local convergence gives $|V(G_n)\setminus U_n|=o(N_n)$.
Color $U_n$ with at most $J=J(d,L)$ colors so that distinct vertices
of one color have distance greater than $2L$. This is possible by
greedily coloring the graph that joins vertices at distance at most
$2L$, whose degree is bounded in terms of $d,L$.

Fix one color class $W$. Conditional on all edges outside the disjoint
radius-$L$ balls centered at $W$, the interior random-cluster law is
dominated by the law that identifies \emph{all} boundary vertices of
these balls. Under this upper law the ball configurations are
independent wired tree configurations. Indeed, gluing the wired balls
at their common wired vertex changes the sum of their component
counts by the constant $|W|-1$, so their normalized weights factor.
The actual conditional configurations need not be independent; only
this dominating law is used.

Let $D$ be the oscillation of $F$ over marked radius-$s$ tree balls.
If $D=0$, the statistic is constant on $U_n$, and the assertion follows
from the bounded contribution of its complement. Azuma-Hoeffding implies
\[
 \Pp\!\left(\sum_{v\in W}(F(G_n,A_n,v)-m_L)>u\right)
 \leq \exp\!\left(-\frac{2u^2}{D^2|W|}\right)
 \qquad(u>0)
\]
for nonempty $W$.

For large $n$, the exceptional roots contribute at most $\eta N_n/4$
to the centered sum, and replacing $m$ by $m_L$ on $U_n$ contributes
at most $\eta N_n/4$. Thus the event in
\eqref{q12:eq:increasing-exponential} forces
\[
 \sum_{v\in U_n}(F(G_n,A_n,v)-m_L)>\eta N_n/2.
\]
At least one color class then has centered sum greater than
$\eta N_n/(2J)$. A union bound over the classes, using $|W|\leq N_n$,
gives the explicit bound
$J\exp(-\eta^2N_n/(2J^2D^2))$, as required.
\end{proof}

\subsubsection{From the edge density to the entire local landscape}
The key observation is that any bounded local statistic can be made
increasing by adding a local count of open edges. The spatial average
of this count is controlled by \eqref{q12:eq:edge-exponential}.

\begin{proof}[Proof of Theorem~\ref{q12:thm:local}]
First suppose $w>0$. Fix a function $H$ of a marked radius-$r$ ball
with $0\leq H\leq1$, and put $h=\nu_{q,w}^{\wired}(H)$. Define
\[
 b_r=|B_r(\Td,o)|,\qquad
 M_r(G,A,v)=\frac12\sum_{x\in B_r(G,v)}\deg_A(x).
\]
This is a bounded radius-$(r+1)$ statistic. Both $M_r+H$ and $M_r-H$
are increasing: opening an edge seen by $H$ increases $M_r$ by $1$,
while it changes $H$ by at most $1$; opening any other edge leaves
$H$ unchanged and cannot decrease $M_r$. Invariance of the wired law
gives
\begin{equation}\label{q12:eq:compensated-means}
 \nu_{q,w}^{\wired}(M_r)=b_ra,\qquad
 \nu_{q,w}^{\wired}(M_r\pm H)=b_ra\pm h.
\end{equation}

Write $\overline H_n=N_n^{-1}\sum_v H(G_n,A_n,v)$ and similarly
$\overline M_n=N_n^{-1}\sum_v M_r(G_n,A_n,v)$. Double counting gives
\[
 \sum_v M_r(G_n,A,v)
 =\frac12\sum_x |B_r(G_n,x)|\deg_A(x).
\]
Except for $o(N_n)$ vertices $x$, the unmarked ball is the regular-tree
ball and $|B_r(G_n,x)|=b_r$. Since $\deg_A(x)\leq d$ and
$|B_r(G_n,x)|\leq b_r$, this proves, uniformly in $A$,
\begin{equation}\label{q12:eq:compensation-average}
 \overline M_n=b_r\frac{|A_n|}{N_n}+o(1).
\end{equation}
Consequently, for each $\eta>0$,
\begin{equation}\label{q12:eq:compensation-lower-tail}
 \Pp(\overline M_n<b_ra-\eta/2)\leq Ce^{-cN_n},
\end{equation}
by \eqref{q12:eq:edge-exponential}.

On the complementary event, $\overline H_n>h+\eta$ forces
$\overline M_n+\overline H_n>b_ra+h+\eta/2$, while
$\overline H_n<h-\eta$ forces
$\overline M_n-\overline H_n>b_ra-h+\eta/2$.
Apply Lemma~\ref{q12:lem:increasing-exponential} to $M_r+H$ and
$M_r-H$, and use \eqref{q12:eq:compensated-means}. Together with
\eqref{q12:eq:compensation-lower-tail}, this proves
\begin{equation}\label{q12:eq:local-function-exponential}
 \Pp(|\overline H_n-h|>\eta)\leq Ce^{-cN_n}.
\end{equation}
An affine rescaling gives the same conclusion for any bounded local
$H$.

Finally, apply \eqref{q12:eq:local-function-exponential} to the
indicators of the finitely many types in $\Omega_{d,r}$. If the total
variation distance exceeds $\varepsilon$, at least one type has
frequency differing from its wired probability by more than
$2\varepsilon/|\Omega_{d,r}|$. A finite union bound proves
\eqref{q12:eq:landscape-exponential}, and hence
\eqref{q12:eq:empirical}. At $w=0$ all edges are closed; local
convergence of the deterministic unmarked graphs makes the event in
\eqref{q12:eq:landscape-exponential} empty for all sufficiently large
$n$. This completes the proof, including criticality and both
$q$-endpoints.

At $q=1$ the edge indicators are
independent Bernoulli variables with parameter $w/(1+w)$, since
$Z_G(1,w)=(1+w)^m$. Consequently
$Q(z)=\tfrac d2\log(1+e^z)$ is differentiable, and the exponential
tilting calculation in~\eqref{q12:eq:edge-tilt} gives
\eqref{q12:eq:edge-exponential} with
$a=\tfrac d2w/(1+w)$. The wired law at $q=1$ is the same Bernoulli
law, regardless of boundary identifications. The increasing-statistic
lemma and the compensation argument therefore apply unchanged and
prove the claimed local concentration also at this endpoint.

\end{proof}

\subsection{Uniqueness of the giant}\label{q12:sec:giant}

For $w\leq w_c=q/(d-2)$, the free and wired tree measures coincide and
the root cluster is almost surely finite, so the local landscape rules
out a giant component even without expansion.
For $w>w_c$, the wired tree measure predicts the fraction of vertices
in large clusters, but not whether they belong to the same cluster;
on uniform edge expanders, a sprinkling argument yields a unique giant
of density $\theta_{q,w}$.

We say that a graph is an $\alpha$-expander, if for every $n$ and every $U\subseteq V(G_n)$ with $|U|\leq v(G_n)/2$, at least $\alpha|U|$ edges have exactly one endpoint in $U$.
\begin{theorem}[Component sizes on expanders]\label{q12:thm:giant}
Under the assumptions of Theorem~\ref{q12:thm:local}, fix $1<q<2$ and $w>0$. In addition, assume that for some $\alpha>0$, every $G_n$ is an $\alpha$-expander and denote by $a_n,b_n$ the sizes of the largest and second largest open components of $A_n$. 

Then, for every $\varepsilon>0$ there are $c,C>0$ such that, for all sufficiently large $n$,
\begin{gather*}
 \Pp\!\left(\left|\frac{a_n}{v(G_n)}-\theta_{q,w}\right|>\varepsilon
        \ \text{or}\ b_n\geq\varepsilon v(G_n)\right)\leq Ce^{-cv(G_n)},
 \\ 
 \text{where }\theta_{q,w}=\nu_{q,w}^{\wired}(|C_o|=\infty)=\frac{h_*^d-1}{h_*^d+q-1}.
\end{gather*}
Thus a giant exists precisely when $w>q/(d-2)$. For $w\le q/(d-2)$ the estimate holds without expansion. 
\end{theorem}

\begin{proof}
    Theorem~\ref{q12:thm:local} gives the wired landscape hypothesis of \cite[Proposition~9.7]{BBLocalWeakLimits}.
    The result follows since \eqref{q12:eq:probabilities} identifies the wired percolation probability with $\theta_{q,w}$, which by Lemma~\ref{q12:lem:branch} is positive exactly when $w>q/(d-2)$.   
\end{proof}

\subsection{Random clusters and incorrectly magnetized Ising states -- connection to companion paper}
\label{q12:sec:incorrectly-magnetized-ising}

The Ising interpretation of this section is closely related to our
companion manuscript, \emph{Local weak limits of the random-cluster
model} \cite{BBLocalWeakLimits}, which treats $q>2$. Both papers describe the empirical
distribution of rooted neighborhoods in a single random-cluster
configuration, with exponentially small failure probability for every
fixed radius and tolerance. The common starting point for this Ising
interpretation is the two-spin model in \eqref{eq:rank-two-definition},
with red ($+$) and blue ($-$)
spins, which becomes a ferromagnetic Ising model after rescaling on a
regular graph. The distinction between the parameter ranges concerns
which Ising phase represents the random-cluster law and how that
connection can be used on finite graphs.

For $q>2$, the companion paper proceeds from Ising configurations to
clusters. It first proves concentration of the Ising local landscape,
then retains equal-color edges independently with color-dependent
probabilities and deletes mixed-color edges. The resulting percolated
Ising law is compared with a colored random-cluster law. The joint weights agree on tree components and differ by
a uniformly bounded factor on each cyclic component. Along a locally
tree-like $d$-regular sequence, the number of cyclic components grows
sublinearly, uniformly over the open configurations. The total
discrepancy is therefore subexponential. Exponentially
unlikely events can therefore be transferred between the two laws,
and forgetting the colors gives the random-cluster landscape.

In this argument, the effective Ising field selects the free
random-cluster phase below order--disorder
transition and the wired phase above it. Thus the companion paper obtains its random-cluster
phase description by transferring the corresponding Ising phase
description.

For $1<q<2$, the tree-level correspondence with the red-boundary Ising
state still holds, but in the ordered regime $w>q/(d-2)$ its meaning
changes. The effective field favors blue, while the red-boundary state
associated with the wired random-cluster measure has positive
magnetization. It is an \emph{incorrectly magnetized} Gibbs state:
the boundary sustains magnetization against the field. The ordinary
Ising equilibrium selects the blue global maximum, whereas the wired
random-cluster law follows the red local maximum. Consequently the
unrestricted two-spin maximum cannot identify the random-cluster
pressure in this regime.

The comparison of weights in the companion paper explains why its
proof cannot simply be continued across $q=2$. Its uniform control
on cyclic components uses $q-1>1$. When $0<q-1<1$, a single component
with many redundant edges can already produce an exponential
discrepancy; controlling the number of cyclic components does not
control this effect. A different coloring gives a useful conditioned
interpretation: force every cyclic component red and color the tree
components with probabilities $1/q$ and $(q-1)/q$. This colored
random-cluster law is a subexponential reweighting of the percolated
Ising law conditioned on having no blue cyclic component. This is a
different construction from the companion paper's coloring, and the
conditioning can select configurations that are atypical under the
unconditioned Ising law.

The present proof therefore works directly with random clusters.
Interpolation and the wired comparison establish the pressure, and
edge-density concentration together with stochastic domination yields
the wired local landscape. Theorem~\ref{q12:thm:local} supplies the
same exponential scale of control as the companion paper, including
criticality and without an expansion assumption. Here the critical
free and wired edge laws coincide, so there are no distinct critical
endpoints to separate. The two approaches thus complement each other:
the companion paper transfers the equilibrium Ising landscape to
random clusters for $q>2$, while the direct random-cluster argument
identifies the phase associated with an incorrectly magnetized Ising
tree state for $1<q<2$. Identifying a finite-graph colored-spin
landscape under the conditioning would require a further argument.

\section{The sibling method}\label{sec:siblings}
The combinatorial approximation replaces the random cluster model by a
spin model with fewer states. In this section, we introduce a new method called the sibling method. This method 
reduces the evaluation of the limiting entropy at a point $(q,w)$ to another point $(q',w')$ by an exact
reparametrization of the rank-two model on regular graphs. It is particularly useful if at the point $(q',w')$ we can prove that the limiting entropy comes from the rank-$1$ approximation even if that spin model has signed entries or weights.

\subsection{Introducing siblings} In this section, we introduce the concept of the sibling pairs.

For $q\ne1$ and $w\ne-1$, define
\begin{equation}\label{eq:sibling-invariants}
 K(q,w)=(1+w)\left(1+\frac w{q-1}\right),\qquad
 c_d(q,w,B)=e^{-B}\frac{q-1}{(1+w)^d}.
\end{equation}
Here the letter $c_d$ denotes a scaling invariant, not the component
count $c(G)$.

\begin{definition}\label{def:siblings}
Two triples $(q,w,B)$ and $(q',w',B')$ are \emph{siblings} if
\begin{equation}\label{eq:sibling-equations}
 K(q,w)=K(q',w'),\qquad c_d(q,w,B)=c_d(q',w',B').
\end{equation}
A sibling is nontrivial if the triples differ.
\end{definition}

The concept of sibling pairs is motivated by the following observation.

\begin{theorem}[Exact sibling identity]\label{thm:sibling-identity}
If $G$ is a $d$-regular graph with $N$ vertices and $m$ edges, and the two triples are siblings, then
\begin{equation}\label{eq:sibling-identity}
 \Ztwo_G(q,w,e^B)=
 e^{(B-B')N}\left(\frac{1+w}{1+w'}\right)^m
 \Ztwo_G(q',w',e^{B'}).
\end{equation}
The identity is algebraic; no positivity assumption is needed where
all displayed expressions are defined.
\end{theorem}
\begin{proof}
We will use the scaling identity~\eqref{scaling-identity} with
$\eta_1=1$ and $\eta_2=1+w$, and pull the common factor $1+w$ out of every
edge matrix and $e^B$ out of every vertex weight:
\begin{align*}
\Ztwo_G(q,w,e^B)&=Z_G\left(\left(\begin{array}{cc} 1+w & 1 \\
1 & 1+\frac{w}{q-1} \end{array}\right),\left(\begin{array}{c} e^B \\ q-1 \end{array}\right)\right)\\
&=Z_G\left(\left(\begin{array}{cc} 1+w & 1+w \\
1+w & \left(1+\frac{w}{q-1}\right)(1+w)^2\end{array}\right),\left(\begin{array}{c} e^B \\ \frac{q-1}{(1+w)^d} \end{array}\right)\right)\\
&=(1+w)^{m}Z_G\left(\left(\begin{array}{cc} 1 & 1 \\
1 & \left(1+\frac{w}{q-1}\right)(1+w)\end{array}\right),\left(\begin{array}{c} e^B \\ \frac{q-1}{(1+w)^d} \end{array}\right)\right) \\
&=e^{BN}(1+w)^{m}Z_G\left(\left(\begin{array}{cc} 1 & 1 \\
1 & \left(1+\frac{w}{q-1}\right)(1+w)\end{array}\right),\left(\begin{array}{c} 1 \\ e^{-B}\frac{q-1}{(1+w)^d} \end{array}\right)\right).\\
&=e^{BN}(1+w)^m
 Z_G\left(\begin{pmatrix}1&1\\1&K(q,w)\end{pmatrix},
              \left(\begin{array}{c} 1 \\ c_d(q,w,B)\end{array}\right)\right).
\end{align*}
The normalized model on the right is the same for siblings. Taking the
ratio of the two prefactors proves the assertion.
\end{proof}

If, on a locally tree-like sequence, both parameter triples are in
regions where $Z_G\sim\Ztwo_G$, define
$p_G(q,w,e^B)=N^{-1}\ln Z_G(q,w,e^B)$. Then
\begin{equation}\label{eq:sibling-pressure-transfer}
 p_G(q,w,e^B)-p_G(q',w',e^{B'})
 \longrightarrow B-B'+\frac d2\ln\frac{1+w}{1+w'}.
\end{equation}
In particular, if $B=B'=0$ and the sibling has the rank-one limit,
\begin{equation}\label{eq:sibling-rank-one-transfer}
 \lim_{n\to\infty}Z_{G_n}(q,w)^{1/v(G_n)}
 =\left(\frac{1+w}{1+w'}\right)^{d/2}
       q'\left(1+\frac{w'}{q'}\right)^{d/2}.
\end{equation}
The approximation hypotheses at both parameter points are essential in
this implication.

\subsection{An anchor region obtained from percolation}\label{subsec:anchor}
Next, we give a short proof of Theorem~\ref{thm:tree-main} in a certain subregime of $0<q<1$. The point is that we can then reduce other points $(q,w)$ with $0<q<1$ to this regime.

\begin{theorem}\label{thm:anchor}
Let $d\geq3$ and let $G_n$ be $d$-regular with $G_n\to\Td$.
If $x\geq d-1$ and $1\leq y\leq x/(x-1)$, then
\begin{equation}\label{eq:anchor-tutte}
 \lim_{n\to\infty}T_{G_n}(x,y)^{1/v(G_n)}
 =x\left(1+\frac1{x-1}\right)^{d/2-1}.
\end{equation}
Consequently, for $0<q\leq1$ and $0\leq w\leq q/(d-2)$,
\begin{equation}\label{eq:anchor-rc}
 \lim_{n\to\infty}Z_{G_n}(q,w)^{1/v(G_n)}=q\left(1+\frac{w}{q}\right)^{d/2}.
\end{equation}
\end{theorem}
\begin{proof}
First take $y=1$ and put $p=1/x\leq1/(d-1)$. In independent bond
percolation on $\Td$ at parameter $p$, let $p_R$ be the probability that
the root is connected to level $R$. Then $p_R\to0$, including the
critical value $p=1/(d-1)$. This follows, for example, by iterating the
branching recursion $u\mapsto1-(1-pu)^{d-1}$: its only fixed point in
$(0,1]$ is absent at or below criticality.

For a fixed $R$, let $B_n$ be the vertices whose radius-$R$ ball is not
the corresponding ball of $\Td$. Local convergence gives
$|B_n|=o(v(G_n))$. Require every edge incident with $B_n$ to be closed.
For every other vertex $v$, also require that $v$ have no open connection
to graph-distance $R$. Each latter event has probability $1-p_R$.
All these events are decreasing, so Harris's inequality for independent
percolation~\cite{Harris} gives
\begin{equation}\label{eq:forest-percolation-bound}
 \Pp_p(A\text{ is a forest})
 \geq (1-p)^{d|B_n|}(1-p_R)^{v(G_n)-|B_n|}.
\end{equation}
Indeed, any surviving cycle would avoid $B_n$. A vertex on that cycle
has an acyclic radius-$R$ ball, so the cycle cannot be contained in that
ball and yields an open connection to distance $R$, a contradiction.
The reverse bound $\Pp_p(A\text{ is a forest})\leq1$ is immediate.

By the forest expansion of the Tutte polynomial,
\begin{equation}\label{eq:percolation-tutte}
 \Pp_p(A\text{ is a forest})
 =\left(\frac{x-1}{x}\right)^m
   (x-1)^{k(G)-N}T_G(x,1).
\end{equation}
Take normalized logarithms, use $m/N=d/2$ and $c/N\to0$, and let first
$n\to\infty$ and then $R\to\infty$. This proves
\eqref{eq:anchor-tutte} at $y=1$.

For $1\leq y\leq x/(x-1)$, positivity of Tutte coefficients yields
\[
 T_G(x,1)\leq T_G(x,y)\leq T_G\left(x,\frac{x}{x-1}\right).
\]
The last evaluation is exact on the $q=1$ curve:
\begin{equation}\label{eq:q-one-tutte}
 T_G\left(x,\frac{x}{x-1}\right)
 =(x-1)^{N-k(G)}\left(\frac{x}{x-1}\right)^m.
\end{equation}
It has the same normalized limit, proving the squeeze. Finally, take
$x=1+q/w$ and $y=1+w$ in~\eqref{eq:rc-tutte}; the hypotheses are satisfied
when $q\leq1$ and $w\leq q/(d-2)$. The case $w=0$ is direct.
\end{proof}

\begin{remark} \label{q=2, subcritical} One can give a very similar short proof for the fact that $\Phi_{d,2,w}=2\left(1+\frac{w}{2}\right)^{d/2}$ if $\eta:=\frac{w}{2+w}<\frac{1}{d-1}$, equivalently, $w<\frac{2}{d-2}$. Indeed,
\begin{align*}
Z_G(2,w)&=Z_G\left( \left(\begin{array}{cc} 1+w & 1 \\ 1 & 1+w\end{array} \right)\right)\\
&=\left(1+\frac{w}{2}\right)^{e(G)}Z_G\left( \left(\begin{array}{cc} 1+\frac{w}{2+w} & 1-\frac{w}{2+w} \\ 1-\frac{w}{2+w} & 1+\frac{w}{2+w}\end{array} \right)\right)\\
&=\left(1+\frac{w}{2}\right)^{e(G)}Z_G\left( \left(\begin{array}{cc} 1+\eta & 1-\eta \\ 1-\eta & 1+\eta\end{array} \right)\right)\\
&=\left(1+\frac{w}{2}\right)^{e(G)}Z_G\left( \left(\begin{array}{cc} 1 & 1 \\ 1 & 1\end{array} \right)+\left(\begin{array}{cc} \eta & -\eta \\ -\eta & \eta\end{array} \right)\right)\\
&=\left(1+\frac{w}{2}\right)^{e(G)}\sum_{A\subseteq E(G)}Z_{G(V(G),A)}\left(\left(\begin{array}{cc} \eta & -\eta \\ -\eta & \eta\end{array} \right)\right)\\
&=2^{v(G)}\left(1+\frac{w}{2}\right)^{e(G)}\sum_{A\ \mathrm{even}}\eta^{|A|},
\end{align*}
where $A\subseteq E(G)$ is an even set if $d_{A}(v)$ is even for each vertex $v$. Since the empty set is even we immediately get that $Z_G(2,w)^{1/v(G)}\geq 2\left(1+\frac{w}{2}\right)^{d/2}$. Let $F_G(\eta)=\sum_{C\ \mathrm{cycle}}\eta^{|C|}$.
Since every even set can be decomposed to a union of cycles we have  
$$\sum_{A\ \mathrm{even}}\eta^{|A|}\leq  \sum_{k=0}^{\infty}\frac{1}{k!}
F_G(\eta)^k=\exp\left(F_G(\eta)\right).$$ 
Indeed, if $A$ is a union of $r$ cycles, then $\eta^{|A|}$ appears in the sum $\frac{1}{r!}F_G(\eta)^r$.
Observe that
$$F_G(\eta)=\sum_{k=3}^{\infty}c_k(G)\eta^k\leq L(G,g)+\sum_{k=g}^{\infty}\frac{1}{2k}v(G)d(d-1)^{k-1}\eta^k.$$
Hence we have
$$\sum_{A\ \mathrm{even}}\eta^{|A|}\leq \exp\left(F_G(\eta)\right)\leq \exp\left(L(G,g)+v(G)\frac{d((d-1)\eta)^g}{(d-1)(1-(d-1)\eta)}\right).$$
Hence, we get that if $G_n\to \mathbb{T}_d$, then
$$\limsup_{n\to \infty} Z_{G_n}(2,w)^{1/v(G_n)}\leq 2\left(1+\frac{w}{2}\right)^{d/2}.$$
Together with the lower bound we get that $\Phi_{d,2,w}=2\left(1+\frac{w}{2}\right)^{d/2}.$
\end{remark}

\begin{corollary}[The larger elementary region]\label{cor:anchor-q-two}
For $x>d-1$ and $1\leq y\leq1+2/(x-1)$, the limit in
\eqref{eq:anchor-tutte} still holds. Equivalently, for $0<q\leq2$ and
$0\leq w< q/(d-2)$, the limit in~\eqref{eq:anchor-rc} holds.
\end{corollary}
\begin{proof}
At $q=2$ the maximization in Theorem~\ref{thm:BBC} or equivalently Remark~\ref{q=2, subcritical}, gives the rank-one
value when $w\leq 2/(d-2)$; this is the continuous-transition threshold
in~\cite{BBC}. Apply this at $w=2/(x-1)$ to identify the limit of
$T_G(x,1+2/(x-1))$. It is the same value as at $y=1$ in
Theorem~\ref{thm:anchor}. Coefficientwise monotonicity in $y$ gives the
result for the whole intervening interval.
\end{proof}

This is an independent proof on the rank-one side $w\leq q/(d-2)$ in case of $1<q<2$. The general $1<q<2$ formula is proved by the fixed-$x$ interpolation in
Section~\ref{sec:middle-q}, not by this elementary squeeze.

\subsection{Siblings of points with $w>q/(d-2)$ and $d\geq 3$.}

In this part, we aim to understand the siblings of points $(q,w)$ with $w>q/(d-2)$. With the $(x,y)$ parametrization this is equivalent with $x<d-1$ as $q=(x-1)(y-1)$ and $w=y-1$. The reason why it is enough to consider these points is that for $x\geq d-1$ we either have $q\geq 2$ or the point lies in the anchor region.

\subsubsection{Siblings below one}\label{subsec:siblings-small-q}

In this section, $0<q<1$, $w>0$ and $B=0$. We prove the following statement concerning sibling pairs in this region.

\begin{proposition}\label{prop:small-q-sibling}
If $0<q<1$ and $w>q/(d-2)$, there is a unique nontrivial sibling
$(q',w',0)$ with
\[
 0<q'<1,\qquad 0<w'<q'/(d-2).
\]
It satisfies $w'<w$ and $q'>q$. If also $w\leq 1-q$, then
$w'\leq1-q'$.
\end{proposition}

\begin{proof}
Fix
\[
 c_0=\frac{q-1}{(1+w)^d}\in(-1,0)
\]
On this level set we can express the connection between $q$ and $w$ --with introducing the variable $s$ instead of $w$ to avoid confusion-- as
\[q(s)=1+c_0(1+s)^d\]
Along this level set, the invariant $K(q,w)$ is
\begin{equation}\label{eq:sibling-level-function}
 f_{c_0}(s)=K(q(s),s)=(1+s)\left(1+\frac{s}{q(s)-1}\right)=(1+s)\left(1+\frac{s}{c_0(1+s)^d}\right),
\end{equation}
with derivative
\begin{equation}\label{eq:sibling-level-derivative}
 f_{c_0}'(s)=\frac{q(s)-(d-2)s}{c_0(1+s)^d}.
\end{equation}
Let
$s_*=(-1/c_0)^{1/(d-1)}-1$. Then $1+c_0(1+s_*)^{d-1}=0$, and so 
$$0=(1+s_*)(1+c_0(1+s_*)^{d-1})=q(s_*)+s_*.$$
Furthermore,
$f_{c_0}(0)=1$ and 
$$f_{c_0}(s_*)=(1+s_*)\left(1+\frac{s_*}{q(s_*)-1}\right)=(1+s_*)\left(1+\frac{s_*}{-s_*-1}\right)=1.$$
Notice that $q(0)=1+c_0>0$.
The numerator of~\eqref{eq:sibling-level-derivative} is strictly
decreasing since 
$$q'(s)-(d-2)=dc_0(1+s)^{d-1}-(d-2)<0$$
as $c_0<0$. Thus the numerator of the function $f'_{c_0}(s)$ is positive at zero and negative at $s_*$ as $q(s_*)-(d-2)s_*=-(d-1)s_*$. Hence, there is a unique $s_0\in(0,s_*)$ such that $q(s_0)=(d-2)s_0$; the function $f_{c_0}$ decreases before $s_0$ and increases after $s_0$.

Since $w>\frac{q}{d-2}$, point $(q,w)$ is on the increasing branch $w>s_0$ as both the numerator and denominator are negative $(c_0<0)$. Since
\[
 f_{c_0}(w)=K(q,w)=1+\frac{w(q+w)}{q-1}<1,
\]
we have $s_0<w<s_*$. This means that
there is exactly one $w'\in(0,s_0)$ with
$f_{c_0}(w')=f_{c_0}(w)$. Put $q'=q(w')$. As $q(s)$ is decreasing,
$q'>q>0$, and $q'<1$. The sign of the numerator in
\eqref{eq:sibling-level-derivative} gives $w'<q'/(d-2)$.
These equations are exactly the sibling equations.
If $w\leq 1-q$, then $K(q,w)\geq 0$. The same is true at the sibling,
which for $q'<1,w'>0$ is equivalent to $w'\leq 1-q'$.
\end{proof}

For a subcritical point $w\leq q/(d-2)$ the anchor theorem already
applies, so a nontrivial sibling is unnecessary. The proposition is the
branch of the sibling construction needed below; it does not claim that
every algebraic sibling at every other parameter point has $q'>0$.

\begin{figure}
    \centering
    \includegraphics[width=1\linewidth]{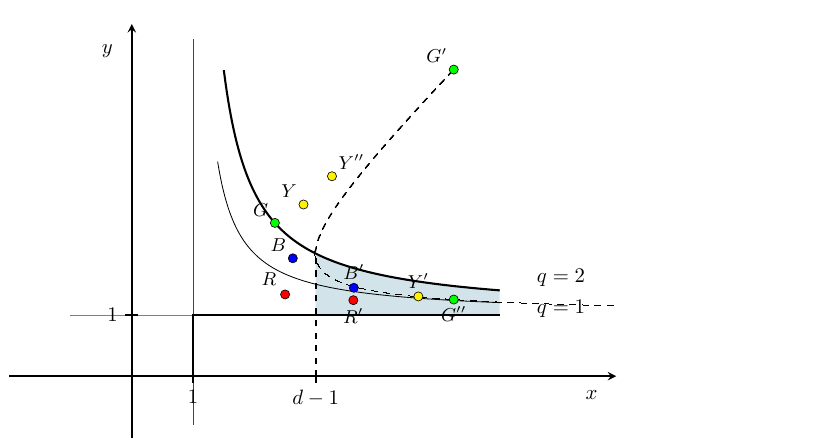}
    \caption{Points with the same colors are siblings. The point $G$ is on the curve $q=2$ and its siblings $G'$ and $G''$ are on the transition curve and its continuation for $1<q<2$, with the same $x$-coordinates.}
    \label{fig:placeholder}
\end{figure}

\subsubsection{Siblings for percolation ($q=1$)}
The rank-two parameters are singular at $q=1$. Nevertheless, the limit
of the sibling equations as $q\to1$ has a simple meaning. Multiplying
the equality of first invariants by the common value
$(q-1)/(1+w)^d$ and passing to zero gives
\begin{equation}\label{eq:percolation-sibling-w}
 \frac{w}{(1+w)^{d-1}}=\frac{w'}{(1+w')^{d-1}}.
\end{equation}
The left-hand function increases up to $w=1/(d-2)$ and decreases after
that point. Thus every $w>1/(d-2)$ has a unique smaller partner below
$1/(d-2)$. In percolation coordinates $p=w/(1+w)$, the equation is
\begin{equation}\label{eq:percolation-sibling-p}
 p(1-p)^{d-2}=p'(1-p')^{d-2},\qquad
 p>1/(d-1)>p'.
\end{equation}
If $u$ is the probability that one branch does not lead to infinity,
then $u=1-p+pu^{d-1}$. Conditional on finiteness of the root cluster, an
edge is open with probability $p'=pu^{d-2}$, and
$1-p'=(1-p)/u$. These equations imply
\eqref{eq:percolation-sibling-p}; recursively, the conditioned cluster
has the subcritical percolation description with parameter $p'$.

\subsubsection{Siblings for points $(q,w)$ with $1<q<2$.} 

\begin{proposition}\label{prop:middle-q-sibling}
If $1<q<2$ and $w>q/(d-2)$, then there is a $(q',w')$ sibling of $(q,w)$ with $1<q'<2$ and $w'<q'/(d-2)$.   
\end{proposition}

We omit the details of the proof of this proposition at this point as it is almost the same as of Proposition~\ref{prop:small-q-sibling} and will be proved as part of Proposition~\ref{ds:prop:arc}. Note that since rank-$2$ approximation is not a valid approximation for points $(q,w)$ with $1<q<2$ and $w>q/(d-2)$, it is not even clear at this point why Proposition~\ref{prop:middle-q-sibling} would be of any use for us. We get back to this question in Section~\ref{sec:sibling-curve}.

\subsubsection{Siblings for the Ising model ($q=2$)}
For $q>2$, the transition curve in~\cite{BBC} is
\begin{equation}\label{eq:critical-curve}
 w_c(d,q)=\frac{q-2}{(q-1)^{1-2/d}-1}-1.
\end{equation}
At $q=2$ the continuous value is $2/(d-2)$. The value $d/(d-2)$ is the
corresponding value of $1+w_c$, not of $w_c$; this distinction is important
in the sibling calculation.

\begin{proposition}\label{prop:ising-siblings}
If $q=2$ and $w>2/(d-2)$, then, besides the original point, there are two
zero-field siblings $(q_-,w_-)$ and $(q_+,w_+)$ with
\[
 1<q_-<2<q_+,\qquad (q_--1)(q_+-1)=1.
\]
Writing $s=q'-1\ne1$, they are parametrized by
\begin{align}
 w'&=\frac{s-s^{1-2/d}}{s^{1-2/d}-1},\label{eq:ising-sibling-wprime}\\
 1+w&=\frac{(s-1)s^{-1/d}}{s^{1-2/d}-1}.\label{eq:ising-sibling-original}
\end{align}
The sibling with $q_+>2$ lies on the transition curve
\eqref{eq:critical-curve}. The same formula on $1<q_-<2$ is an algebraic
continuation, not an assertion of a random-cluster transition there.
\end{proposition}
\begin{proof}
The second sibling equation gives $1+w=(1+w')s^{-1/d}$.
Combining it with the first yields~\eqref{eq:ising-sibling-wprime} and
\eqref{eq:ising-sibling-original}. To count their solutions, put
$s=e^{2dt}$. Then the latter equation becomes
\begin{equation}\label{eq:ising-hyperbolic}
 1+w=\frac{\sinh(dt)}{\sinh((d-2)t)}.
\end{equation}
The ratio is even, has continuous value $d/(d-2)$ at zero, is strictly
increasing for $t>0$, and tends to infinity. Its monotonicity follows
from the strict increase of $z\coth z$ for $z>0$.
There are therefore exactly two nonzero solutions $t$ and $-t$ when
$w>2/(d-2)$. They give $s_+s_-=1$ and positive $w_\pm$.
For $s>1$,~\eqref{eq:ising-sibling-wprime} is exactly
\eqref{eq:critical-curve} with $q'=1+s$.
\end{proof}
Direct substitution also gives the useful relations
\begin{equation}\label{eq:ising-sibling-relations}
 \frac{q_-}{w_-}=\frac{q_+}{w_+},\qquad
 \frac{w_-}{(1+w_-)^{d/2}}=\frac{w_+}{(1+w_+)^{d/2}}.
\end{equation}
The first says that the two nontrivial siblings have the same
$x$-coordinate on the Tutte plane. This algebraic relation does not remove
the need to justify an approximation on the $1<q<2$ side.

\subsection{The stationary equation and the sibling evaluation}\label{subsec:stationary}
In this section, we show that the predictions
$\max_{\rho\geq 1}f_{d,q,w}(\rho)$ for $q>1$ and $\min_{\rho\geq 1}f_{d,q,w}(\rho)$ for $0<q<1$ are consistent with the sibling method. 
Since in Section~\ref{ssect: prediction} we analyzed these predictions thoroughly, all we need to do is to match the sibling equations with the formulas in the aforementioned section. 

We know that if for $0<q<2$ and $w\leq \frac{q}{d-2}$ we have $\max_{\rho\geq 1}f_{d,q,w}(\rho)=f_{d,q,w}(1)=q\left(1+\frac{w}{q}\right)^{d/2}$ for $q>1$ and $\min_{\rho\geq 1}f_{d,q,w}(\rho)=f_{d,q,w}(1)=q\left(1+\frac{w}{q}\right)^{d/2}$ for $0<q<1$ correctly predicts the limiting entropy, so we only have to consider the case $w>\frac{q}{d-2}$.
This is also true for $q=1$ as $f_{d,1,w}=(1+w)^{d/2}$.

In the rest of this section, let $0<q<2$, $q\neq 1$ and $w>\frac{q}{d-2}$. Then it has a sibling $(q',w')$ with $w'<\frac{q'}{d-2}$ with $0<w'<w$, see Proposition~\ref{ds:prop:arc}. This means that
$$R=\left(\frac{1+w}{1+w'}\right)^{d-1}>1.$$
The sibling equation $c_d(q,w,0)=c_d(q',w',0)$, that is, $\frac{q-1}{(1+w)^d}=\frac{q'-1}{(1+w')^d}$ implies that
\begin{equation}\label{eq:siblings-from-R}
 q'-1=(q-1)R^{-d/(d-1)}.
\end{equation}
while the definition of $R$ gives
$$w'=(1+w)R^{-1/(d-1)}-1$$
Substitution into $K(q,w)=K(q',w')$ shows that
$$(1+w)\left(1+\frac{w}{q-1}\right)=(1+w')\left(1+\frac{w'}{q'-1}\right)=(1+w)R^{-1/(d-1)}\left(1+\frac{(1+w)R^{-1/(d-1)}-1}{(q-1)R^{-d/(d-1)}}\right).$$
After multiplying both sides by $R^{1/(d-1)}(1+w)^{-1}(q-1)$, we get that
$$(w+q-1)R^{1/(d-1)}=q-1+(1+w)R-R^{d/(d-1)}$$
which is equivalent to
$$R^{1/(d-1)}=\frac{(1+w)R+q-1}{R+w+q-1}.$$
In Subsection~\ref{ssect: prediction} we have seen that this equation has a unique solution $R>1$, where $f_{d,q,w}(\rho)$ is maximized for $q>1$ and minimized for $0<q<1$, so we recovered this unique solution.

Next, we show that
\begin{equation} \label{sibling-prediction}
\left(\frac{1+w}{1+w'}\right)^{d/2}q'\left(1+\frac{w'}{q'}\right)^{d/2}=f_{d,q,w}(R).
\end{equation}
We have
\begin{align*}
\left(\frac{1+w}{1+w'}\right)^{d/2}q'\left(1+\frac{w'}{q'}\right)^{d/2}&=R^{d/(2(d-1))}(1+(q-1)R^{-d/(d-1)})\left(1+\frac{(1+w)R^{-1/(d-1)}-1}{1+(q-1)R^{-d/(d-1)}}\right)^{d/2}\\
&=R^{d/(2(d-1))}(1+(q-1)R^{-d/(d-1)})\left(\frac{(1+w)R+q-1}{R^{d/(d-1)}+q-1}\right)^{d/2}.
\end{align*}
Now let us introduce the notation
$$A=(1+w)R+q-1\quad B=(R^2+q-1)(1+w)+2R(q-1)+(q-1)(q-2)$$
$$C=R^{1/(d-1)}, \quad D=R^{d/(d-1)}+q-1.$$
Then the first equation of Subsection~\ref{ssect: prediction} gives that $\frac{A}{B}=\frac{C}{D}$, and $f_{d,q,w}(R)=\frac{B^{d/2}}{D^{d-1}}$, while the above computation shows that
$$\left(\frac{1+w}{1+w'}\right)^{d/2}q'\left(1+\frac{w'}{q'}\right)^{d/2}=C^{d/2}\frac{D}{C^d}\left(\frac{A}{D}\right)^{d/2}.$$
Since
$$f_{d,q,w}(R)=\frac{B^{d/2}}{D^{d-1}}=\frac{B^{d/2}}{D^{d-1}}\left(\frac{AD}{BC}\right)^{d/2}=C^{d/2}\frac{D}{C^d}\left(\frac{A}{D}\right)^{d/2}$$
we get Equation~\ref{sibling-prediction}.

\begin{proof}[Alternative proof of Theorem~\ref{thm:tree-main} when $w\leq1-q$]
In the subcritical range $w\leq q/(d-2)$, use Theorem~\ref{thm:anchor} and the fact that
the minimum of $f_{d,q,w}(\rho)$ is at $1$. Otherwise choose the sibling from
Proposition~\ref{prop:small-q-sibling}. Both points satisfy
$w\leq 1-q$ in their respective coordinates, and hence lie in the
small-$q$ rank-two approximation region of
Theorem~\ref{thm:rank-two-bounds}. At the sibling the anchor theorem gives
the rank-one limit. Apply~\eqref{eq:sibling-rank-one-transfer}.
Using~\eqref{eq:siblings-from-R} and the stationary equation, its right
side simplifies to
\[
 \left(\frac{1+w}{1+w'}\right)^{d/2}q'\left(1+\frac{w'}{q'}\right)^{d/2}
 =f_{d,q,w}(R).
\]
By Subsection~\ref{ssect: prediction}, this is the unique minimum.
\end{proof}

The restriction in this proof is not the existence of a sibling for a
supercritical $0<q<1$ point. It is the simultaneous validity of the
rank-two approximation at the original point and its sibling. The
tree specialization of the negative-activity argument in
Section~\ref{sec:small-q} bypasses this restriction for both convergence
and explicit identification, without extending the rank-two comparison. On the other hand, this proof motivates the idea of sibling curve in Section~\ref{sec:sibling-curve}.

\subsection{The forest-line involution}\label{subsec:forest-siblings}
We finish by recovering the nontrivial branch of the forest limit from
the sibling method. Its algebraic involution on the forest line is
\begin{equation}\label{eq:forest-involution}
 (x,1)\longleftrightarrow\left(\frac{(d-1)^2}{x},1\right).
\end{equation}
We use it only with $1<x<d-1$, so that both coordinates on the right and
left are greater than one and the small positive-$q$ construction applies.

Take $w_\varepsilon=\varepsilon$ and
$q_\varepsilon=(x-1)\varepsilon$. For small $\varepsilon>0$ these
parameters are in the sibling approximation region and are
supercritical. Let $(q'_\varepsilon,w'_\varepsilon)$ denote the subcritical sibling.
Then $0<w'_\varepsilon<w_\varepsilon$ and both coordinates tend to zero.
The invariant equations imply
\begin{align}
 q'_\varepsilon+d w'_\varepsilon
   &=q_\varepsilon+d w_\varepsilon+O(w_\varepsilon^2),
   \label{eq:forest-sibling-linear}\\
 w'_\varepsilon(q'_\varepsilon+w'_\varepsilon)
   &=w_\varepsilon(q_\varepsilon+w_\varepsilon)+O(w_\varepsilon^3).
   \label{eq:forest-sibling-quadratic}
\end{align}
For the second identity use
$K(q,w)-1=w(q+w)/(q-1)$. For the first, expand
$(q'-1)/(1+w')^d=(q-1)/(1+w)^d$ to first order.

Along any convergent subsequence of the bounded ratios, write
$\alpha=\lim w'_\varepsilon/w_\varepsilon$ and
$\beta=\lim q'_\varepsilon/w_\varepsilon$. Equations
\eqref{eq:forest-sibling-linear}--\eqref{eq:forest-sibling-quadratic} give
\[
 \beta+d\alpha=d+x-1,\qquad \alpha(\beta+\alpha)=x.
\]
Thus $\alpha$ is either $1$ or $x/(d-1)$. The subcritical condition
$q'_\varepsilon/w'_\varepsilon>d-2$ rules out $\alpha=1$, since it
would give $\beta/\alpha=x-1<d-2$. Therefore
\begin{equation}\label{eq:forest-sibling-limits}
 \frac{w'_\varepsilon}{w_\varepsilon}\longrightarrow\frac{x}{d-1},
 \qquad 1+\frac{q'_\varepsilon}{w'_\varepsilon}
       \longrightarrow x':=\frac{(d-1)^2}{x}.
\end{equation}

The exchange of the graph limit with the limit to the forest line has a
uniform justification. For every graph and $\varepsilon\geq0$,
\begin{equation}\label{eq:tutte-uniform-y}
 0\leq\tau_G(x,1+\varepsilon)-\tau_G(x,1)
 \leq\frac{m-N+c}{N}\ln(1+\varepsilon).
\end{equation}
It follows simply from positivity and the degree in the second Tutte
variable. Apply the sibling identity at each fixed $\varepsilon>0$,
use the rank-two comparison at both points, and evaluate the subcritical
sibling by the anchor theorem. Since $c(G_n)/v(G_n)\to0$, this gives
\begin{align}
 \lim_{n\to\infty}T_{G_n}(x,1)^{1/v(G_n)}
 &=\lim_{\varepsilon\downarrow0}\frac1{w_\varepsilon}
   \left(\frac{1+w_\varepsilon}{1+w'_\varepsilon}\right)^{d/2}
   q'_\varepsilon(1+w'_\varepsilon/q'_\varepsilon)^{d/2}
   \label{eq:forest-sibling-evaluation}\\
 &=\frac{x}{d-1}\,x'\left(1+\frac1{x'-1}\right)^{d/2-1}\notag\\
 &=(d-1)\left(\frac{(d-1)^2}{(d-1)^2-x}\right)^{d/2-1}.\notag
\end{align}
This is the first branch of~\eqref{eq:td-formula} at $y=1$.
The point $x=d-1$ is included by the anchor theorem. The point $x=1$
follows by approaching from above and using
$0\leq\tau_G(1+\delta,1)-\tau_G(1,1)\leq\ln(1+\delta)$.
The extension
from the forest line to $0\leq y\leq1$ is the result of~\cite{BC}
quoted in Theorem~\ref{thm:BC}.

\section{Sibling curve} \label{sec:sibling-curve}
In this section, we extend the previous sibling method and directly investigate the change of $Z_G(q,w,e^B)$ along curves on which the invariants $K(q,w)$ and $c_d(q,w,B)$ from Section~\ref{sec:siblings} are constant.
For every $d$-regular graph, the normalized rank-two partition function is exactly constant along these curves wherever it is defined, by Theorem~\ref{thm:sibling-identity}.
The previous method used a valid rank-two approximation at the parameter points being compared to transfer this identity to the limiting random-cluster free energy.
Here we instead study the random-cluster model directly for $q\ne1$, without using a rank-two approximation, expressing the derivative of its normalized free energy in terms of component cycle ranks and redundant edges.

Following the notation of Section~\ref{sec:siblings} let us define 
a \emph{sibling curve}, that is a differentiable curve on which $K$ and $c$ are constant. Our goal is to understand how does the free-energy changes along this curve. To be precise, we will investigate
\begin{equation}\label{ds:eq:normalization}
     L_G(q,w,B)=\frac1{v(G)}\log\frac{Z_G(q,w,e^B)}{e^{Bv(G)}(1+w)^{dv(G)/2}}
\end{equation}

For $q>0$, $w>0$ and $B\geq0$, we write $\mathbb E_{q,w,B}$ for expectation under the probability measure
\[
    \mathbb P_{q,w,B}(A)=\frac{w^{|A|}}{Z_G(q,w,e^B)}
    \prod_{C\in\mathcal K(A)}(e^{B|C|}+q-1),
    \qquad A\subseteq E(G).
\]

First we observe that $w$ can be used as its parameter for sibling curves.
\begin{proposition}\label{ds:prop:parametrization}
    Through every triple $(q,w,B)$ with $q>0$, $q\ne1$ and $w>0$, the sibling equations define a unique local curve parametrized by $w$. For fixed $K,c$, it is given by
    \begin{equation}\label{ds:eq:curve-parametrization}
         q(w)=1+\frac{w(1+w)}{K-1-w},\qquad
         B(w)=\ln\frac{|q(w)-1|}{|c|(1+w)^d}.
    \end{equation}
    Along this curve,
    \begin{equation}\label{ds:eq:w-derivatives}
         \frac{dq}{dw}=\frac{(q-1)(q+2w)}{w(1+w)},\qquad
         \frac{dB}{dw}=\frac{q-(d-2)w}{w(1+w)}.
    \end{equation}
\end{proposition}
\begin{proof}
 Solving the first equation in~\eqref{eq:sibling-invariants} for $q-1$ gives the first formula in~\eqref{ds:eq:curve-parametrization}. Its denominator is nonzero at the given point. The equation for $c$ then determines $B$ locally. Differentiating $K=1+w(q+w)/(q-1)$ gives the first identity in~\eqref{ds:eq:w-derivatives}. The second follows by differentiating $\ln|c|=\ln|q-1|-B-d\ln(1+w)$.
\end{proof}
\begin{remark}
 Thus $q$ increases with $w$ when $q>1$ and decreases when $q<1$. For $d\geq3$, the field increases when $w<q/(d-2)$ and decreases when $w>q/(d-2)$.
\end{remark}

For $C\in\mathcal K(A)$, write $e_A(C)=|A\cap E(G[C])|$, and define
\begin{equation}\label{ds:eq:ell-J}
 \ell(C)=e_A(C)-|C|+1,\qquad
 J(C,A)=\#\{uv\in E(G[C]):
              u\leftrightarrow v\text{ in }A\setminus\{uv\}\}.
\end{equation}
The first quantity is the cycle rank. The second counts the redundant edges: every edge of $E(G[C])\setminus A$, and every edge of $A\cap E(G[C])$ that is not a bridge. Both quantities vanish when $G[C]$ is a tree.

\begin{theorem}\label{ds:thm:derivative}
    Let $(q(w),w,B(w))$ be a sibling curve with $q(w)>0$, $q(w)\neq 1$, $w>0$ and $B(w)\geq0$. Then for  any $d$-regular graph $G$ we have
    \begin{equation}\label{ds:eq:derivative}
     \frac{d}{dw}L_G(q(w),w,B(w))
         =\frac{q-1}{v(G)w(1+w)}\mathbb E_{q,w,B}\left[
             \sum_{C\in\mathcal K(A)}
            \frac{(q+2w)\ell(C)+\dfrac{w(2-q)}{1+w}J(C,A)}
                 {e^{B|C|}+q-1}\right].
    \end{equation}
    Here $q=q(w)$ and $B=B(w)$ on the right-hand side.
\end{theorem}
\begin{proof}
    First suppose $q>1$. Given $A$, independently declare each component $C\in\mathcal K(A)$ unmarked with probability
    $\tfrac{q-1}{e^{B|C|}+q-1}$.
    Let $\mathcal U$ be the collection of unmarked components and $U$ their union. This defines a joint distribution on $(A,\mathcal U)$ with probability
    \[
        \frac{w^{|A|}}{Z_G(q,w,e^B)}
        (q-1)^{|\mathcal U|}
        e^{B\sum_{C\in\mathcal K(A)\setminus\mathcal U}|C|}.
    \]
    We denote expectation under this distribution by $\widehat{\mathbb E}$.

    Summing over the possible sets $U$ gives the convolution identity
    \begin{equation}\label{ds:eq:convolution}
        Z_G(q,w,e^B)
        =\sum_{U\subseteq V(G)}
        e^{B(v(G)-|U|)}
        (1+w)^{e(G[V(G)\setminus U])}
        Z_{G[U]}(q-1,w).
    \end{equation}
    Here all edges between $U$ and its complement are absent, while the edges inside the complement can be summed freely.

    Write
    \[
        a_U=|A\cap E(G[U])|,\qquad e_U=e(G[U]),
    \]
    and
    \[
        \ell_U=\sum_{C\in\mathcal U}\ell(C)
        =a_U-|U|+|\mathcal U|,
        \qquad
        J_U=\sum_{C\in\mathcal U}J(C,A).
    \]
    By $d$-regularity,
    \[
        e(G)-e(G[V(G)\setminus U])=d|U|-e_U.
    \]
    Differentiating~\eqref{ds:eq:convolution} and subtracting the normalization in~\eqref{ds:eq:normalization} gives
    \begin{align}
        v(G)\frac{dL_G}{dw}
        &=\widehat{\mathbb E}\left[
            \frac{a_U}{w}
            +\frac{1}{q-1}\frac{dq}{dw}|\mathcal U|
            -\left(\frac{dB}{dw}+\frac{d}{1+w}\right)|U|
            +\frac{e_U}{1+w}
        \right]\notag\\
        &=\frac{1}{q-1}\frac{dq}{dw}
            \widehat{\mathbb E}[\ell_U]
        -\frac{1}{w(1+w)}
            \widehat{\mathbb E}[(q-1+w)a_U-we_U].
        \label{ds:eq:raw-derivative}
    \end{align}
    In the second equality we used~\eqref{ds:eq:w-derivatives} and $|\mathcal U|-|U|=\ell_U-a_U$.

    We next show that the second expectation counts redundant edges:
    \begin{align}
        \widehat{\mathbb E}[(q-1+w)a_U-we_U]
        &=\frac{w(q-2)}{1+w}
        \widehat{\mathbb E}\left[
            \sum_{e=uv\in E(G[U])}
            \mathbf 1_{\{u\leftrightarrow v
                \text{ in }A\setminus\{e\}\}}
        \right]\notag\\
        &=\frac{w(q-2)}{1+w}\widehat{\mathbb E}[J_U].
        \label{ds:eq:edge-identity}
    \end{align}
    To see this, note that, conditional on $U$, the edges of  $G[U]$ follow the random cluster measure with parameters  $(q-1,w)$. Fix an edge $e=uv\in E(G[U])$ and reveal all other edges. Then
    \[
        \widehat{\mathbb P}(e\in A\mid U,A\setminus\{e\})
        =
        \begin{cases}
            \dfrac{w}{1+w},
            &u\leftrightarrow v\text{ in }A\setminus\{e\},\\[2mm]
            \dfrac{w}{q-1+w},
            &\text{otherwise}.
        \end{cases}
    \]
    Indeed, adding $e$ either leaves the number of components unchanged or merges two components. Consequently,
    \[
        \begin{aligned}
        &\widehat{\mathbb E}\left[
            (q-1+w)\mathbf 1_{\{e\in A\}}-w
            \,\middle|\,U,A\setminus\{e\}\right]\\
        &\hspace{15mm}=
        \frac{w(q-2)}{1+w}
        \mathbf 1_{\{u\leftrightarrow v
            \text{ in }A\setminus\{e\}\}}.
        \end{aligned}
    \]
    Summing over $e\in E(G[U])$ and taking expectations proves \eqref{ds:eq:edge-identity}.

    Substituting into~\eqref{ds:eq:raw-derivative}, we obtain
    \begin{equation}\label{ds:eq:marked-derivative}
        v(G)\frac{dL_G}{dw}
        =\frac{1}{q-1}\frac{dq}{dw}
            \widehat{\mathbb E}[\ell_U]
        -\frac{q-2}{(1+w)^2}\widehat{\mathbb E}[J_U].
    \end{equation}

    It remains to remove the component markings. Recall that, conditional on $A$, each component $C$ is unmarked with probability $(q-1)/(e^{B|C|}+q-1)$. Therefore
    \[
        \widehat{\mathbb E}[\ell_U\mid A]
        =\sum_{C\in\mathcal K(A)}
        \frac{(q-1)\ell(C)}{e^{B|C|}+q-1}.
    \]
    The same identity holds for $J_U$, with $\ell(C)$ replaced by $J(C,A)$. Taking expectations over $A$ in
    \eqref{ds:eq:marked-derivative} gives
    \[
        v(G)\frac{dL_G}{dw}
        =\mathbb E_{q,w,B}\left[
            \sum_{C\in\mathcal K(A)}
            \frac{
                \dfrac{dq}{dw}\ell(C)
                -\dfrac{(q-1)(q-2)}{(1+w)^2}J(C,A)}
                {e^{B|C|}+q-1}
        \right].
    \]
    Substituting~\eqref{ds:eq:w-derivatives} proves
    \eqref{ds:eq:derivative} for $q>1$.

    Finally, we extend the identity to $0<q<1$ algebraically, since the component markings no longer define a probability measure in this range. Substitute~\eqref{ds:eq:w-derivatives} into~\eqref{ds:eq:derivative} and multiply both sides by $v(G)w(1+w)^2Z_G(q,w,e^B)$.
    For fixed $w,B$, both sides are polynomials in $q$.
    Since this polynomial identity holds for every $q>1$,
    it also holds for $0<q<1$.
\end{proof}

\subsection{The regular tree limit}
From now on assume $d\geq3$. We next consider simple $d$-regular sequences $G_n\to\Td$. First we show that the normalized free-energy difference tends to zero along a sibling curve whose field is positive
in its interior.

\begin{theorem}\label{ds:thm:transfer}
    Let $G_n$ be simple $d$-regular graphs with $G_n\to\Td$. Suppose $(q(w),w,B(w))$, $w\in[a,b]$, is a sibling curve with
    \[
        0<a<b,\qquad q(w)>0,\qquad q(w)\ne1,\qquad B(w)\geq0,
    \]
    and $B(w)>0$ for $a<w<b$. Then
    \begin{equation}\label{ds:eq:transfer}
         \begin{split}
         &\lim_{n\to\infty}\bigl(
         p_{G_n}(q(b),b,e^{B(b)})-p_{G_n}(q(a),a,e^{B(a)})\bigr)\\
         &\hspace{20mm}=B(b)-B(a)+\frac d2\ln\frac{1+b}{1+a}.
         \end{split}
    \end{equation}
    In particular, existence of the pressure limit at either endpoint implies existence at the other.
\end{theorem}
\begin{proof}
    The key observation is that only components containing cycles contribute to the derivative in Theorem~\ref{ds:thm:derivative}. We will show that their contribution becomes negligible for locally tree-like graphs: small components containing cycles are rare, while large components are suppressed by the positive field.
    
    For an integer $g\geq1$, let
    \[
         \eta_g(G)=\frac1{v(G)}
         \#\{v\in V(G):B_g(G,v)\text{ contains a cycle}\}.
    \]
    Since $G_n\to\Td$, we have $\eta_g(G_n)\to0$ for every fixed $g$.
    
    Observe that
    \[
         0\leq\ell(C),J(C,A)\leq\frac d2|C|.
    \]
    Both quantities vanish when $G[C]$ is a tree. Moreover, since $B\geq0$,
    \[
        e^{B|C|}+q-1\geq\min\{1,q\}e^{B|C|}.
    \]
    Therefore by Theorem~\ref{ds:thm:derivative} we have
    \[
        \left|\frac{d}{dw}L_G(q(w),w,B(w))\right|
        \leq\frac{M}{v(G)}
        \mathbb E_{q,w,B}\left[
        \sum_{\substack{C\in\mathcal K(A)\\ G[C]\text{ contains a cycle}}}
        |C|e^{-B(w)|C|}
        \right],
    \]
    where $M$ is a constant depending on the curve.

    To estimate this sum, separate the components according to whether $|C|<g$ or $|C|\geq g$.
    
    If $|C|<g$ and $G[C]$ contains a cycle, every vertex of $C$ has a cycle in its radius-$g$ neighborhood. Thus the total number of vertices in such components is at most $v(G)\eta_g(G)$.
    On the other hand, if $|C|\ge g$, then $e^{-B(w)|C|}\le e^{-gB(w)}$, so
    \[
        \frac1{v(G)}
        \sum_{\substack{C\in\mathcal K(A)\\ G[C]\text{ contains a cycle}}}
        |C|e^{-B(w)|C|}
        \leq
        \eta_g(G)+e^{-gB(w)}.
    \]
    Consequently,
    \begin{equation}\label{ds:eq}
        \left|\frac{d}{dw}L_G(q(w),w,B(w))\right|
        \leq M\bigl(\eta_g(G)+e^{-gB(w)}\bigr).
    \end{equation}

    Now integrating this along $[a,b]$ we obtain,
    \begin{align*}
     &|L_{G_n}(q(b),b,B(b))-L_{G_n}(q(a),a,B(a))|\\
     &\hspace{10mm}\leq M(b-a)\eta_g(G_n)
           +M\int_a^b e^{-gB(w)}\,dw.
    \end{align*}
    For fixed $g$ the first term tends to 0. 
    \begin{align*}
     \limsup_{n\to\infty}|L_{G_n}(q(b),b,B(b))-L_{G_n}(q(a),a,B(a))|
      \leq M\int_a^b e^{-gB(w)}\,dw.
    \end{align*}
    The integral tends to zero as $g\to\infty$ by dominated convergence, since $B(w)>0$ in the open interval. Thus as $n\to \infty$ we have
    \[
        L_{G_n}(q(b),b,B(b))-L_{G_n}(q(a),a,B(a)) \to 0.
    \]
    Now rewriting $L_{G_n}$ by its definition we obtain the desired statement.
\end{proof}

We now use this theorem to reduce the free-energy computation to the subcritical regime covered by Theorem~\ref{thm:anchor} and Corollary~\ref{cor:anchor-q-two}.
First, let us make the observation that from any positive external field there is a sibling curve to a zero-external field parameter.
\begin{proposition}\label{ds:thm:field-removal}
    Let $q>0$, $q\ne1$, $w>0$ and $B>0$. There is a zero-field sibling $(q_0,w_0,0)$ with $q_0>0$ and $0<w_0<w$, joined to $(q,w,B)$ by a sibling curve with positive field in its interior. For every simple $d$-regular sequence $G_n\to\Td$,
    \begin{equation}\label{ds:eq:field-transfer}
     \frac{\ln Z_{G_n}(q,w,e^B)-\ln Z_{G_n}(q_0,w_0)}{v(G_n)}
     \longrightarrow B+\frac d2\ln\frac{1+w}{1+w_0}.
    \end{equation}    
\end{proposition}
\begin{proof}
    Fix $K,c$ and use~\eqref{ds:eq:curve-parametrization} with running parameter $0<u\leq w$. If $q>1$, then $K=(1+w)(1+\tfrac{w}{q-1})>1+w$, so $q(u)>1$ for $0< u\leq w$. 
    
    If $q<1$, then $q(u)=\frac{1-K-u^2}{1-K+u}$.
    Since $q(w)>0$, we have $w^2<1-K$, so $0<q(u)<1$ for $0<u\leq w$.

    In both cases $q(u)\neq 1$ and $B(u)\to -\infty$ as $u\downarrow 0$ while $B(w)=B>0$. Thus, by intermediate value theorem the set $\{u\in(0,w] ~|~ B(u)=0\}$ is not empty and let its maximum denoted by $w_0$. Then $0<w_0<w$ and we have a sibling curve connecting $(q(w_0),w_0,0)$ with $(q,w,B)$, thus applying Theorem~\ref{ds:thm:transfer} we are done.
\end{proof}
Now the main goal is to show that from any $(q,w)$ we can actually always find a sibling curve, that ends in the sub-critical regime.
\begin{proposition}\label{ds:prop:arc}
    Suppose $0<q\leq2$, $q\ne1$ and $w>q/(d-2)$. There is a unique zero-field sibling $(q',w',0)$ with $q'>0$ and $0<w'<w$. It satisfies
    \begin{equation}\label{ds:eq:subcritical-sibling}
     w'<\frac{q'}{d-2},\qquad
     \begin{cases}
     q<q'<1,&q<1,\\
     1<q'<q,&q>1.
     \end{cases}
    \end{equation}
    The sibling curve between these points has strictly positive field in its interior.
\end{proposition}
\begin{proof}
    Fix the invariants of $(q,w,0)$ and use \eqref{ds:eq:curve-parametrization} on $0<u\leq w$. As in the proof of Proposition~\ref{ds:thm:field-removal}, the values $q(u)$ are positive and on the same side of one, and $B(u)\to-\infty$ as $u\downarrow0$. Here $B(w)=0$.

    To find the other zero of $B(u)$, we investigate how the field changes along the curve. By~\eqref{ds:eq:w-derivatives},
    \[
        B'(u)=\frac{1}{1+u}\left(\frac{q(u)}{u}-(d-2)\right).
    \]
    Thus the sign of $B'(u)$ is determined by the ratio $q(u)/u$. Differentiating this ratio and using~\eqref{ds:eq:w-derivatives} again gives
    \[
        \frac{d}{du}\left(\frac{q(u)}{u}\right)
        =\frac{(q(u)-2)(q(u)+u)}{u^2(1+u)}<0,
        \qquad 0<u<w.
    \]
    Indeed, $q(u)<2$ throughout this interval: when $q<1$ this is immediate, while for $q>1$ the function $q(u)$ is increasing and $q(u)<q(w)\leq2$.
    
    We therefore see that $q(u)/u$ is strictly decreasing. Moreover, it tends to infinity as $u\downarrow0$, since $q(u)\to1$, whereas at the other endpoint
    \[
        \frac{q(w)}{w}=\frac{q}{w}<d-2.
    \]
    Consequently, $B'(u)$ changes sign exactly once, from positive to negative. This shows that the field first increases and then decreases, attaining a unique maximum.
    
    Since $B(w)=0$ and the field is decreasing near $w$, this maximum is strictly positive. On the other hand, $B(u)\to-\infty$ as $u\downarrow0$. Hence there is exactly one $w'\in(0,w)$ with $B(w')=0$, and $B(u)>0$ for every $w'<u<w$.
    
    At this first zero the field is still increasing, so $B'(w')>0$. The formula for $B'(u)$ therefore gives
    \[
        w'<\frac{q(w')}{d-2}.
    \]
    Finally, writing $q'=q(w')$, the remaining inequalities follow from~\eqref{ds:eq:w-derivatives}, since $q(u)$ decreases with $u$ when $q<1$ and increases when $q>1$.
\end{proof}

We now obtain the part of Theorem~\ref{thm:tree-main} corresponding to $0<q\leq2$.

\begin{theorem}\label{ds:thm:tree-values}
Let $G_n$ be simple $d$-regular graphs with $G_n\to\Td$. For $w\geq0$,
    \begin{equation}\label{ds:eq:tree-values}
         \lim_{n\to\infty}Z_{G_n}(q,w)^{1/v(G_n)}=
         \begin{cases}
         \min_{\rho\geq1}f_{d,q,w}(\rho),&0<q<1,\\[1mm]
         (1+w)^{d/2},&q=1,\\[1mm]
         \max_{\rho\geq1}f_{d,q,w}(\rho),&1<q\leq2.
         \end{cases}
    \end{equation}
\end{theorem}
\begin{proof}
    For $q\neq 1$ and $w\le \tfrac{q}{d-2}$ we already have it by Theorem~\ref{thm:anchor} and Corollary~\ref{cor:anchor-q-two}.
    If $q=1$, then the formula is trivial as $Z_G(1,w)=(1+w)^{e(G)}$ for any graph $G$.

    We may assume that $q\neq 1$ and $w>\tfrac{q}{d-2}$. Choose the sibling curve to $(q',w',0)$ given by Proposition~\ref{ds:prop:arc}, in particular $w'<\frac{q'}{d-2}$. On the interior of this curve the field parameter is positive, so Theorem~\ref{ds:thm:transfer}, together with the subcritical evaluation, gives
    \[
        \lim_{n\to\infty}Z_{G_n}(q,w)^{1/v(G_n)}=
        \left(\frac{1+w}{1+w'}\right)^{d/2}
        q'\left(1+\frac{w'}{q'}\right)^{d/2}.
    \]
    Now to finish we apply Equation~\eqref{sibling-prediction}.
\end{proof}

\subsection{Extremality of the free-energy of the infinite regular tree}
In this subsection we exploit a simple consequence of the derivative formula of Theorem~\ref{ds:thm:derivative}, that it along the sbling curve the normalized free-energy $L_G$ is monotone when $0<q\le 2$. This allows us to transfer bounds as well from the subcritical regime to arbitrary $w$.

First, recall the following elementary bound from ~\cite{BBC}. For completeness, we include its proof.

\begin{lemma}\label{ds:lem:rank1}
    Let $G$ be a $d$-regular graph. Then for any $q>0,w>0$ we have
    \[
        Z_G(q,w)^{1/v(G)}\begin{cases}
            \le q\left(1+\frac{w}{q}\right)^{d/2} &  0<q<1,\\
            \ge q\left(1+\frac{w}{q}\right)^{d/2} &  1<q.
        \end{cases}
    \]
\end{lemma}
\begin{proof}
    First let us assume that $q>1$. Then using the elementary inequality $v(G)-k(A)\le |A|$ for any $A\subseteq E(G)$ we get
    \[
        Z_G(q,w)=\sum_{A\subseteq E(G)}w^{|A|}q^{k(A)}\ge \sum_{A\subseteq E(G)}w^{|A|}q^{v(G)-|A|}=q^{v(G)}(1+\tfrac{w}{q})^{e(G)}.
    \]
    For $0<q<1$ along the same line we obtain the desired result.
\end{proof}

\begin{theorem}\label{ds:thm:finite}
Let $G$ be a finite simple $d$-regular graph. For $w\geq0$,
    \begin{align}
         Z_G(q,w)^{1/v(G)}&\leq\min_{\rho\geq1}f_{d,q,w}(\rho)
         &&(0<q<1),\label{ds:eq:finite-upper}\\
         Z_G(q,w)^{1/v(G)}&\geq\max_{\rho\geq1}f_{d,q,w}(\rho)
         &&(1<q<2).\label{ds:eq:finite-lower}
    \end{align}
\end{theorem}
\begin{proof}
     If $w\le \frac{q}{d-2}$, the required extremum is attained at $\rho=1$ by the calculus in Subsection~\ref{ssect: prediction}. Thus the previous lemma and~\eqref{eq:rank-one-value} give the assertion. We may therefore assume that $w>\frac{q}{d-2}$.

    By Proposition~\ref{ds:prop:arc}, there is a sibling $(q',w')$ with $w'<q'/(d-2)$, that is connected by a sibling curve with positive external field parameters. Along this curve, $q$ never crosses $1$, i.e. stays in $(0,1)$ or in $(1,2]$, respectively. Therefore, the derivative of $L_G$ given in Theorem~\ref{ds:thm:derivative} show that $L_G$ is decreasing if $q<1$ and increasing if $q>1$. Integrating this derivative along this sibling curve we obtain
    \[
        \frac{Z_G(q,w)^{1/v(G)} }{(1+w)^{d/2}}\begin{cases}
            \le \dfrac{Z_G(q',w')^{1/v(G)}}{(1+w')^{d/2}}, & 0<q<1,\\[3mm]
            \ge \dfrac{Z_G(q',w')^{1/v(G)}}{(1+w')^{d/2}}, & 1<q<2.
        \end{cases}
    \]
    For the rest, let us assume that $1<q<2$, as the proof for $0<q<1$ is analogous.
    Since the sibling $(q',w')$ is subcritical, we can apply Lemma~\ref{ds:lem:rank1} to its partition function. This yields
    \[
        Z_G(q,w)^{1/v(G)}
            \ge \dfrac{(1+w)^{d/2}}{(1+w')^{d/2}}q'\left(1+\frac{w'}{q'}\right)^{d/2}.
    \]
    By Equation~\eqref{sibling-prediction}, this expression is exactly the extremum of $f_{d,q,w}$.
\end{proof}

\begin{remark}
In \cite{BBC} it was proved that if $q\geq 2$ and $w\geq 0$, then 
$$Z_G(q,w)^{1/v(G)}\geq \max_{\rho\geq 1}f_{d,q,w}(\rho).$$
\end{remark}

We conclude with an application to spanning forests.
\begin{corollary}\label{ds:cor:forests}
    Let $F(G)$ the number of spanning forests of $G$ and $d\ge 3$. Then for any $d$-regular graph
    \begin{equation}\label{ds:eq:forest-bound}
        F(G)^{1/v(G)}\le t_d(2,1)=\frac{(d-1)^{d-1}}{(d^2-2d-1)^{d/2-1}},
    \end{equation}
    where $t_d(x,y)$ is given Theorem~\ref{thm:BC}.
\end{corollary}
\begin{proof}
   For a fixed graph $G$, let $\ell(A)=|A|-v(G)+k(A)$ be the total cycle rank. Then
    \[
        \varepsilon^{-v(G)}Z_G(\varepsilon,\varepsilon)
        =\sum_{A\subseteq E(G)}\varepsilon^{\ell(A)}\longrightarrow F(G)
        \qquad(\varepsilon\downarrow0).
    \]
    Applying~\eqref{ds:eq:finite-upper} with $q=w=\varepsilon$, we obtain
    \[
        F(G)^{1/v(G)}\le\lim_{\varepsilon\downarrow0}
        \frac{1}{\varepsilon}
        \min_{\rho\geq1}f_{d,\varepsilon,\varepsilon}(\rho).
    \]
    For $d=3$, the minimum is attained at $\rho=1$, giving $2^{3/2}=t_3(2,1)$. For $d>3$, the required limit follows directly from the forest-line evaluation \eqref{eq:forest-sibling-evaluation} at $x=2$, together with~\eqref{sibling-prediction}. Thus, in both cases,
    \[
        \lim_{\varepsilon\downarrow0}
        \frac{1}{\varepsilon}
        \min_{\rho\geq1}f_{d,\varepsilon,\varepsilon}(\rho)
        =t_d(2,1),
    \]
    proving the bound.
\end{proof}
\begin{remark}
    The argument above also extends to evaluation of $T_G(x,1)$ for $x\ge 1$. When $x\ge 2$ the argument we can directly follow each of the steps, as
    \[
        \varepsilon^{-v(G)}Z_{G}((x-1)\varepsilon,\varepsilon)
        =\sum_{A\subseteq E(G)}\varepsilon^{\ell(A)}(x-1)^{k(A)}
        \to (x-1)^{k(G)}T_{G}(x,1)
    \]
    Thus by Theorem~\ref{ds:thm:finite} we have
    \[
        T_G(x,1)
        \leq (x-1)^{-k(G)}\left(t_d(x,1)\right)^{v(G)}
        \leq \left(t_d(x,1)\right)^{v(G)},
    \]
    where $t_d(x,1)$ is the corresponding infinite regular tree value in Theorem~\ref{thm:BC}. 

    To cover $1<x<2$ (and to improve in the regime $1<x<d-1$) we could modify Theorem~\ref{ds:thm:derivative} to investigate $\overline Z_G(q,w,e^B)=q^{-k(G)}Z_G(q,w,e^B)$. For simplicity, assume that $G$ is connected.  Choose an $o\in V(G)$ and look
    \[
        \widetilde Z_{G,o}(q,w,e^B) =
        \sum_{A\subseteq E(G)} w^{|A|}e^{B|C_o|}
        \prod_{\substack{C\in\mathcal K(A)\\C\neq C_o}}
        (e^{B|C|}+q-1),
    \]
    Now, one might show the variant of Theorem~\ref{ds:thm:derivative} to this partition function and conclude that along the sibling curve the free-energy changes monotonically. Since the proof is literally the same, we omit its proof.
    Therefore, we have for $0<q=(x-1)\varepsilon$ and $w=\varepsilon$ by choosing $(q',w')$ the siblings we obtain,
    \[
        \frac{Z_G(q,w)}q
        \leq
        \left(\frac{1+w}{1+w'}\right)^{dv(G)/2}
        \frac{Z_G(q',w')}{q'}
        \leq
        \left(\frac{1+w}{1+w'}\right)^{dv(G)/2}
        (q')^{v(G)-1}
        \left(1+\frac{w'}{q'}\right)^{dv(G)/2}.        
    \]
    By \eqref{eq:forest-sibling-evaluation} sibling satisfies 
    \[
        w'=\frac{x}{d-1}\varepsilon
        +O(\varepsilon^2),
        \qquad
        q'=\frac{(d-1)^2-x}{d-1}\varepsilon
        +O(\varepsilon^2).
    \]    
    Since $\frac{Z_G(q,w)}{(x-1)\varepsilon^{v(G)}}\to T_G(x,1)$ as $\varepsilon\downarrow 0$ combined with the previous inequality and asymptotics reveals,
    \[
        T_G(x,1)\le \frac{d-1}{(d-1)^2-x}
        \left( \frac{(d-1)^{d-1}} {((d-1)^2-x)^{d/2-1}} \right)^{v(G)}.
    \]    
\end{remark}

One might ask whether the number $C(G)$ of connected spanning subgraphs satisfies a similar extremality inequality. This is not the case. For instance, $C(K_4)=38$, so $C(K_4)^{1/4}\approx2.483$, whereas the corresponding value on the infinite $3$-regular tree is approximately $2.355$.
Nevertheless, we can show that the infinite regular tree value is still asymptotically maximal.
\begin{corollary}
    For any $d\ge 3$ we have
    \[
        \limsup_{n\to\infty} \max\{C(G)^{1/v(G)}~|~\textrm{$G$ is connected $d$-regular, $v(G)=n$}\} = \Phi_{d,1}^{\textrm{con}},
    \]
    where maximum only considered if the set is non-empty.
\end{corollary}
\begin{proof}
    Let $G$ be a connected graph on $n$ vertices.
    Any $A\subseteq E(G)$ with $k$ components can be extended to a connected spanning subgraph $H$ by adding $k-1$ edges. In particular, any connected graph $H$ can arise  in this way from at most ${n-1 \choose k-1}$ ways. Thus, for every $q>0$,
    \[
        qC(G)\le Z_G(q,1)\le q(1+q)^{n-1}C(G).
    \]
    By Theorem~\ref{ds:thm:finite}, for any fixed $0<q<1$
    this implies
    \[
        \limsup_{n\to\infty}
        \max_{\substack{G\text{ connected $d$-regular}\\v(G)=n}}
        C(G)^{1/n}
        \leq \min_{\rho\geq1}f_{d,q,1}(\rho).
    \]
    On the other hand, if $G_n\to T_d$ is a connected $d$-regular graph sequence, then Theorem~\ref{ds:thm:tree-values}, gives
    \[
        \liminf_{n\to\infty} C(G_n)^{1/v(G_n)}\ge \frac{1}{1+q}\min_{\rho\geq1}f_{d,q,1}(\rho).
    \]
    Letting $q\downarrow0$, the two bounds coincide. Indeed, by the stationary-point analysis in Subsection~\ref{ssect: prediction}, the minimizer converges to that of $f_{d,0,1}$, and therefore
    \[
        \lim_{q\downarrow0}\min_{\rho\geq1}f_{d,q,1}(\rho)
        =\Phi_{d,1}^{\mathrm{con}}.
    \]
    Since connected $d$-regular sequences converging to $\Td$ exist, the upper and lower bounds agree, proving the statement.
\end{proof}

\subsection{Why arbitrary algebraic siblings cannot be identified}
\label{ds:sec:counterexample}

Consider $d=3$ and the two zero-field points
\begin{equation}\label{ds:eq:counterexample-points}
 (q,w)=(7,5),\qquad (q',w')=\left(\frac{11}{9},1\right).
\end{equation}
Both have
\[
 K=11,\qquad c=\frac1{36}.
\]
Nevertheless, their normalized tree-limit values differ:
\begin{equation}\label{ds:eq:counterexample-values}
 \qquad
 \frac{\Phi_{3,7,5}}{6^{3/2}}=\sqrt{\frac87},
 \qquad
 \frac{\Phi_{3,11/9,1}}{2^{3/2}}=\sqrt{\frac{1000}{891}}.
 \qquad
\end{equation}
Here $\Phi$ denotes the actual zero-field regular-tree limit.

For the first value, use the known $q\geq2$ maximum formula~\cite{BBC}.
Writing $h=\sqrt\rho$, its nontrivial stationary-point equation is
\[
 h^2-5h+6=(h-2)(h-3)=0.
\]
The derivative~\eqref{fdqwr-derivative} shows that $h=2$ is a local
minimum and $h=3$ a local maximum. The global maximum can therefore
only be at $\rho=1$ or $\rho=9$. Their squared values are
\[
 f_{3,7,5}(1)^2=\frac{1728}{7},\qquad
 f_{3,7,5}(9)^2=\frac{8000}{33},
\]
and $1728/7>8000/33$. This proves the first identity in
\eqref{ds:eq:counterexample-values}. The second point satisfies
$w'=1<q'=11/9$, so Corollary~\ref{cor:anchor-q-two} gives
\[
 \Phi_{3,11/9,1}^2=\frac{(20/9)^3}{11/9}=\frac{8000}{891}.
\]
Division by $2^3$ gives the second identity.

On their common sibling curve,
\begin{equation}\label{ds:eq:counterexample-curve}
 q(u)-1=\frac{u(1+u)}{10-u},\qquad
 e^{B(u)}=\frac{36u}{(10-u)(1+u)^2},\qquad 0<u<10.
\end{equation}
The zero-field equation factors because
\[
 36u-(10-u)(1+u)^2=(u-1)(u-2)(u-5).
\]
Consequently the zero-field points occur at $u=1,2,5$, and
\begin{equation}\label{ds:eq:positive-intervals}
 B(u)>0\quad\Longleftrightarrow\quad
 u\in(1,2)\cup(5,10).
\end{equation}
The points in~\eqref{ds:eq:counterexample-points} belong to different
positive-field components. Theorem~\ref{ds:thm:transfer} makes no
identification between them.

This example disproves an unrestricted assertion that the normalized
random-cluster pressure depends only on $K,c$. What is proved is
constancy along each admissible positive-field arc in the regular-tree
limit. The finite-graph derivative in~\eqref{ds:eq:derivative} is
usually nonzero as well, so the rank-two exact finite-graph identity
cannot simply be transplanted to $Z_G(q,w,e^B)$.

\section{Nonconverging Tutte entropy when \texorpdfstring{$0<x<1$}{0<x<1}}\label{sec:examples}
We first recall the path--cycle example, then 
we generalize it to get an example of a graph sequence with nonconverging Tutte entropy and higher degrees.

\subsection{Paths and cycles}
Let $P_n$ and $C_n$ denote the path and the cycle on $n$ vertices. Their
Tutte polynomials are
\begin{equation}\label{eq:path-cycle}
 T_{P_n}(x,y)=x^{n-1},\qquad
 T_{C_n}(x,y)=y+x+x^2+\cdots+x^{n-1}\quad(n\geq3).
\end{equation}
The first identity follows by successively removing bridges; the second
follows by deleting and contracting an edge of the cycle. If $0<x<1$
and $y\geq0$, then
\[
 T_{C_n}(x,y)\longrightarrow y+\frac{x}{1-x}>0.
\]
Consequently,
\begin{equation}\label{eq:path-cycle-limits}
 \lim_{n\to\infty}T_{P_n}(x,y)^{1/n}=x,
 \qquad
 \lim_{n\to\infty}T_{C_n}(x,y)^{1/n}=1.
\end{equation}
Both sequences converge locally to the two-sided infinite path $T_2$.
Interleaving them therefore gives a bounded-degree locally convergent
sequence whose Tutte entropy does not converge. Notice that the paths
are not exactly $2$-regular, even though their local limit is $T_2$.

\subsection{Rings}
We can generalize the above example by taking a connected graph $H$ and fixed vertices $s$ and $t$. (One can allow $s=t$, but then let $n\geq 3$ in the next construction.) Let $HP_n$ be the graph obtained from $n$ copies of $H$ and connecting $i$-th copy $s_i$ of $s$ to $i+1$-th copy $t_{i+1}$ of $H$ for $1\leq i\leq n-1$. Let $HC_n$ be the graph, where we add the edge $(s_n,t_1)$ to $HP_n$. Since in $HP_n$ the edges $(s_i,t_{i+1})$ are cut edges we immediately get that
$$T_{HP_n}(x,y)=x^{n-1}T_H(x,y)^n.$$
To analyze the graph $HC_n$ we need the concept of  the two terminal Tutte polynomial.

\begin{definition}\label{strip:def:U}
For a connected graph $G$ and marked vertices $s,t\in V(G)$, define
\begin{equation}\label{strip:eq:U-def}
 U_G(s,t;x,y)=
 \sum_{\substack{A\subseteq E(G)\\s\leftrightarrow_A t}}
 (x-1)^{k_G(A)-1}
 (y-1)^{|A|-v(G)+k_G(A)}.
\end{equation}
Here $s\leftrightarrow_A t$ means that $s$ and $t$ are connected in
$(V(G),A)$. When $s=t$, the condition is automatic, so that
$U_G(s,s;x,y)=T_G(x,y)$.
\end{definition}

The defining sum need not have nonnegative summands in the parameter
range under consideration. Nevertheless, the polynomial has a
nonnegative deletion--contraction expansion.

\begin{lemma}[Two-terminal recursion]\label{strip:lem:U-rec}
Carry the marked vertices through contractions, allowing them to
coalesce. Then
\begin{equation}\label{strip:eq:U-rec}
 U_G=
 \begin{cases}
 yU_{G-e},&\text{if $e$ is a loop},\\
 U_{G-e}+U_{G/e},&\text{if $e$ is neither a loop nor a bridge},\\
 U_{G/e},&\text{if $e$ is a bridge separating $s$ and $t$},\\
 xU_{G/e},&\text{if $e$ is a bridge not separating $s$ and $t$}.
 \end{cases}
\end{equation}
In particular, $U_G$ has nonnegative coefficients in $x,y$, and
\begin{equation}\label{strip:eq:U-ge-T}
 U_G(s,t;x,y)\geq T_G(x,y)\geq 0
 \qquad(0<x\leq 1,\ y\geq 0).
\end{equation}
\end{lemma}

\begin{proof}
For an ordinary edge, split the subsets in \eqref{strip:eq:U-def} according
to whether they contain $e$. The terms containing $e$ correspond to
the terms for $G/e$, with both exponents unchanged. Deleting a
nonbridge leaves $G-e$ connected, so the terms not containing $e$
give $U_{G-e}$. A loop contributes the factor $1+(y-1)=y$.

If $e$ is a bridge separating the marked vertices, every subset in
\eqref{strip:eq:U-def} contains $e$, and contraction gives $U_{G/e}$. If a
bridge does not separate the marked vertices, its presence or absence
does not affect their connectivity. The two possibilities contribute
the factor $1+(x-1)=x$.

The recursion ends at the one-vertex edgeless graph, whose evaluation
is $1$, and uses only addition and multiplication by $x$ or $y$.
This proves coefficient nonnegativity. Now evaluate $T_G$ and $U_G$
on the same deletion--contraction decision tree. The only difference
is that a bridge separating the marked vertices has weight $x$ in
$T_G$ and weight $1$ in $U_G$. Since $x\leq 1$, every branch has at
least as large a weight for $U_G$, proving \eqref{strip:eq:U-ge-T}.
\end{proof}

\begin{lemma}
For the graph $HC_n$ we have
$$T_{HC_n}(x,y)=\left(\frac{x}{1-x}+y\right)U_H(s,t;x,y)^n-\frac{1}{1-x}(xT_H(x,y))^n.$$
\end{lemma}

\begin{proof}
Let $G=HC_n$ and $E_0=E(nH)$, the edge set of the $n$ copies of $H$, and let $E_1=\{(s_i,t_{i+1})\ |\ 1\leq i\leq n\}$, where $t_{n+1}=t_1$. For each $A\subseteq E(G)$ let $A_0=A\cap E_0$ and $A_1=A\cap E_1$. Let $\mathcal{C}$ be the set of those $A_0$ that connects $s_i$ and $t_i$ in each copies of $H$. If we fix an $A_0\notin \mathcal{C}$ and add any $A_1\subseteq E_1$, then each edge of $A_1$ will decrease the number of connected component exactly by $1$. If we fix an $A_0\in \mathcal{C}$ and add any $A_1\subset E_1$, then again each edge of $A_1$ will decrease the number of connected component exactly by $1$, but if $A_1=E_1$, then the number of connected components will decrease only by $n-1$ and not $n$. Since $G$ and $H$ are connected $k_G(E)=1$ and $k_H(E(H))=1$. Hence
\begin{align*}
(x-1)T_G(x,y)&=\sum_{A\subseteq E(G)}(x-1)^{k_G(A)}(y-1)^{|A|+k_G(A)-N}\\
&=\sum_{A_0\subseteq E_0}\sum_{A_1\subseteq E_1}(x-1)^{k_G(A_0\cup A_1)}(y-1)^{|A_0\cup A_1|+k_G(A_0\cup A_1)-N}\\
&=\sum_{A_0\notin \mathcal{C}}(x-1)^{k_G(A_0)}(y-1)^{k_G(A_0)+|A_0|-N}\sum_{A_1\subseteq E_1}(x-1)^{-|A_1|}\\
&\quad +\sum_{A_0\in \mathcal{C}}(x-1)^{k_G(A_0)}(y-1)^{k_G(A_0)+|A_0|-N}\left(\sum_{A_1\subset E_1}(x-1)^{-|A_1|}+(x-1)^{-(n-1)}(y-1)\right)\\
&=(x-1)^n(T_H(x,y)^n-U_H(s,t;x,y)^n)\left(1+\frac{1}{x-1}\right)^n\\
&\quad +(x-1)^nU_H(s,t;x,y)^n\left(\left(1+\frac{1}{x-1}\right)^n-\frac{1}{(x-1)^n}+\frac{y-1}{(x-1)^{n-1}}\right)\\
&=x^nT_H(x,y)^n-U_H(s,t;x,y)^n+(x-1)(y-1)U_H(s,t;x,y)^n.
\end{align*}
After dividing by $x-1$ we get that 
$$T_{G}(x,y)=\left(\frac{x}{1-x}+y\right)U_H(s,t;x,y)^n-\frac{1}{1-x}(xT_H(x,y))^n.$$
\end{proof}

\begin{corollary}
For $0<x<1$ and $y\geq 0$ we have
$$\lim_{n\to \infty} T_{HP_n}(x,y)^{1/v(HP_n)}=(xT_H(x,y))^{1/v(H)}$$
and 
$$\lim_{n\to \infty} T_{HC_n}(x,y)^{1/v(HC_n)}=U_H(s,t;x,y)^{1/v(H)}.$$
Since
$$U_H(s,t;x,y)\geq T_H(x,y)>xT_H(x,y)$$
this shows that by interleaving the two sequences we get a locally convergent graph sequence with nonconverging Tutte entropy.
\end{corollary}

There are many variations of the above construction. One can, for instance, consider cartesian products 
$H\square P_n$ and $H\square C_n$ of $H$ with $P_n$ and $C_n$, respectively, thus putting more edges between two neighboring copies of $H$. We mention the following theorem without proof. (Its proof uses the transfer matrix method, but it is somewhat technical.)

\begin{theorem}[Open and cyclic strips]\label{thm:nonconvergence}\label{strip:thm:main}
Let $H$ be a finite connected loopless graph, let $h=v(H)$, and fix
$r\in V(H)$, $0<x<1$ and $y\geq0$. Put
\[
 L_n=H\square P_n,\qquad R_n=H\square C_n,\qquad
 L_n^+=L_n+\{(r,1)(r,n)\}\quad(n\geq3).
\]
There are constants $0<\lP<\lC$ such that
\begin{equation*}
 T_{L_n}(x,y)=\Theta(\lP^n),\quad 
 T_{L_n^+}(x,y)=\Theta(\lC^n),\quad 
 T_{R_n}(x,y)=\Theta(\lC^n).
\end{equation*}
The implicit constants may depend on $H,x,y,r$, but not on $n$.
The cyclic rate $\lC$ is independent of the choice of $r$, and
\begin{equation*}\label{strip:eq:entropy-gap}
 \lim_{n\to\infty}\frac{\log T_{R_n}(x,y)}{hn}
 -\lim_{n\to\infty}\frac{\log T_{L_n}(x,y)}{hn}
 =\frac1h\log\frac{\lC}{\lP}>0.
\end{equation*}
In particular,
\begin{equation*}\label{strip:eq:root-gap}
 \lim_{n\to\infty}T_{H\square P_n}(x,y)^{1/(hn)}
 <\lim_{n\to\infty}T_{H\square C_n}(x,y)^{1/(hn)}.
\end{equation*}
\end{theorem}

\section{Open problems}\label{sec:open}
We finish with the two convergence questions that remain central to the
present program. The first concerns arbitrary local limits, whereas the
second retains exact regularity and a regular-tree limit.

\begin{problem}\label{prob:general-q}
Let $q>1$ and $w\geq0$ be fixed. Does
\[
 \lim_{n\to\infty}\frac1{v(G_n)}\ln Z_{G_n}(q,w)
\]
exist for every bounded-degree \BS\ convergent sequence of simple
graphs $(G_n)$, and depend only on its local limit?
\end{problem}
It can be proved that the answer is affirmative for
$q=2$ and every $w\geq0$ (cf. \cite{BBC}). For fixed $w$ and degree bound, sufficiently large $q$ is
also accessible by bounded-root and local-moment methods; see
\cite{CF,Regts}. Theorem~\ref{thm:tree-main} now resolves
all positive $q$ on exactly regular sequences with limit $\Td$, but
arbitrary local limits remain a separate issue.

The negative-activity representation of Section~\ref{sec:small-q}
suggests one precise analytic obstacle. Above $q=1$, the logarithmic
coefficients no longer have one sign, so the derivative identity at the
physical point no longer controls the absolute tail. The Lee--Yang
argument repairs this at $q=2$, but a corresponding uniform local
approximation has not been supplied for every $q>1$.

\begin{problem}\label{prob:tree-left}
Let $d\geq3$, $0<x<1$, and $y\geq0$ be fixed. If $(G_n)$ is a sequence
of simple $d$-regular graphs converging locally to $T_d$, must
\[
 \lim_{n\to\infty}T_{G_n}(x,y)^{1/v(G_n)}
\]
exist and depend only on $d,x,y$? If it exists, what is its value?
\end{problem}
Exact $d$-regularity is part of this formulation. The path--cycle
example shows that merely assuming a regular-tree local limit is not
an adequate replacement, already for $d=2$. Conversely, for a sequence
of exactly $2$-regular simple graphs converging to $T_2$, the cycle
formula~\eqref{eq:path-cycle} gives limit $1$ when $0<x<1$ and $y\geq0$:
finite cycle components have vanishing vertex density, while the
normalized logarithmic contribution of large cycles tends uniformly
to zero. This explains the restriction $d\geq3$ in the problem.

For a connected simple cross-section $H$ with at least one edge,
$H\square\mathbb Z$ contains $4$-cycles, so the general strip theorem does
not answer Problem~\ref{prob:tree-left}. The choice $H=K_1$ returns the
path--cycle example, without exact regularity on the open side. The
strip theorem shows that adding even one closing edge can change the
exponential growth rate; the explicit ladder case shows that
bridgelessness does not prevent the phenomenon. Any proof for the
regular-tree problem must therefore use more than a generic
boundary-insensitivity estimate.

There are related boundary questions. The present methods give
continuity of $T_G(1,y)^{1/v(G)}$ for every $y>1$ and of forest entropy
for arbitrary bounded-degree local limits. For acyclic orientations,
Corollary~\ref{cor:acyclic-tree} treats limits supported on trees, but
no proof for every bounded-degree local limit is included here. A
real-rooted polynomial for $T_G(1,2)$ on arbitrary graphs, analogous
to the forest polynomial of Section~\ref{sec:forests}, would also be
of interest; the direct Tutte deformation is not real-rooted, as the
triangle calculation in Section~\ref{sec:small-q} shows.

\bibliographystyle{plain}
\bibliography{tutte_manuscript_final}

@article{BBC,
  author = {Bencs, Ferenc and Borb{\'e}nyi, M{\'a}rton and Csikv{\'a}ri, P{\'e}ter},
  title = {Random cluster model on regular graphs},
  journal = {Communications in Mathematical Physics},
  volume = {399},
  number = {1},
  pages = {203--248},
  year = {2023},
  doi = {10.1007/s00220-022-04552-1}
}

@article{BC,
  author = {Bencs, Ferenc and Csikv{\'a}ri, P{\'e}ter},
  title = {Evaluations of {Tutte} polynomials of regular graphs},
  journal = {Journal of Combinatorial Theory, Series B},
  volume = {157},
  pages = {500--523},
  year = {2022},
  doi = {10.1016/j.jctb.2022.08.003},
  eprint = {2105.06798},
  archivePrefix = {arXiv}
}

@article{CF,
  author = {Csikv{\'a}ri, P{\'e}ter and Frenkel, P{\'e}ter E.},
  title = {{Benjamini--Schramm} continuity of root moments of graph polynomials},
  journal = {European Journal of Combinatorics},
  volume = {52},
  pages = {302--320},
  year = {2016},
  note = {Part B},
  doi = {10.1016/j.ejc.2015.07.009},
  eprint = {1204.0463},
  archivePrefix = {arXiv}
}

@article{Harris,
  author = {Harris, Theodore E.},
  title = {A lower bound for the critical probability in a certain percolation process},
  journal = {Proceedings of the Cambridge Philosophical Society},
  volume = {56},
  number = {1},
  pages = {13--20},
  year = {1960},
  doi = {10.1017/S0305004100034241}
}

@article{Mester2013,
  author = {Mester, P{\'e}ter},
  title = {Invariant monotone coupling need not exist},
  journal = {The Annals of Probability},
  volume = {41},
  number = {3A},
  pages = {1180--1190},
  year = {2013},
  doi = {10.1214/12-AOP767}
}

@article{MSS,
  author = {Marcus, Adam W. and Spielman, Daniel A. and Srivastava, Nikhil},
  title = {Interlacing families {II}: Mixed characteristic polynomials and the {Kadison--Singer} problem},
  journal = {Annals of Mathematics},
  volume = {182},
  number = {1},
  pages = {327--350},
  year = {2015},
  doi = {10.4007/annals.2015.182.1.8}
}

@article{Regts,
  author = {Regts, Guus},
  title = {Zero-free regions of partition functions with applications to algorithms and graph limits},
  journal = {Combinatorica},
  volume = {38},
  number = {4},
  pages = {987--1015},
  year = {2018},
  doi = {10.1007/s00493-016-3506-7},
  eprint = {1507.02089},
  archivePrefix = {arXiv}
}

@article{ScottSokal,
  author = {Scott, Alexander D. and Sokal, Alan D.},
  title = {The repulsive lattice gas, the independent-set polynomial, and the {Lov{\'a}sz} local lemma},
  journal = {Journal of Statistical Physics},
  volume = {118},
  pages = {1151--1261},
  year = {2005},
  eprint = {cond-mat/0309352},
  archivePrefix = {arXiv}
}

@incollection{Sokal,
  author = {Sokal, Alan D.},
  title = {The multivariate {Tutte} polynomial (alias {Potts} model) for graphs and matroids},
  booktitle = {Surveys in Combinatorics 2005},
  editor = {Webb, Bridget S.},
  series = {London Mathematical Society Lecture Note Series},
  volume = {327},
  publisher = {Cambridge University Press},
  pages = {173--226},
  year = {2005},
  eprint = {math/0503607},
  archivePrefix = {arXiv}
}

@article{AldousLyons,
  author = {Aldous, David and Lyons, Russell},
  title = {Processes on unimodular random networks},
  journal = {Electronic Journal of Probability},
  volume = {12},
  number = {54},
  pages = {1454--1508},
  year = {2007},
  doi = {10.1214/EJP.v12-463}
}

@article{sidorenko1991Inequalities,
  author    = {A. F. Sidorenko},
  title     = {Inequalities for functionals generated by bipartite graphs},
  journal   = {Diskret. Mat.},
  volume    = {3},
  number    = {3},
  pages     = {50--65},
  year      = {1991},
  note      = {In Russian; English translation in \emph{Discrete Math. Appl.} 2 (1992), no. 5, 489--504}
}

@article{sidorenko2021Inequalities,
  author    = {Alexander Sidorenko},
  title     = {Inequalities for doubly nonnegative functions},
  journal   = {The Electronic Journal of Combinatorics},
  volume    = {28},
  number    = {1},
  pages     = {P1.32},
  year      = {2021},
  doi       = {10.37236/8597},
  url       = {https://www.combinatorics.org/ojs/index.php/eljc/article/view/v28i1p32}
}

@article{berczi2026cycle,
  title={Cycle matroids of graphings: From convergence to duality},
  author={B{\'e}rczi, Krist{\'o}f and Borb{\'e}nyi, M{\'a}rton and Lov{\'a}sz, L{\'a}szl{\'o} and T{\'o}th, L{\'a}szl{\'o} M{\'a}rton},
  journal={Journal of Combinatorial Theory, Series B},
  volume={178},
  pages={118--144},
  year={2026},
  publisher={Elsevier}
}

@article{lovasz2024matroid,
  title={The matroid of a graphing},
  author={Lov{\'a}sz, L{\'a}szl{\'o}},
  journal={Journal of Combinatorial Theory, Series B},
  volume={169},
  pages={542--560},
  year={2024},
  publisher={Elsevier}
}

@article{haggstrom1996random,
  title={The random-cluster model on a homogeneous tree},
  author={H{\"a}ggstr{\"o}m, Olle},
  journal={Probability Theory and Related Fields},
  volume={104},
  number={2},
  pages={231--253},
  year={1996},
  doi={10.1007/BF01247839},
  url={https://doi.org/10.1007/BF01247839},
  publisher={Springer}}

@article{bandyopadhyay2008counting,
  title={Counting without sampling: Asymptotics of the log-partition function for certain statistical physics models},
  author={Bandyopadhyay, Antar and Gamarnik, David},
  journal={Random Structures \& Algorithms},
  volume={33},
  number={4},
  pages={452--479},
  year={2008},
  publisher={Wiley Online Library}
}

@article{dembo2010ising,
  title={Ising models on locally tree-like graphs},
  author={Dembo, Amir and Montanari, Andrea},
  journal={The Annals of Applied Probability},
  volume={20},
  number={2},
  pages={565--592},
  year={2010},
  publisher={Institute of Mathematical Statistics},
  doi={10.1214/09-AAP627},
  url={https://doi.org/10.1214/09-AAP627}
}

@article{dembo2014replica,
  title={The replica symmetric solution for {P}otts models on d-regular graphs},
  author={Dembo, Amir and Montanari, Andrea and Sly, Allan and Sun, Nike},
  journal={Communications in Mathematical Physics},
  volume={327},
  number={2},
  pages={551--575},
  year={2014},
  publisher={Springer},
  doi={10.1007/s00220-014-1956-6},
  url={https://doi.org/10.1007/s00220-014-1956-6}
}

@article{dembo2013factor,
  title={Factor models on locally tree-like graphs},
  author={Dembo, Amir and Montanari, Andrea and Sun, Nike},
  journal={Annals of Probability},
  volume={41},
  number={6},
  pages={4162--4213},
  year={2013},
  publisher={Institute of Mathematical Statistics}
}

@article{helmuth2020finite,
  title={Finite-size scaling, phase coexistence, and algorithms for the random cluster model on random graphs},
  author={Helmuth, Tyler and Jenssen, Matthew and Perkins, Will},
  journal={Annales de l'Institut Henri Poincar\'e, Probabilit\'es et Statistiques},
  volume={59},
  number={2},
  pages={817--848},
  year={2023},
  doi={10.1214/22-AIHP1263},
  url={https://doi.org/10.1214/22-AIHP1263}
}

@article{can2025random,
  title={Random cluster models on random graphs},
  author={Can, Van Hao and van der Hofstad, Remco},
  journal={arXiv preprint arXiv:2503.17636},
  year={2025},
  eprint={2503.17636},
  archivePrefix={arXiv},
  primaryClass={math.PR},
  url={https://arxiv.org/abs/2503.17636}
}

@article{pemantle2000towards,
  title={Towards a theory of negative dependence},
  author={Pemantle, Robin},
  journal={Journal of Mathematical Physics},
  volume={41},
  number={3},
  pages={1371--1390},
  year={2000},
  publisher={American Institute of Physics}
}

@article{BBLocalWeakLimits,
  title={Local weak limits of the random cluster model},
  author={Bencs, Ferenc and Borb{\'e}nyi, M{\'a}rton},
  journal={arXiv preprint arXiv},
  year={2026}
}
\end{document}